\documentclass[14pt,dvipsnames]{extarticle}
\usepackage[left=2cm,top=2cm,right=2cm,bottom=20mm]{geometry}
\usepackage[T1]{fontenc}
\usepackage[utf8]{inputenc}
\usepackage[cmintegrals,cmbraces]{newtxmath}
\usepackage[lining]{ebgaramond}
\usepackage{ebgaramond-maths}
\usepackage{mathtools}
\makeatletter
\DeclareSymbolFont{ntxletters}{OML}{ntxmi}{m}{it}
\SetSymbolFont{ntxletters}{bold}{OML}{ntxmi}{b}{it}
\re@DeclareMathSymbol{\partial}{\mathord}{ntxletters}{"40}
\re@DeclareMathSymbol{\star}{\mathbin}{ntxletters}{"3F}
\re@DeclareMathSymbol{\lhook}{\mathrel}{ntxletters}{"2C}
\re@DeclareMathSymbol{\rhook}{\mathrel}{ntxletters}{"2D}
\makeatother
\usepackage{ifpdf}
\ifdefined\pdfglyphtounicode
  \InputIfFileExists{glyphtounicode-cmr.tex}{}{}
  \InputIfFileExists{glyphtounicode-ntx.tex}{}{}
\fi
\ifpdf
  \usepackage[tracking=true,letterspace=50]{microtype}
  \SetTracking{encoding=T1,shape=sc}{50}
\else
  \usepackage[tracking=false]{microtype}
\fi

\usepackage{amsthm,needspace}
\usepackage{array,booktabs,tabularx}
\usepackage{mathrsfs,placeins}
\usepackage{enumitem}
\usepackage{xcolor}
\usepackage{tikz}
\usetikzlibrary{arrows.meta}
\usepackage{float}
\definecolor{hpInk}{HTML}{263C49}
\definecolor{hpBlue}{HTML}{AFCDE1}
\definecolor{hpOchre}{HTML}{EBC481}
\definecolor{hpGreen}{HTML}{A3CBB7}
\definecolor{hpNeutral}{HTML}{DCE3E6}
\definecolor{hpCutBlue}{HTML}{4281A4}
\definecolor{hpCutOchre}{HTML}{B67425}
\tikzset{
  hp edge/.style={draw=hpInk,line width=.70pt,line join=round,line cap=round},
  hp silhouette/.style={draw=hpInk,line width=.99pt,line join=round,line cap=round},
  hp hidden/.style={draw=hpInk!70,line width=.5pt,dash pattern=on 2.1pt off 1.4pt,line cap=round},
  hp label/.style={font=\small,inner sep=1pt,text=hpInk},
  hp arrow/.style={draw=hpInk!70,line width=.65pt,-{Stealth[length=2mm,width=1.4mm]}}
}
\usepackage{tocloft}
\usepackage{csquotes}
\usepackage[explicit,indentafter]{titlesec}
\titleformat{\section}[block]
  {\normalfont\Large\bfseries\filcenter}{}{0pt}
  {\thesection.\hspace{0.45em}#1}
\titleformat{name=\section,numberless}[block]
  {\normalfont\Large\bfseries\filcenter}{}{0pt}{\phantomsection#1}
\titlespacing{\section}{0pt}{3ex plus 0.3ex minus 0.2ex}{2.5ex}
\usepackage{xurl}
\usepackage{hyperref}
\providecommand{\IfDocumentMetadataT}[1]{}

\usepackage[backend=biber,style=alphabetic,sorting=nyt,giveninits=true,
  maxbibnames=99,doi=true,url=true,isbn=false,eprint=true]{biblatex}
\AtBeginBibliography{\normalsize\setlength{\baselineskip}{16pt}%
  \raggedright\interlinepenalty=10000}
\renewbibmacro{in:}{}
\definecolor{paperred}{RGB}{125,18,18}
\hypersetup{linktoc=all,colorlinks=true,linkcolor={red!50!black},
  citecolor={blue!50!black},urlcolor={blue!80!black},
  pdfauthor={Victor Buchstaber and Mikhail Kornev},
  pdftitle={Hochschild Polytopes and Massey Products}}

\setlist{nosep}
\setlist[enumerate,1]{label=\arabic*),ref=\arabic*,leftmargin=*}
\setlist[enumerate,2]{label=\alph*),ref=\alph*,leftmargin=*}
\allowdisplaybreaks
\theoremstyle{plain}
\newtheorem{theorem}{Theorem}
\newtheorem{proposition}[theorem]{Proposition}
\newtheorem{lemma}[theorem]{Lemma}
\newtheorem{corollary}[theorem]{Corollary}
\theoremstyle{definition}
\newtheorem{definition}[theorem]{Definition}

\theoremstyle{remark}
\newtheorem{remark}[theorem]{Remark}
\newcommand*{\keepstatementheading}[1]{\BeforeBeginEnvironment{#1}{\Needspace{3\baselineskip}}}
\forcsvlist{\keepstatementheading}{theorem,proposition,lemma,corollary,definition,example,remark}
\makeatletter
\renewenvironment{proof}[1][\proofname]{%
  \par\pushQED{\qed}\normalfont
  \topsep6\p@\@plus6\p@\relax
  \trivlist\item[\hskip\labelsep\bfseries\itshape #1\@addpunct{.}]%
}{\popQED\endtrivlist\@endpefalse}
\makeatother
\DeclareMathOperator{\lk}{lk}

\makeatletter
\newcounter{paperitem}[subsection]
\@addtoreset{paperitem}{section}
\renewcommand*{\thepaperitem}{%
  \ifnum\value{subsection}>0 \thesubsection\else\thesection\fi.\arabic{paperitem}}
\renewcommand*{\theHpaperitem}{\theHsubsection.\arabic{paperitem}}
\newcommand*{\sharepapernumber}[1]{%
  \expandafter\let\csname c@#1\endcsname\c@paperitem
  \expandafter\let\csname the#1\endcsname\thepaperitem
  \expandafter\let\csname theH#1\endcsname\theHpaperitem}
\forcsvlist{\sharepapernumber}{theorem,equation,figure,table,footnote}
\makeatother
\newcommand{\B}{\mathscr B}
\newcommand{\one}{\mathbf 1}
\newcommand{\As}{\mathrm{As}}
\newcommand{\Pe}{\mathrm{Pe}}
\newcommand{\Q}{\mathbb Q}
\title{\bfseries Hochschild Polytopes\\ and Massey Products}
\author{Victor Buchstaber \and Mikhail Kornev}
\date{}
\begin{document}
\maketitle
\begin{abstract}
We study infinite families of simple polytopes with one Cartesian-indecomposable generator in each positive dimension whose generated ring is closed under the facet derivation. We call them strict and prove they are nested.
The Hochschild polytopes $H_{m,n}$ of Pilaud and Poliakova generate a differential subring containing the freehedra $H_{1,n}$ and permutohedra $H_{m,1}$. We integrate their facet equation using a one-parameter group of formal substitutions. Their $h$-polynomials have only real negative zeros, all simple precisely when $n\leq m+2$.
An $n$-dimensional $2$-truncated cube with $c$ positive-dimensional indecomposable factors has at least $3n-c$ facets, with equality precisely when each truncation reduces the number of factors by one. For an indecomposable $2$-truncated cube with $3n-1$ facets, the $\gamma$-polynomial lies coefficientwise between those of the freehedron and the pellytope. Equality of the entire polynomial characterizes the corresponding combinatorial type.
Prism truncations give strict flag families $F^{(r)},L^{(r)},B^{(r,j)}$ attaining the sharp facet bound $2n+r(n-1)$ for an initial $(r+4)$-gon. Among strict flag families, only freehedra and pellytopes attain the minimal facet count $3n-1$ for all $n\geq1$. In the non-flag case of vertex connected sums of cubes, the only initial polygons for an infinite strict family are the hexagon, octagon and dodecagon. Each determines the family uniquely.
For $n\geq3$, nontrivial triple Massey products show that the moment-angle manifolds of $F_n^{(r)},L_n^{(r)},B_n^{(r,j)},Q_n^{(r)}$ are rationally nonformal. Among strict flag generators and indecomposable $2$-truncated cubes with a uniquely defined nonzero triple product of rational degree-three classes in moment-angle cohomology, $F_n$ uniquely minimizes the facet count at $3n-1$. The case $n=3$ recovers Baskakov's example, both a freehedron and a pellytope.
\end{abstract}
\thispagestyle{empty}
\clearpage
\begingroup
\fontsize{14.4pt}{17.4pt}\selectfont
\tableofcontents
\endgroup
\clearpage

\section{Introduction}\label{sec:introduction}
The differential ring of combinatorial simple polytopes arose from work on face enumeration.
In 2007 Buchstaber and Koritskaya \cite{BuchstaberKoritskaya} showed that
the generating function for the face numbers of the associahedra, also
called Stasheff polytopes, satisfies the E. Hopf equation
\[
 U_t=UU_x.
\]
This equation is a classical model in the theory of first-order
quasilinear hyperbolic equations
\cites[\S2, p.~90, footnote~1]{GelfandQuasilinear}[\S10.1, p.~165, equation~(10.1)]{LaxHyperbolic}.

In a Manchester lecture in February 2008,
Buchstaber explained the associahedral equation in terms of the ring of
simple polytopes \cite{BuchstaberManchester}. As he showed in his papers that
year, taking the sum of the facets of a simple polytope amounts to
differentiating the polynomial that counts its faces by codimension
\cite{BuchstaberTodd,Buchstaber}.

A facet of a $d$-dimensional polytope is a face of dimension $d-1$.
The polytope is \emph{simple} if exactly $d$ facets meet at each
vertex. Throughout the paper we work with combinatorial classes of convex
polytopes. Two polytopes represent the same class if their face lattices
are isomorphic, meaning that there is a bijection between their faces
that preserves inclusion in both directions. The elements of the ring
are finite integer linear combinations of combinatorial classes of simple
polytopes. Multiplication is induced by Cartesian product. Its unit
$1$ is the class of a point, since $P\times\{\ast\}\cong P$ for every
polytope $P$. The operator $D$ sends a polytope to the sum of its
facets, counted with multiplicity. For instance, the derivative of a
triangular prism is the sum of two triangles and three quadrilaterals.
Each facet of a product $P\times Q$ comes from a facet of one factor
and the whole of the other. This gives the product rule
\[
 D(P\times Q)=(DP)\times Q+P\times(DQ).
\]

Buchstaber and Erokhovets extended this calculus to operators that
sum faces of any given codimension. Composing these operators makes
it possible to count chains of nested faces \cite{BE}. In 2019
Buchstaber and Limonchenko called a family of polytopes
\emph{differential} if the ring it generates is closed under $D$
\cite[Definition~3.19]{BuchstaberLimonchenko2019}.
The associahedra give an example, since every facet of an associahedron
is a product of smaller associahedra. The same property holds for
permutohedra. Buchstaber and Veselov used the facet equations of
these two families to recover the formulas for inverting a formal
power series under composition and multiplication, respectively
\cite{BuchstaberVeselov}.

Which other families of simple polytopes have the property that every
facet of a member is a product of members of the same family?
Equivalently, which families generate a \emph{differential subring},
a subring $R$ such that $D(R)\subseteq R$? Following the classification
problem posed by Buchstaber and Veselov, we call such a family
\emph{strict} if it has one generator $X_d$ in each positive dimension
and each $X_d$ is indecomposable as a Cartesian product of
positive-dimensional polytopes. We take $X_0$ to be the point and
$X_1=I$ the segment. Among graph-associahedra of connected graphs,
Buchstaber and Veselov proved that only the associahedra and
permutohedra give strict families. They conjectured that simplices
complete the list for arbitrary simple polytopes. Their published
paper credits Rietsch and Tillmann-Morris with the counterexample
given by the family of \emph{pellytopes} $L_d$
\cite[Theorem~2.3 and Remark~2.5]{BuchstaberVeselov}.

A concrete realization of the $d$-dimensional pellytope is
\[
 L_d\cong\operatorname{Newt}\!\left(
   \prod_{i=1}^{d}(1+y_i)
   \prod_{i=1}^{d-1}(1+y_i+y_i y_{i+1})
 \right),\qquad d\geq1.
\]
Here $\operatorname{Newt}(f)$ is the convex hull of the exponent vectors
of the monomials with nonzero coefficients in $f$.
This construction appears in He, Li, Raman and Zhang
\cite[Section~4, equation~(4.2)]{HeLiRamanZhang}.
Bossinger, Telek and Tillmann-Morris study these polytopes under the
name pellytopes; their $\mathcal P_d$ is our $L_d$
\cite[equation~(2) and Section~3]{BossingerTelekTillmann}.

Each $L_d$ has $3d-1$ facets. Its name comes from the Pell recurrence
for its vertex numbers: with $v_d=f_0(L_d)$ and $L_0=1$,
\[
 v_0=1,\qquad v_1=2,\qquad
 v_d=2v_{d-1}+v_{d-2}\quad(d\geq2).
\]
Thus $L_1$ is a segment and $L_2$ a pentagon; the first vertex counts
are $1,2,5,12,29,\ldots$
\cite[Corollary~3.2]{BossingerTelekTillmann}.
Definition~\ref{def:prismatic-families} gives the recursive prism
construction and its generalization $L_d^{(r)}$, with $r$ cuts at each
step; the ordinary pellytopes are the case $r=1$.

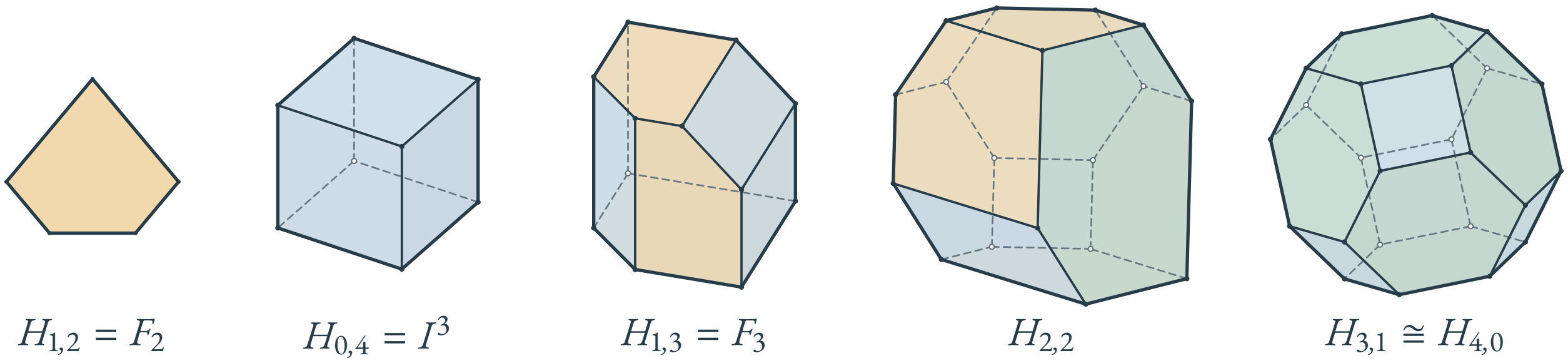
\begin{figure}[!htbp]
\centering\small
\begin{tikzpicture}
  \begin{scope}[xscale=.69,yscale=.69]
    \coordinate (p0) at (0,1.18);
    \coordinate (p1) at (1.32,-0.39333);
    \coordinate (p2) at (0.66,-1.18);
    \coordinate (p3) at (-1.32,-0.39333);
    \coordinate (p4) at (-0.66,-1.18);
    \filldraw[hp silhouette,fill=hpOchre,fill opacity=.65] (p3) -- (p4) -- (p2) -- (p1) -- (p0) -- cycle;
    \foreach \v in {p0,p1,p2,p3,p4} \fill[hpInk] (\v) circle[radius=.9pt];
  \end{scope}
  \begin{scope}[shift={(3.02,0.025)}]
    \begin{scope}[x={(-0.65608cm,0.21761cm)}, y={(-0.40328cm,-0.35401cm)}, z={(0cm,0.64838cm)}]
      \coordinate (cub0) at (-1,-1,-1);
      \coordinate (cub1) at (-1,-1,1);
      \coordinate (cub2) at (-1,1,-1);
      \coordinate (cub3) at (-1,1,1);
      \coordinate (cub4) at (1,-1,-1);
      \coordinate (cub5) at (1,-1,1);
      \coordinate (cub6) at (1,1,-1);
      \coordinate (cub7) at (1,1,1);
      \fill[hpBlue!89!hpInk,fill opacity=.14] (cub5) -- (cub4) -- (cub6) -- (cub7) -- cycle; 
      \fill[hpBlue!85!hpInk,fill opacity=.14] (cub1) -- (cub0) -- (cub4) -- (cub5) -- cycle; 
      \fill[hpBlue!85!hpInk,fill opacity=.14] (cub4) -- (cub0) -- (cub2) -- (cub6) -- cycle; 
      \fill[hpBlue!85!hpInk,fill opacity=.46] (cub2) -- (cub0) -- (cub1) -- (cub3) -- cycle; 
      \fill[hpBlue!91!hpInk,fill opacity=.46] (cub6) -- (cub2) -- (cub3) -- (cub7) -- cycle; 
      \fill[hpBlue!98!hpInk,fill opacity=.46] (cub3) -- (cub1) -- (cub5) -- (cub7) -- cycle; 
      \draw[hp hidden]
        (cub4) -- (cub5)
        (cub4) -- (cub6)
        (cub0) -- (cub4);
      \draw[hp edge]
        (cub1) -- (cub3)
        (cub2) -- (cub3)
        (cub3) -- (cub7);
      \draw[hp silhouette]
        (cub6) -- (cub7)
        (cub5) -- (cub7)
        (cub0) -- (cub2)
        (cub0) -- (cub1)
        (cub2) -- (cub6)
        (cub1) -- (cub5);
      \foreach \v in {cub4} \filldraw[draw=hpInk!75,fill=white,line width=.36pt] (\v) circle[radius=.74pt];
      \foreach \v in {cub0,cub1,cub2,cub3,cub5,cub6,cub7} \fill[hpInk] (\v) circle[radius=.78pt];
    \end{scope}
  \end{scope}
  \begin{scope}[shift={(6.26578,0.015)}]
    \begin{scope}[x={(-0.88591cm,0.14652cm)}, y={(-0.28554cm,-0.45457cm)}, z={(0cm,0.79891cm)}]
      \coordinate (free0) at (-1,-1,-1);
      \coordinate (free1) at (-1,-1,0.29);
      \coordinate (free2) at (-1,1,-1);
      \coordinate (free3) at (-1,1,0.29);
      \coordinate (free4) at (-0.29,-1,1);
      \coordinate (free5) at (-0.29,1,1);
      \coordinate (free6) at (0.27,1,-1);
      \coordinate (free7) at (0.27,1,1);
      \coordinate (free8) at (1,-1,-1);
      \coordinate (free9) at (1,-1,1);
      \coordinate (free10) at (1,0.27,-1);
      \coordinate (free11) at (1,0.27,1);
      \fill[hpBlue!91!hpInk,fill opacity=.14] (free9) -- (free8) -- (free10) -- (free11) -- cycle; 
      \fill[hpOchre!85!hpInk,fill opacity=.14] (free4) -- (free1) -- (free0) -- (free8) -- (free9) -- cycle; 
      \fill[hpOchre!85!hpInk,fill opacity=.14] (free10) -- (free8) -- (free0) -- (free2) -- (free6) -- cycle; 
      \fill[hpBlue!85!hpInk,fill opacity=.46] (free3) -- (free2) -- (free0) -- (free1) -- cycle; 
      \fill[hpOchre!91!hpInk,fill opacity=.46] (free7) -- (free6) -- (free2) -- (free3) -- (free5) -- cycle; 
      \fill[hpOchre!98!hpInk,fill opacity=.46] (free7) -- (free5) -- (free4) -- (free9) -- (free11) -- cycle; 
      \fill[hpBlue!93!hpInk,fill opacity=.46] (free11) -- (free10) -- (free6) -- (free7) -- cycle; 
      \fill[hpBlue!90!hpInk,fill opacity=.46] (free5) -- (free3) -- (free1) -- (free4) -- cycle; 
      \draw[hp hidden]
        (free8) -- (free9)
        (free8) -- (free10)
        (free0) -- (free8);
      \draw[hp edge]
        (free2) -- (free3)
        (free1) -- (free3)
        (free6) -- (free7)
        (free3) -- (free5)
        (free5) -- (free7)
        (free4) -- (free5)
        (free7) -- (free11);
      \draw[hp silhouette]
        (free10) -- (free11)
        (free9) -- (free11)
        (free0) -- (free2)
        (free0) -- (free1)
        (free2) -- (free6)
        (free1) -- (free4)
        (free4) -- (free9)
        (free6) -- (free10);
      \foreach \v in {free8} \filldraw[draw=hpInk!75,fill=white,line width=.36pt] (\v) circle[radius=.74pt];
      \foreach \v in {free0,free1,free2,free3,free4,free5,free6,free7,free9,free10,free11} \fill[hpInk] (\v) circle[radius=.78pt];
    \end{scope}
  \end{scope}
  \begin{scope}[shift={(10.05,0.14595)}]
    \begin{scope}[x={(0.53456cm,0.45785cm)}, y={(-0.50927cm,0.4806cm)}, z={(0cm,0.32327cm)}]
      \coordinate (h0) at (-2,-3,2);
      \coordinate (h1) at (-2,0,-1);
      \coordinate (h2) at (-1,0,-2);
      \coordinate (h3) at (0,-3,0);
      \coordinate (h4) at (0,-1,-2);
      \coordinate (h5) at (-2,-2,3);
      \coordinate (h6) at (-2,1,0);
      \coordinate (h7) at (0,1,-2);
      \coordinate (h8) at (1,0,-2);
      \coordinate (h9) at (-1,2,0);
      \coordinate (h10) at (0,2,-1);
      \coordinate (h11) at (2,-1,0);
      \coordinate (h12) at (2,0,-1);
      \coordinate (h13) at (0,0,3);
      \coordinate (h14) at (0,2,1);
      \coordinate (h15) at (1,2,0);
      \coordinate (h16) at (2,0,1);
      \coordinate (h17) at (2,1,0);
      \fill[hpOchre!85!hpInk,fill opacity=.14] (h4) -- (h3) -- (h0) -- (h1) -- (h2) -- cycle; 
      \fill[hpGreen!85!hpInk,fill opacity=.14] (h12) -- (h8) -- (h7) -- (h10) -- (h15) -- (h17) -- cycle; 
      \fill[hpBlue!85!hpInk,fill opacity=.14] (h4) -- (h2) -- (h7) -- (h8) -- cycle; 
      \fill[hpBlue!93!hpInk,fill opacity=.14] (h10) -- (h9) -- (h14) -- (h15) -- cycle; 
      \fill[hpBlue!85!hpInk,fill opacity=.14] (h16) -- (h11) -- (h12) -- (h17) -- cycle; 
      \fill[hpGreen!85!hpInk,fill opacity=.14] (h7) -- (h2) -- (h1) -- (h6) -- (h9) -- (h10) -- cycle; 
      \fill[hpOchre!85!hpInk,fill opacity=.14] (h12) -- (h11) -- (h3) -- (h4) -- (h8) -- cycle; 
      \fill[hpOchre!98!hpInk,fill opacity=.46] (h9) -- (h6) -- (h5) -- (h13) -- (h14) -- cycle; 
      \fill[hpGreen!86!hpInk,fill opacity=.46] (h13) -- (h5) -- (h0) -- (h3) -- (h11) -- (h16) -- cycle; 
      \fill[hpBlue!87!hpInk,fill opacity=.46] (h1) -- (h0) -- (h5) -- (h6) -- cycle; 
      \fill[hpOchre!95!hpInk,fill opacity=.46] (h15) -- (h14) -- (h13) -- (h16) -- (h17) -- cycle; 
      \draw[hp hidden]
        (h3) -- (h4)
        (h1) -- (h2)
        (h2) -- (h4)
        (h8) -- (h12)
        (h7) -- (h8)
        (h7) -- (h10)
        (h10) -- (h15)
        (h12) -- (h17)
        (h2) -- (h7)
        (h4) -- (h8)
        (h9) -- (h10)
        (h11) -- (h12);
      \draw[hp edge]
        (h5) -- (h6)
        (h5) -- (h13)
        (h13) -- (h14)
        (h0) -- (h5)
        (h13) -- (h16);
      \draw[hp silhouette]
        (h0) -- (h3)
        (h0) -- (h1)
        (h6) -- (h9)
        (h9) -- (h14)
        (h3) -- (h11)
        (h11) -- (h16)
        (h15) -- (h17)
        (h1) -- (h6)
        (h14) -- (h15)
        (h16) -- (h17);
      \foreach \v in {h2,h4,h7,h8,h10,h12} \filldraw[draw=hpInk!75,fill=white,line width=.36pt] (\v) circle[radius=.74pt];
      \foreach \v in {h0,h1,h3,h5,h6,h9,h11,h13,h14,h15,h16,h17} \fill[hpInk] (\v) circle[radius=.78pt];
    \end{scope}
  \end{scope}
  \begin{scope}[shift={(14,0.01)}]
    \begin{scope}[x={(-0.37723cm,-0.55652cm)}, y={(0.57999cm,-0.36196cm)}, z={(0cm,0.19482cm)}]
      \coordinate (pmt0) at (-2,-1,0);
      \coordinate (pmt1) at (-2,0,-1);
      \coordinate (pmt2) at (-1,-2,0);
      \coordinate (pmt3) at (-1,0,-2);
      \coordinate (pmt4) at (0,-2,-1);
      \coordinate (pmt5) at (0,-1,-2);
      \coordinate (pmt6) at (-2,0,1);
      \coordinate (pmt7) at (-2,1,0);
      \coordinate (pmt8) at (0,-2,1);
      \coordinate (pmt9) at (0,1,-2);
      \coordinate (pmt10) at (1,-2,0);
      \coordinate (pmt11) at (1,0,-2);
      \coordinate (pmt12) at (-1,0,2);
      \coordinate (pmt13) at (-1,2,0);
      \coordinate (pmt14) at (0,-1,2);
      \coordinate (pmt15) at (0,2,-1);
      \coordinate (pmt16) at (2,-1,0);
      \coordinate (pmt17) at (2,0,-1);
      \coordinate (pmt18) at (0,1,2);
      \coordinate (pmt19) at (0,2,1);
      \coordinate (pmt20) at (1,0,2);
      \coordinate (pmt21) at (1,2,0);
      \coordinate (pmt22) at (2,0,1);
      \coordinate (pmt23) at (2,1,0);
      \fill[hpGreen!85!hpInk,fill opacity=.14] (pmt4) -- (pmt2) -- (pmt0) -- (pmt1) -- (pmt3) -- (pmt5) -- cycle; 
      \fill[hpGreen!85!hpInk,fill opacity=.14] (pmt17) -- (pmt11) -- (pmt9) -- (pmt15) -- (pmt21) -- (pmt23) -- cycle; 
      \fill[hpBlue!86!hpInk,fill opacity=.14] (pmt1) -- (pmt0) -- (pmt6) -- (pmt7) -- cycle; 
      \fill[hpBlue!94!hpInk,fill opacity=.14] (pmt8) -- (pmt2) -- (pmt4) -- (pmt10) -- cycle; 
      \fill[hpBlue!85!hpInk,fill opacity=.14] (pmt5) -- (pmt3) -- (pmt9) -- (pmt11) -- cycle; 
      \fill[hpGreen!85!hpInk,fill opacity=.14] (pmt9) -- (pmt3) -- (pmt1) -- (pmt7) -- (pmt13) -- (pmt15) -- cycle; 
      \fill[hpGreen!85!hpInk,fill opacity=.14] (pmt16) -- (pmt10) -- (pmt4) -- (pmt5) -- (pmt11) -- (pmt17) -- cycle; 
      \fill[hpGreen!87!hpInk,fill opacity=.46] (pmt13) -- (pmt7) -- (pmt6) -- (pmt12) -- (pmt18) -- (pmt19) -- cycle; 
      \fill[hpGreen!96!hpInk,fill opacity=.46] (pmt20) -- (pmt14) -- (pmt8) -- (pmt10) -- (pmt16) -- (pmt22) -- cycle; 
      \fill[hpBlue!97!hpInk,fill opacity=.46] (pmt18) -- (pmt12) -- (pmt14) -- (pmt20) -- cycle; 
      \fill[hpBlue!85!hpInk,fill opacity=.46] (pmt15) -- (pmt13) -- (pmt19) -- (pmt21) -- cycle; 
      \fill[hpBlue!85!hpInk,fill opacity=.46] (pmt22) -- (pmt16) -- (pmt17) -- (pmt23) -- cycle; 
      \fill[hpGreen!98!hpInk,fill opacity=.46] (pmt12) -- (pmt6) -- (pmt0) -- (pmt2) -- (pmt8) -- (pmt14) -- cycle; 
      \fill[hpGreen!86!hpInk,fill opacity=.46] (pmt21) -- (pmt19) -- (pmt18) -- (pmt20) -- (pmt22) -- (pmt23) -- cycle; 
      \draw[hp hidden]
        (pmt2) -- (pmt4)
        (pmt0) -- (pmt1)
        (pmt1) -- (pmt3)
        (pmt3) -- (pmt5)
        (pmt4) -- (pmt5)
        (pmt11) -- (pmt17)
        (pmt9) -- (pmt11)
        (pmt9) -- (pmt15)
        (pmt1) -- (pmt7)
        (pmt4) -- (pmt10)
        (pmt3) -- (pmt9)
        (pmt5) -- (pmt11);
      \draw[hp edge]
        (pmt6) -- (pmt12)
        (pmt12) -- (pmt18)
        (pmt18) -- (pmt19)
        (pmt13) -- (pmt19)
        (pmt14) -- (pmt20)
        (pmt8) -- (pmt14)
        (pmt16) -- (pmt22)
        (pmt20) -- (pmt22)
        (pmt12) -- (pmt14)
        (pmt18) -- (pmt20)
        (pmt19) -- (pmt21)
        (pmt22) -- (pmt23);
      \draw[hp silhouette]
        (pmt0) -- (pmt2)
        (pmt7) -- (pmt13)
        (pmt6) -- (pmt7)
        (pmt8) -- (pmt10)
        (pmt10) -- (pmt16)
        (pmt15) -- (pmt21)
        (pmt21) -- (pmt23)
        (pmt17) -- (pmt23)
        (pmt0) -- (pmt6)
        (pmt2) -- (pmt8)
        (pmt13) -- (pmt15)
        (pmt16) -- (pmt17);
      \foreach \v in {pmt1,pmt3,pmt4,pmt5,pmt9,pmt11} \filldraw[draw=hpInk!75,fill=white,line width=.36pt] (\v) circle[radius=.74pt];
      \foreach \v in {pmt0,pmt2,pmt6,pmt7,pmt8,pmt10,pmt12,pmt13,pmt14,pmt15,pmt16,pmt17,pmt18,pmt19,pmt20,pmt21,pmt22,pmt23} \fill[hpInk] (\v) circle[radius=.78pt];
    \end{scope}
  \end{scope}
  \node[hp label] at (0,-1.91) {$H_{1,2}=F_2$};
  \node[hp label] at (3.02,-1.91) {$H_{0,4}=I^3$};
  \node[hp label] at (6.37,-1.91) {$H_{1,3}=F_3$};
  \node[hp label] at (10.05,-1.91) {$H_{2,2}$};
  \node[hp label] at (14,-1.91) {$H_{3,1}\cong H_{4,0}$};
\end{tikzpicture}
\caption{The pentagon $F_2$ and all four three-dimensional Hochschild types. The rightmost solid is the permutohedron $\Pe_3$. Blue, ochre and green faces have four, five and six edges, respectively. Rear edges are dashed.}
\label{fig:hoch-examples}
\end{figure}

One of our main observations is that the Hochschild polytopes
$H_{m,n}=\operatorname{Hoch}(m,n)$ of Pilaud and Poliakova generate
a differential polyhedral ring
(Proposition~\ref{prop:hoch-faces} and Theorem~\ref{thm:hoch-flow}).
Here $m,n\geq0$, $m+n\geq1$, and $\dim H_{m,n}=m+n-1$ (Figure~\ref{fig:hoch-examples}). In the face model of Pilaud and Poliakova, $m$ counts
labelled lights and $n$ is the total weight of the ordered entries
\cite{PilaudPoliakova}. The full two-parameter family is not strict, since it contains
two distinct indecomposable polygons, the pentagon $H_{1,2}$
and the hexagon $H_{2,1}$. For a fixed positive $m$, the family
$(H_{m,n})_{n\geq0}$ is strict if and only if $m=1$, which gives the
freehedra. For a fixed positive $n$, the family $(H_{m,n})_{m\geq0}$
is strict if and only if $n=1$, which gives the permutohedra.
Fixing $n=0$ recovers the same permutohedra, since
$H_{m+1,0}\cong H_{m,1}$, and fixing $m=0$ gives the cubes
\textup{(Proposition~\ref{prop:hoch-known})}.

Ordinary translation sends $f(x)$ to $f(x+y)$. Buchstaber's theory of
generalized shift for multivalued groups builds on Delsarte's extension
of Taylor's formula
\cite{DelsarteTaylor}. In an $n$-valued group the product of $x$ and
$y$ has $n$ values, counted with multiplicity. Translation by $y$
therefore acts on a complex-valued function by averaging its values at
these $n$ points. Buchstaber used generalized shifts to construct a
logarithm for every one-dimensional two-valued formal group over $\mathbb C$
\cite[Theorem~7]{BuchstaberNValued}.
In complex cobordism the Landweber--Novikov derivation $S_{(1)}$ sends
the first Chern class $q$ of a line bundle to $q^2$
\cite[Section~4]{BuchstaberVeselovChernDold}. Exponentiating this
derivation gives the shift
\[
 e^{tS_{(1)}}q=\frac{q}{1-tq}.
\]
This is the substitution $\phi_t$ in~\eqref{eq:intro-substitution-flow}
that enters the solution of the Hochschild facet equation.

In the differential polynomial ring $\mathbb Q[u_0,u_1,\ldots]$,
$u_j$ represents the $j$th derivative of $u$ with respect to $x$,
with $u_0=u$. The total derivative $\partial$ sends $u_j$ to $u_{j+1}$
\cite[Chapter~1]{GelfandDikii}. The formal Taylor shift $x\mapsto x+t$
therefore sends $u_j$ to $e^{t\partial}u_j
=\sum_{k\geq0}u_{j+k}t^k/k!$. In the rationalized polytope ring the
facet derivation $D$ likewise gives the \emph{differential shift operator}
(\enquote{peeling} operator) $\rho_t=e^{tD}$. In $\rho_t(P)$ each nonempty face
of $P$ occurs with weight $t^j$, where $j$ is its codimension in $P$.
For the Hochschild polytopes, set
\[
 \mathcal H(t;u,x)=
 \sum_{\substack{m,n\geq0\\m+n\geq1}}
 \rho_t(H_{m,n})\,\frac{u^m}{m!}\,x^n.
\]

A facet arises in one of two ways. Merging consecutive entries gives
the term $x^2\partial_x\mathcal H$. Splitting the sequence and
distributing the lights between its two parts gives a Cartesian
product, hence the term $\mathcal H^2$. Theorem~\ref{thm:hoch-flow}
gives the Cauchy problem
\[
 \partial_t\mathcal H=x^2\partial_x\mathcal H+\mathcal H^2,
 \qquad
 \mathcal H(0;u,x)=\mathcal H_0(u,x)
 :=\sum_{\substack{m,n\geq0\\m+n\geq1}}H_{m,n}\frac{u^m}{m!}x^n.
\]
The flow of the explosion equation $\dot q=q^2$ \cite[p.~23]{ArnoldExplosion}
gives a one-parameter subgroup of
formal substitutions tangent to the identity. They satisfy
\begin{equation}\label{eq:intro-substitution-flow}
 \phi_t(q)=\frac{q}{1-tq},\qquad \phi_s\circ\phi_t=\phi_{s+t}.
\end{equation}
The unique formal solution is
\[
 \mathcal H(t;u,x)
 =(\phi_t\circ\mathcal H_0(u,\cdot)\circ\phi_t)(x)
 =\frac{\mathcal H_0\!\left(u,\dfrac{x}{1-tx}\right)}
       {1-t\,\mathcal H_0\!\left(u,\dfrac{x}{1-tx}\right)}.
\]

The boundary cases are the cubes, Saneblidze's freehedra, and the
permutohedra~\cite{SaneblidzeFree,PilaudPoliakova},
\[
 H_{0,n}=I^{n-1}\quad(n\geq1),\qquad
 H_{1,n}=F_n,\qquad H_{n,1}\cong H_{n+1,0}\cong\Pe_n .
\]
For $m,n\geq2$, successive splits
and mergers in~\eqref{eq:hoch-derivative} give a face $H_{2,2}$ with
both a pentagonal and a hexagonal facet. A strict family admits just
one indecomposable polygon. This also precludes mixing the two
boundary sequences, and cubes of dimension at least two are decomposable.

Let $A_m(z)$ be the $m$th Eulerian polynomial. For $m\geq1$ it equals
$h_{\Pe_{m-1}}(z)$ \cite[p.~222, equation~(4)]{PostnikovReinerWilliams}.
Put $q=\phi_{1+z}(x)$. Theorem~\ref{thm:hoch-h-series} expresses the
\emph{Hochschild polynomials} $h_{m,n}(z)=h_{H_{m,n}}(z)$ in terms of permutohedra,
\[
 \sum_{n\geq0}h_{m,n}(z)x^n
 =(1+q)(1+zq)^m A_m\!\left(\frac{z(1+q)}{1+zq}\right)
 \quad(m\geq1).
\]
Define their generating function by
\[
 \mathscr H(u,x;z):=\sum_{\substack{m,n\geq0\\m+n\geq1}}
 h_{m,n}(z)\frac{u^m}{m!}x^n.
\]
Then
\[
 \mathscr H(u,x;z)
 =\bigl(e_z\circ\tau_u\circ e_z^{\langle-1\rangle}\bigr)(q)
 =\bigl(\phi_z\circ L_u^{(z)}\circ\phi_1\bigr)(x).
\]
Here $e_z(v)=\sum_{j\geq1}A_j(z)v^j/j!$ and $\tau_u(v)=v+u$.
Conjugation by $e_z$, with compositional inverse $e_z^{\langle-1\rangle}$,
transports the translation law $\tau_u\circ\tau_v=\tau_{u+v}$ to a
one-parameter group of substitutions acting on the generating series
$q=\mathscr H(0,x;z)$ of the cubes $H_{0,n}=I^{n-1}$.
In the second expression $L_u^{(z)}(v)=Ev+(E-1)/(1-z)$ with
$E=e^{(1-z)u}$, so $L_u^{(1)}(v)=v+u$ by specialization.
Pilaud and Poliakova enumerated the faces by rank~\cite[Proposition~32]{PilaudPoliakova}.
Counting faces in the flow above gives the closed form
\[
 \mathscr H(u,x;z)=\frac{E(1-zx)-(1-x)}{(1-x)-zE(1-zx)}.
\]
At the cubical boundary, $h_{0,n}(z)=(1+z)^{n-1}$ has all
$n-1$ zeros at $-1$. At the permutohedral boundary, $h_{m,1}$ is an
Eulerian polynomial with simple negative zeros. For general $m,n$,
how many zeros remain at $-1$, and where do the others lie?
For $d=m+n-1$,
Theorem~\ref{thm:hoch-real-roots} gives
\[
 \operatorname{mult}_{-1} h_{m,n}=\max\{n-m-1,\ d\bmod 2\},
 \qquad
 h_{m,n}\text{ has only simple zeros}\ \Longleftrightarrow\ n\leq m+2,
\]
where $\operatorname{mult}_{-1}h_{m,n}$ denotes the multiplicity of
the root $-1$ in $h_{m,n}(z)$, taken to be zero if $h_{m,n}(-1)\ne0$.
Every complex zero is real and negative, and every zero away from
$-1$ is simple. The auxiliary polynomials in our proof satisfy
Simion's recurrence for multiset compositions when one copy of a new
letter is adjoined \cite[Theorem~1]{Simion}
(Remark~\ref{rem:hoch-simion}).

When a split gives a facet of the freehedron $H_{1,n}=F_n$,
only one of its two factors can carry the unique light. The other factor is a cube, a product of
copies of $F_1=I$. This gives closure
of the freehedral sequence, and Corollary~\ref{cor:free-ring-flow}
proves its indecomposability in every positive dimension.

How much
freedom do we have in constructing other strict families? Positivity
in the basis of polytope types forces every proper nonempty face of
$X_d$ to be a product of earlier generators. Independently,
Lemma~\ref{lem:prime-facet} supplies an indecomposable facet of $X_d$
for $d\geq2$. Its sole positive-dimensional factor must be
$X_{d-1}$. Thus every strict family is facet-nested
(Corollary~\ref{cor:facet-nesting}). If a decomposable
convex polytope $P$ has an indecomposable facet $F$, then $P$ is
combinatorially a prism over $F$ (Corollary~\ref{cor:indecomposable-facet-prism}).

Start with a pentagon in dimension two. The facets of $X_3$ can only
be squares or pentagons, and at least one must be a pentagon. The
dodecahedron meets these conditions, and the regular $120$-cell extends
this choice through dimension four. In dimension five, every three-face
would have to be a cube, a pentagonal prism, or a dodecahedron. These
three possibilities already force the proposed fifth generator to
decompose, regardless of the fourth choice
(Theorem~\ref{thm:dodecahedral-obstruction}).

Buchstaber and Volodin established sharp coefficientwise bounds for the
$f$-, $h$-, $g$- and $\gamma$-vectors of flag nestohedra of fixed dimension,
with the cube and permutohedron attaining the lower and upper bounds.
For graph-associahedra of connected graphs, the lower bound is attained
by the associahedron~\cite[Theorems~9.1--9.2]{BuchstaberVolodin}.
Gal conjectured that for every flag simplicial generalized homology sphere
$K$ of dimension $d-1$, all coefficients $\gamma_k(K)$ in the expansion
\[
 h_K(z)=\sum_{k=0}^{\lfloor d/2\rfloor}\gamma_k(K)\,z^k(1+z)^{d-2k}
\]
are nonnegative~\cite[Conjecture~2.1.7]{Gal}. For a simple flag
$d$-polytope $P$, the boundary of its dual is such a sphere, so the
conjecture predicts $\gamma_k(P)\geq0$ for $0\leq k\leq\lfloor d/2\rfloor$.
These inequalities hold for all $2$-truncated
cubes~\cite[Proposition~3.10]{BuchstaberVolodinCubes}, including
the Hochschild polytopes and the prismatic constructions studied here
(Propositions~\ref{prop:hoch-known}, \ref{prop:prismatic-families}
and \ref{prop:complete-edge-families}).
Our extremal problem concerns strict families of simple polytopes.
Differential closure and the requirement of one Cartesian-indecomposable
generator in each positive dimension constrain the face types across
dimensions. This compatibility leads to a sharp facet bound depending
on the initial polygon.

For a strict \emph{flag} family, facet nesting gives a numerical
restriction. Here flag means that pairwise intersecting facets have
a common point. Let $s(P)$ be the number of facets, and let $X_2$ be
a $p$-gon. Flagness excludes the triangle and indecomposability
excludes the quadrilateral. The local bound
(Theorem~\ref{thm:local-prism}) gives
\[
 s(X_d)-s(X_{d-1})\geq p-2\quad(d\geq3),\qquad
 s(X_d)\geq(p-2)d-(p-4)\geq3d-1\quad(d\geq1).
\]
The global bound is Corollary~\ref{cor:extremal-prism-tower}.
To attain the polygon-dependent bound, take a prism over $X_{d-1}$, mark a facet in one
base, and make $r=p-4$ successive codimension-two cuts along that
base. The prism contributes two facets and each cut contributes one.
Keeping the marked cubical facet at the next step gives the generalized
freehedra $F^{(r)}$. Marking the opposite base gives the generalized
pellytopes $L^{(r)}$, with $L_d^{(1)}=L_d$. For $r\geq2$, marking the $j$th new facet at each
step gives $B^{(r,j)}$, $1\leq j<r$. Each rule yields a strict flag
family attaining equality in every dimension
(Proposition~\ref{prop:prismatic-families}). For example, the two
families $(B_n^{(4,1)})$ and $(B_n^{(4,2)})$ have combinatorially
distinct four-dimensional members (Proposition~\ref{prop:internal-distinction}).
Their generating series satisfy the same differential
equation~\eqref{eq:internal-B-PDE}.
For $r\geq2$ the fourth family $Q^{(r)}$ has the same polygonal
root. Its construction uses $r$ subdivisions on each of $\binom d2$
edges in the dual, giving $s(Q_d^{(r)})=2d+r\binom d2$
(Proposition~\ref{prop:complete-edge-families}).

For $p=5$, the ordinary freehedra $F_d$ and pellytopes $L_d$ exhaust
the infinite strict flag families attaining $3d-1$ facets in every
positive dimension (Theorem~\ref{thm:minimal-classification}). They agree
through dimension three as unmarked polytopes. The two constructions
mark a square and a pentagon, respectively, in their common
three-dimensional member. The next prism step cuts along these different
marked faces. Both $F_4$ and $L_4$ have eleven facets, but they have
$28$ and $29$ vertices, respectively
(Figure~\ref{fig:free-pell-fork}).
In every positive dimension the freehedron and pellytope are also numerically
extremal among Cartesian-indecomposable $2$-truncated cubes with
$3d-1$ facets.
A codimension-two truncation reduces the number of indecomposable
Cartesian factors by at most one. The number drops precisely when the
two facets defining the cut come from distinct factors $A$ and $B$.
If their respective facets are $U$ and $V$, truncating $A\times B$
at $U\times V$ gives a single indecomposable factor in place of $A$ and $B$.
Thus a $d$-dimensional $2$-truncated cube $P$ with $c(P)$
positive-dimensional indecomposable factors has
at least $3d-c(P)$ facets (Theorem~\ref{thm:cube-factor-bound}).
For all simple flag polytopes, the numerical inequality follows from
Pereyra's neighborhood bound for independent sets
\cite[Theorem~4.1]{Pereyra}, as we explain in Section~\ref{sec:extremal-cubes}.
An indecomposable $2$-truncated cube attaining this bound is built using exactly
$d-1$ cuts, each merging two factors. Theorem~\ref{thm:minimal-gamma}
gives the sharp coefficientwise bounds
\[
 \gamma_{F_d}(t)=1+(d-1)t
 \ \preceq\ \gamma_P(t)
 \ \preceq\ \gamma_{L_d}(t)
 =\sum_{k=0}^{\lfloor d/2\rfloor}\binom{d-k}{k}t^k.
\]
Equality of the entire polynomial at either bound determines the
corresponding combinatorial type (Proposition~\ref{prop:cube-gamma-equality}).
The formula for $\gamma_{L_d}$ is Proposition~\ref{prop:catalogue-gamma}
at $r=1$. It counts matchings of a path on $d$ vertices.
Allowing all noncrossing partial matchings on the same vertices
gives the $\gamma$-polynomial of the $d$-dimensional associahedron
(Section~\ref{sec:extremal-cubes}).
For $\mathcal F=\sum_{d\geq0}\rho_t(F_d)x^d$ and
$\mathcal L=\sum_{d\geq0}\rho_t(L_d)x^d$, the facet
equations~\eqref{eq:general-F-PDE} and~\eqref{eq:general-L-PDE}
specialize at $r=1$ to
\[
 \partial_t\mathcal F
   =x^2\partial_x\mathcal F+\frac{2x}{1-(I+2t)x}\mathcal F,
 \qquad
 \partial_t\mathcal L
   =\bigl(2x+(I+2t)x^2\bigr)\mathcal L^2 .
\]

A family of simple polytopes $(X_n)$ gives rise to a corresponding
family of moment-angle manifolds $(\mathcal Z_{X_n})$. Buchstaber
and Limonchenko studied such families when the polytopes are nested
by face inclusions. They used the resulting embeddings of manifolds
to follow Massey products from one dimension to the next
\cite{BuchstaberLimonchenko2019}. For every strict family generating a
differential polyhedral ring, the nesting follows from the facet
differential. Indeed, $X_{n-1}$ occurs with positive coefficient in
the facet sum $DX_n$ for every $n\geq2$
(Corollary~\ref{cor:facet-nesting}). Choosing one such facet at each
stage gives two towers
\[
\begin{aligned}
 &X_1\hookrightarrow X_2\hookrightarrow X_3\hookrightarrow\cdots,\\
 &\mathbb{S}^3\cong\mathcal Z_{X_1}\hookrightarrow\mathcal Z_{X_2}
          \hookrightarrow\mathcal Z_{X_3}\hookrightarrow\cdots .
\end{aligned}
\]

This observation brings two results of toric topology to bear on strict
differential families. At any stage one can form the graph whose
vertices are the facets of $X_n$ and whose edges join intersecting
facets. The criterion of Grbi\'c and Linton, extending work of Denham
and Suciu, detects a nontrivial triple product on three missing-edge
classes from an induced graph on six vertices
\cites[Theorem~6.1.1]{DenhamSuciu}[Theorem and Figure~1]{GrbicLinton}. This criterion applies to every simple
$X_n$. If the family is flag, the theorem of Buchstaber and Limonchenko
also gives a retraction for each embedding in the second tower
\cite[Theorem~2.31]{BuchstaberLimonchenko2019}. Thus, in any strict
flag family, the first occurrence of one of the eight obstruction
graphs gives a nontrivial triple in that dimension and in every
higher one. The same retractions preserve nontrivial Massey products
of any given length and input degrees
(Corollary~\ref{cor:strict-tower-topology}).

The facet differential also identifies submanifolds throughout the
tower of any strict family. If a facet $M$ of $X_n$ has Cartesian
decomposition $M\cong X_{i_1}\times\cdots\times X_{i_r}$, the
moment-angle construction gives
\[
 \mathcal Z_{X_{i_1}}\times\cdots\times\mathcal Z_{X_{i_r}}
 \cong\mathcal Z_M\hookrightarrow\mathcal Z_{X_n}.
\]
The product on the left records the type of a single facet. To find
degree-three classes, consider instead how two facets meet. In the
disk model of $\mathcal Z_{X_n}$ there is one coordinate per facet.
For two disjoint facets, projection onto their coordinates has image
$\partial(D^2\times D^2)\cong \mathbb{S}^3$. Fixing the remaining coordinates
at $1\in \mathbb{S}^1$ gives a section, so the orientation class of the sphere
pulls back to a nonzero class in $H^3(\mathcal Z_{X_n};\Q)$
\cite{BuchstaberPanov}.

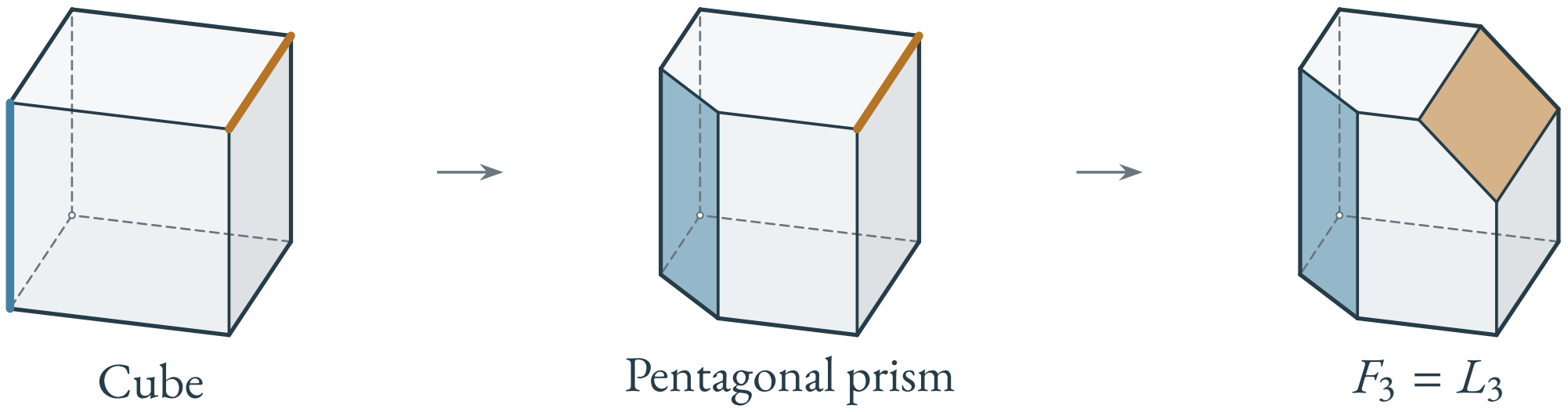
\begin{figure}[!htb]
\centering\small
\begin{tikzpicture}
  \begin{scope}[shift={(0,0)}]
    \begin{scope}[x={(-0.92478cm,0.11146cm)}, y={(-0.26149cm,-0.39418cm)}, z={(0cm,0.86937cm)}]
      \coordinate (cutA0) at (-1,-1,-1);
      \coordinate (cutA1) at (-1,-1,1);
      \coordinate (cutA2) at (-1,1,-1);
      \coordinate (cutA3) at (-1,1,1);
      \coordinate (cutA4) at (1,-1,-1);
      \coordinate (cutA5) at (1,-1,1);
      \coordinate (cutA6) at (1,1,-1);
      \coordinate (cutA7) at (1,1,1);
      \fill[hpNeutral,fill opacity=.14] (cutA5) -- (cutA4) -- (cutA6) -- (cutA7) -- cycle; 
      \fill[hpNeutral,fill opacity=.14] (cutA1) -- (cutA0) -- (cutA4) -- (cutA5) -- cycle; 
      \fill[hpNeutral!85!hpInk,fill opacity=.14] (cutA4) -- (cutA0) -- (cutA2) -- (cutA6) -- cycle; 
      \fill[hpNeutral!78!hpInk,fill opacity=.37] (cutA2) -- (cutA0) -- (cutA1) -- (cutA3) -- cycle; 
      \fill[hpNeutral!90!white,fill opacity=.37] (cutA6) -- (cutA2) -- (cutA3) -- (cutA7) -- cycle; 
      \fill[hpNeutral!45!white,fill opacity=.37] (cutA3) -- (cutA1) -- (cutA5) -- (cutA7) -- cycle; 
      \draw[hp hidden]
        (cutA4) -- (cutA5)
        (cutA4) -- (cutA6)
        (cutA0) -- (cutA4);
      \draw[hp edge]
        (cutA1) -- (cutA3)
        (cutA2) -- (cutA3)
        (cutA3) -- (cutA7);
      \draw[hp silhouette]
        (cutA6) -- (cutA7)
        (cutA5) -- (cutA7)
        (cutA0) -- (cutA2)
        (cutA0) -- (cutA1)
        (cutA2) -- (cutA6)
        (cutA1) -- (cutA5);
      \foreach \v in {cutA4} \filldraw[draw=hpInk!75,fill=white,line width=.36pt] (\v) circle[radius=.74pt];
      \draw[draw=hpCutBlue,line width=2pt,line cap=round] (cutA6) -- (cutA7);
      \draw[draw=hpCutOchre,line width=2pt,line cap=round] (cutA1) -- (cutA3);
    \end{scope}
  \end{scope}
  \node[hp label] at (0,-1.76) {Cube};
  \begin{scope}[shift={(5.30456,0)}]
    \begin{scope}[x={(-0.92478cm,0.11146cm)}, y={(-0.26149cm,-0.39418cm)}, z={(0cm,0.86937cm)}]
      \coordinate (cutB0) at (-1,-1,-1);
      \coordinate (cutB1) at (-1,-1,1);
      \coordinate (cutB2) at (-1,1,-1);
      \coordinate (cutB3) at (-1,1,1);
      \coordinate (cutB4) at (0.27,1,-1);
      \coordinate (cutB5) at (0.27,1,1);
      \coordinate (cutB6) at (1,-1,-1);
      \coordinate (cutB7) at (1,-1,1);
      \coordinate (cutB8) at (1,0.27,-1);
      \coordinate (cutB9) at (1,0.27,1);
      \fill[hpNeutral,fill opacity=.14] (cutB7) -- (cutB6) -- (cutB8) -- (cutB9) -- cycle; 
      \fill[hpNeutral,fill opacity=.14] (cutB1) -- (cutB0) -- (cutB6) -- (cutB7) -- cycle; 
      \fill[hpNeutral!85!hpInk,fill opacity=.14] (cutB8) -- (cutB6) -- (cutB0) -- (cutB2) -- (cutB4) -- cycle; 
      \fill[hpNeutral!78!hpInk,fill opacity=.37] (cutB2) -- (cutB0) -- (cutB1) -- (cutB3) -- cycle; 
      \fill[hpNeutral!90!white,fill opacity=.37] (cutB4) -- (cutB2) -- (cutB3) -- (cutB5) -- cycle; 
      \fill[hpNeutral!45!white,fill opacity=.37] (cutB5) -- (cutB3) -- (cutB1) -- (cutB7) -- (cutB9) -- cycle; 
      \fill[hpCutBlue,fill opacity=.54] (cutB9) -- (cutB8) -- (cutB4) -- (cutB5) -- cycle; 
      \draw[hp hidden]
        (cutB6) -- (cutB7)
        (cutB6) -- (cutB8)
        (cutB0) -- (cutB6);
      \draw[hp edge]
        (cutB1) -- (cutB3)
        (cutB2) -- (cutB3)
        (cutB3) -- (cutB5)
        (cutB4) -- (cutB5)
        (cutB5) -- (cutB9);
      \draw[hp silhouette]
        (cutB8) -- (cutB9)
        (cutB7) -- (cutB9)
        (cutB0) -- (cutB2)
        (cutB0) -- (cutB1)
        (cutB2) -- (cutB4)
        (cutB1) -- (cutB7)
        (cutB4) -- (cutB8);
      \foreach \v in {cutB6} \filldraw[draw=hpInk!75,fill=white,line width=.36pt] (\v) circle[radius=.74pt];
      \draw[draw=hpCutOchre,line width=2pt,line cap=round] (cutB1) -- (cutB3);
    \end{scope}
  \end{scope}
  \node[hp label] at (5.4,-1.76) {Pentagonal prism};
  \begin{scope}[shift={(10.70456,0)}]
    \begin{scope}[x={(-0.92478cm,0.11146cm)}, y={(-0.26149cm,-0.39418cm)}, z={(0cm,0.86937cm)}]
      \coordinate (cutC0) at (-1,-1,-1);
      \coordinate (cutC1) at (-1,-1,0.29);
      \coordinate (cutC2) at (-1,1,-1);
      \coordinate (cutC3) at (-1,1,0.29);
      \coordinate (cutC4) at (-0.29,-1,1);
      \coordinate (cutC5) at (-0.29,1,1);
      \coordinate (cutC6) at (0.27,1,-1);
      \coordinate (cutC7) at (0.27,1,1);
      \coordinate (cutC8) at (1,-1,-1);
      \coordinate (cutC9) at (1,-1,1);
      \coordinate (cutC10) at (1,0.27,-1);
      \coordinate (cutC11) at (1,0.27,1);
      \fill[hpNeutral,fill opacity=.14] (cutC9) -- (cutC8) -- (cutC10) -- (cutC11) -- cycle; 
      \fill[hpNeutral,fill opacity=.14] (cutC4) -- (cutC1) -- (cutC0) -- (cutC8) -- (cutC9) -- cycle; 
      \fill[hpNeutral!85!hpInk,fill opacity=.14] (cutC10) -- (cutC8) -- (cutC0) -- (cutC2) -- (cutC6) -- cycle; 
      \fill[hpNeutral!78!hpInk,fill opacity=.37] (cutC3) -- (cutC2) -- (cutC0) -- (cutC1) -- cycle; 
      \fill[hpNeutral!90!white,fill opacity=.37] (cutC7) -- (cutC6) -- (cutC2) -- (cutC3) -- (cutC5) -- cycle; 
      \fill[hpNeutral!45!white,fill opacity=.37] (cutC7) -- (cutC5) -- (cutC4) -- (cutC9) -- (cutC11) -- cycle; 
      \fill[hpCutBlue,fill opacity=.54] (cutC11) -- (cutC10) -- (cutC6) -- (cutC7) -- cycle; 
      \fill[hpCutOchre,fill opacity=.54] (cutC5) -- (cutC3) -- (cutC1) -- (cutC4) -- cycle; 
      \draw[hp hidden]
        (cutC8) -- (cutC9)
        (cutC8) -- (cutC10)
        (cutC0) -- (cutC8);
      \draw[hp edge]
        (cutC2) -- (cutC3)
        (cutC1) -- (cutC3)
        (cutC6) -- (cutC7)
        (cutC3) -- (cutC5)
        (cutC5) -- (cutC7)
        (cutC4) -- (cutC5)
        (cutC7) -- (cutC11);
      \draw[hp silhouette]
        (cutC10) -- (cutC11)
        (cutC9) -- (cutC11)
        (cutC0) -- (cutC2)
        (cutC0) -- (cutC1)
        (cutC2) -- (cutC6)
        (cutC1) -- (cutC4)
        (cutC4) -- (cutC9)
        (cutC6) -- (cutC10);
      \foreach \v in {cutC8} \filldraw[draw=hpInk!75,fill=white,line width=.36pt] (\v) circle[radius=.74pt];
    \end{scope}
  \end{scope}
  \node[hp label] at (10.8,-1.76) {$F_3=L_3$};
  \draw[hp arrow] (2.42,0) -- (2.98,0);
  \draw[hp arrow] (7.82,0) -- (8.38,0);
\end{tikzpicture}
\caption{Truncating two skew edges of a cube gives $F_3=L_3$. The blue edge is cut first and the ochre edge second. Each new facet has the color of the edge it replaces.}
\label{fig:baskakov-cuts}
\end{figure}

Taking $K_1=K_2=K_3=\mathbb S^0$ in Baskakov's construction gives
a cube with two skew edges cut off~\cite[pp.~1040--1041]{Baskakov2003}. This polytope is the freehedron
$F_3=L_3$: the first cut gives a pentagonal prism, and the second
truncates an edge of one of its pentagonal bases (Figure~\ref{fig:baskakov-cuts}). The three original
pairs of opposite facets give degree-three classes whose triple Massey
product excludes zero. A different choice of three classes on the same
manifold gives a \emph{uniquely defined} nonzero product, that is,
$\langle a,b,c\rangle=\{\mu\}$ for some $0\ne\mu\in H^8$.
Denham and Suciu show that the dual boundary of this polytope is the unique
eight-vertex triangulation of $\mathbb S^2$ whose moment-angle manifold
has a nontrivial Massey product. They also prove that every triangulation
with fewer vertices gives a formal moment-angle manifold
\cite[Example~8.1.1 and Remarks~8.1.2--8.1.3]{DenhamSuciu}.

In the four families $F^{(r)},L^{(r)},B^{(r,j)},Q^{(r)}$, a
six-facet configuration already in dimension three detects a
nontrivial triple. Corollary~\ref{cor:strict-tower-topology} carries
it to every later generator. Thus for every $n\geq3$ there are classes
\[
  a,b,c\in H^3(\mathcal Z_{X_n};\Q),\qquad
  0\notin\langle a,b,c\rangle\subseteq H^8(\mathcal Z_{X_n};\Q).
\]
In particular, all these manifolds are rationally nonformal
(Theorem~\ref{thm:catalogue-massey}).

Whether a triple has a single value depends on its two outer classes.
Its indeterminacy is $aH^5+H^5c$, with $H^*=H^*(\mathcal Z_{X_n};\Q)$,
by \eqref{eq:massey-indeterminacy}.
For $r\geq2$, the particular triples lifted in the preceding
construction have nonzero indeterminacy.\footnote{In the notation of
the proof of Theorem~\ref{thm:catalogue-massey}, take
$W=\{v_1,v_2,v_{N-2},v_{N-1}\}$ for the outer pair $\{b,a\}$ in
the first three families, and $W=\{a_0,a_1,a_2,b_0\}$ for the
outer pair $\{x_{01}^0,b_1\}$ in $Q_3^{(r)}$. In each case $K_W$ has
two components, both adjacent to both endpoints of the missing edge.
Lemma~\ref{lem:massey-bridge} gives a nonzero product with a class
in $H^5$. The split pullbacks from Corollary~\ref{cor:strict-tower-topology}
preserve this product in all later dimensions.}
On the ordinary freehedron $F_n$, $n\geq3$, the outer classes can
be chosen to annihilate $H^5$, giving a uniquely defined nonzero
triple. For $n\geq4$, the ordinary pellytope $L_n$ is distinct from
$F_n$ by Theorem~\ref{thm:minimal-gamma}, and every nonzero class in
$H^3(\mathcal Z_{L_n};\Q)$ has a nonzero product with
$H^5(\mathcal Z_{L_n};\Q)$. Consequently, every nontrivial
degree-three triple on $\mathcal Z_{L_n}$ has more than one value
(Theorem~\ref{thm:strict-triples}).

For $d\geq3$, the minimum number of facets of a strict flag generator
whose moment-angle manifold admits a uniquely defined nonzero triple
of rational degree-three classes is $3d-1$. The freehedron $F_d$ is
the unique minimizing type. The same characterization holds among
all Cartesian-indecomposable $2$-truncated cubes with this
cohomological property (Theorem~\ref{thm:massey-minimum}). The proof
uses four-vertex witnesses for the indeterminacy of the triple
and follows them under the truncations that merge Cartesian factors.
In dimension three $F_3=L_3$ is the eight-facet polytope obtained
from Baskakov's construction with three copies of $\mathbb S^0$
(Figure~\ref{fig:baskakov-cuts})~\cite[pp.~1040--1041]{Baskakov2003}.

We now turn to the non-flag case of vertex connected sums of cubes
(Section~\ref{sec:balanced}). The polygonal roots are flag, and a
connected sum of at least two $n$-cubes is non-flag for $n\geq3$
(Lemma~\ref{lem:cube-count}). These polytopes occur in Buchstaber and
Volodin's work on the flag hypothesis in Gal's conjecture.
The vertex connected sum $J_4=I^4\mathbin{\#}I^4$ has only squares
and hexagons as two-faces, yet $\gamma_{J_4}(t)=1+4t-2t^2$
\cite[Proposition~10.3]{BuchstaberVolodin}. Thus even-sided two-faces alone
give too little information to recover Gal's inequality.

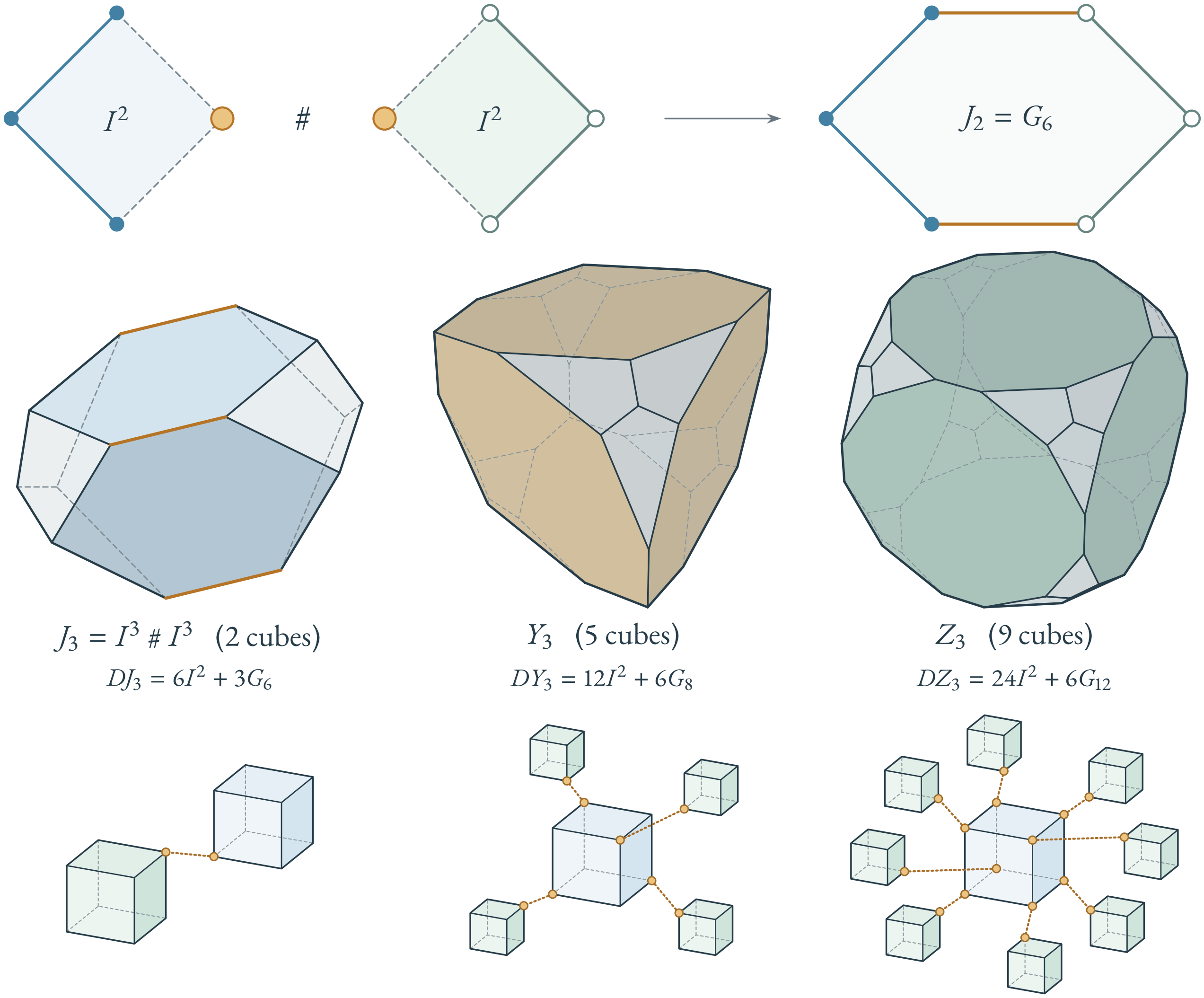
\begin{figure}[!t]
\centering
\begin{tikzpicture}[scale=1.8,x=1cm,y=1cm,line join=round,line cap=round,
  first arc/.style={draw=hpCutBlue,line width=1.1pt},
  second arc/.style={draw=hpGreen!52!hpInk,line width=1.1pt},
  replaced/.style={draw=hpInk!62,line width=.65pt,dash pattern=on 2.4pt off 1.75pt},
  new edge/.style={draw=hpCutOchre,line width=1.2pt}]
  \begin{scope}
    \path[fill=hpBlue!20] (-.82,0)--(0,.82)--(.82,0)--(0,-.82)--cycle;
    \node[hp label] at (0,0) {$I^2$};
    \draw[first arc] (0,-.82)--(-.82,0)--(0,.82);
    \draw[replaced] (0,.82)--(.82,0)--(0,-.82);
    \foreach \p in {(0,-.82),(-.82,0),(0,.82)}
      \fill[hpCutBlue] \p circle (1.65pt);
    \filldraw[fill=hpOchre,draw=hpCutOchre,line width=.8pt] (.82,0) circle (2.45pt);
  \end{scope}
  \node[text=hpInk] at (1.45,0) {$\#$};
  \begin{scope}[xshift=2.90cm]
    \path[fill=hpGreen!20] (-.82,0)--(0,.82)--(.82,0)--(0,-.82)--cycle;
    \node[hp label] at (0,0) {$I^2$};
    \draw[second arc] (0,-.82)--(.82,0)--(0,.82);
    \draw[replaced] (0,.82)--(-.82,0)--(0,-.82);
    \foreach \p in {(0,-.82),(.82,0),(0,.82)}
      \draw[fill=white,draw=hpGreen!52!hpInk,line width=.85pt] \p circle (1.75pt);
    \filldraw[fill=hpOchre,draw=hpCutOchre,line width=.8pt] (-.82,0) circle (2.45pt);
  \end{scope}
  \draw[hp arrow] (4.26,0)--(5.16,0);
  \begin{scope}[xshift=6.93cm]
    \path[fill=hpNeutral!18] (-.60,-.82)--(-1.42,0)--(-.60,.82)
      --(.60,.82)--(1.42,0)--(.60,-.82)--cycle;
    \draw[new edge] (-.60,.82)--(.60,.82) (-.60,-.82)--(.60,-.82);
    \draw[first arc] (-.60,-.82)--(-1.42,0)--(-.60,.82);
    \draw[second arc] (.60,-.82)--(1.42,0)--(.60,.82);
    \foreach \p in {(-.60,-.82),(-1.42,0),(-.60,.82)}
      \fill[hpCutBlue] \p circle (1.65pt);
    \foreach \p in {(.60,-.82),(1.42,0),(.60,.82)}
      \draw[fill=white,draw=hpGreen!52!hpInk,line width=.85pt] \p circle (1.75pt);
    \node[hp label] at (0,0) {$J_2=G_6$};
  \end{scope}
\end{tikzpicture}

\par\medskip
\begin{tikzpicture}[scale=1.05,x=1cm,y=1cm,line cap=round,line join=round]
  \begin{scope}[x={(1.095cm,.266cm)},y={(-.181cm,.117cm)},z={(-.214cm,1.257cm)}]
    \foreach \side/\sgn in {L/-1,R/1}{
      \coordinate (\side A)  at ({.70*\sgn},1.6,0);
      \coordinate (\side B)  at ({.70*\sgn},-.8,1.4);
      \coordinate (\side C)  at ({.70*\sgn},-.8,-1.4);
      \coordinate (\side AB) at ({1.75*\sgn},.4,.7);
      \coordinate (\side BC) at ({1.75*\sgn},-.8,0);
      \coordinate (\side CA) at ({1.75*\sgn},.4,-.7);
      \coordinate (\side O)  at ({2.10*\sgn},0,0);
    }
    \fill[hpBlue,fill opacity=.12] (LB)--(RB)--(RBC)--(RC)--(LC)--(LBC)--cycle;
    \foreach \side in {L,R}{
      \fill[hpNeutral,fill opacity=.14] (\side B)--(\side BC)--(\side O)--(\side AB)--cycle;
      \fill[hpNeutral,fill opacity=.14] (\side C)--(\side CA)--(\side O)--(\side BC)--cycle;
    }
    \fill[hpBlue!76!white,fill opacity=.64] (LA)--(RA)--(RAB)--(RB)--(LB)--(LAB)--cycle;
    \fill[hpBlue!78!hpInk,fill opacity=.67] (LC)--(RC)--(RCA)--(RA)--(LA)--(LCA)--cycle;
    \foreach \side in {L,R}{
      \fill[hpNeutral!85!white,fill opacity=.60] (\side A)--(\side AB)--(\side O)--(\side CA)--cycle;
      \draw[hp hidden,draw=hpInk!58,line width=.54pt]
        (\side B)--(\side BC)--(\side C) (\side BC)--(\side O);
      \draw[hp edge,line width=.74pt] (\side AB)--(\side A)--(\side CA);
      \draw[hp silhouette,line width=.88pt]
        (\side B)--(\side AB)--(\side O)--(\side CA)--(\side C);
    }
    \foreach \v in {A,B,C}{\draw[draw=hpCutOchre,line width=1.25pt] (L\v)--(R\v);}
  \end{scope}
  \node[hp label] at (0,-2.55) {$J_3=I^3\mathbin{\#}I^3$ \enspace (2 cubes)};
  \node[font=\footnotesize,text=hpInk] at (0,-3.10) {$DJ_3=6I^2+3G_6$};
  \begin{scope}[xshift=5.49cm]
    \coordinate (w0) at (1.7985,1.6511);
    \coordinate (w1) at (-1.4086,1.2310);
    \coordinate (w2) at (0.6212,-1.3958);
    \coordinate (w3) at (0.3731,1.1306);
    \coordinate (w4) at (1.0202,0.2829);
    \coordinate (w5) at (-0.0182,0.1343);
    \coordinate (w6) at (0.4808,0.5198);
    \coordinate (w7) at (0.6068,-2.1600);
    \coordinate (w8) at (-2.2368,1.5040);
    \coordinate (w9) at (-0.8874,-0.0517);
    \coordinate (w10) at (-0.2273,-1.8342);
    \coordinate (w11) at (-2.1799,0.6712);
    \coordinate (w12) at (-1.1117,-0.9755);
    \coordinate (w13) at (-1.6985,-0.2238);
    \coordinate (w14) at (-1.5209,-0.7894);
    \coordinate (w15) at (-1.5094,-0.7117);
    \coordinate (w16) at (2.2368,2.0742);
    \coordinate (w17) at (1.0777,-1.6236);
    \coordinate (w18) at (0.2905,0.1175);
    \coordinate (w19) at (2.1844,1.2614);
    \coordinate (w20) at (1.1814,-0.6270);
    \coordinate (w21) at (1.8007,-0.2923);
    \coordinate (w22) at (1.5151,0.2395);
    \coordinate (w23) at (1.5594,-0.2546);
    \coordinate (w24) at (-1.6674,1.9361);
    \coordinate (w25) at (1.3907,2.3157);
    \coordinate (w26) at (-0.4418,1.0709);
    \coordinate (w27) at (-0.2493,2.4000);
    \coordinate (w28) at (-0.8157,1.9791);
    \coordinate (w29) at (0.1043,2.0938);
    \coordinate (w30) at (-0.3360,2.2308);
    \coordinate (w31) at (-0.4313,0.3644);
    \fill[hpNeutral!90!hpInk,fill opacity=0.11] (w18)--(w20)--(w23)--(w22)--cycle;
    \fill[hpNeutral!90!hpInk,fill opacity=0.11] (w29)--(w30)--(w28)--(w26)--cycle;
    \fill[hpOchre!90!hpInk,fill opacity=0.11] (w25)--(w29)--(w26)--(w31)--(w18)--(w22)--(w19)--(w16)--cycle;
    \fill[hpOchre!90!hpInk,fill opacity=0.11] (w17)--(w20)--(w18)--(w31)--(w9)--(w12)--(w10)--(w7)--cycle;
    \fill[hpNeutral!90!hpInk,fill opacity=0.11] (w13)--(w15)--(w12)--(w9)--cycle;
    \fill[hpNeutral!90!hpInk,fill opacity=0.11] (w22)--(w23)--(w21)--(w19)--cycle;
    \fill[hpOchre!90!hpInk,fill opacity=0.11] (w8)--(w11)--(w13)--(w9)--(w31)--(w26)--(w28)--(w24)--cycle;
    \fill[hpNeutral!90!hpInk,fill opacity=0.11] (w21)--(w23)--(w20)--(w17)--cycle;
    \fill[hpNeutral!90!hpInk,fill opacity=0.11] (w25)--(w27)--(w30)--(w29)--cycle;
    \fill[hpNeutral!90!hpInk,fill opacity=0.11] (w28)--(w30)--(w27)--(w24)--cycle;
    \fill[hpNeutral!90!hpInk,fill opacity=0.11] (w10)--(w12)--(w15)--(w14)--cycle;
    \fill[hpNeutral!90!hpInk,fill opacity=0.11] (w14)--(w15)--(w13)--(w11)--cycle;
    \fill[hpOchre!64!hpInk,fill opacity=0.66] (w19)--(w21)--(w17)--(w7)--(w2)--(w4)--(w0)--(w16)--cycle;
    \fill[hpOchre!64!hpInk,fill opacity=0.66] (w0)--(w3)--(w1)--(w8)--(w24)--(w27)--(w25)--(w16)--cycle;
    \fill[hpOchre!76!hpInk,fill opacity=0.66] (w1)--(w5)--(w2)--(w7)--(w10)--(w14)--(w11)--(w8)--cycle;
    \fill[hpNeutral!73!hpInk,fill opacity=0.65] (w4)--(w6)--(w3)--(w0)--cycle;
    \fill[hpNeutral!77!hpInk,fill opacity=0.65] (w5)--(w6)--(w4)--(w2)--cycle;
    \fill[hpNeutral!77!hpInk,fill opacity=0.65] (w1)--(w3)--(w6)--(w5)--cycle;
    \draw[hp hidden,draw=hpInk!56,line width=.36pt,dash pattern=on 1.7pt off 1.35pt] (w25)--(w29) (w26)--(w29) (w26)--(w31) (w18)--(w31) (w18)--(w22)
      (w19)--(w22) (w11)--(w13) (w9)--(w13) (w9)--(w31) (w26)--(w28)
      (w24)--(w28) (w17)--(w20) (w18)--(w20) (w9)--(w12) (w10)--(w12)
      (w13)--(w15) (w12)--(w15) (w14)--(w15) (w21)--(w23) (w20)--(w23)
      (w22)--(w23) (w28)--(w30) (w27)--(w30) (w29)--(w30);
    \draw[hp edge,line width=.66pt] (w1)--(w5) (w2)--(w5) (w2)--(w7) (w1)--(w8) (w2)--(w4)
      (w0)--(w4) (w0)--(w16) (w0)--(w3) (w1)--(w3) (w4)--(w6)
      (w3)--(w6) (w5)--(w6);
    \draw[hp silhouette,line width=.92pt] (w7)--(w10) (w10)--(w14) (w11)--(w14) (w8)--(w11) (w16)--(w19)
      (w16)--(w25) (w19)--(w21) (w17)--(w21) (w7)--(w17) (w8)--(w24)
      (w24)--(w27) (w25)--(w27);
    \node[hp label] at (0,-2.55) {$Y_3$ \enspace (5 cubes)};
    \node[font=\footnotesize,text=hpInk] at (0,-3.10) {$DY_3=12I^2+6G_8$};
  \end{scope}
  \begin{scope}[xshift=10.98cm]
    \coordinate (w0) at (1.5876,1.1104);
    \coordinate (w1) at (-0.4498,0.7090);
    \coordinate (w2) at (0.9394,-0.9309);
    \coordinate (w3) at (0.6824,0.7596);
    \coordinate (w4) at (1.1902,0.1527);
    \coordinate (w5) at (0.4371,-0.0037);
    \coordinate (w6) at (0.7871,0.3043);
    \coordinate (w7) at (1.4621,-1.7279);
    \coordinate (w8) at (-0.4066,-2.1600);
    \coordinate (w9) at (0.9253,-1.4513);
    \coordinate (w10) at (0.6304,-2.1057);
    \coordinate (w11) at (1.1228,-1.8540);
    \coordinate (w12) at (0.4145,-2.0182);
    \coordinate (w13) at (0.7367,-2.0403);
    \coordinate (w14) at (-1.6558,1.9467);
    \coordinate (w15) at (-1.0541,0.8741);
    \coordinate (w16) at (-2.3005,0.0197);
    \coordinate (w17) at (-1.6331,1.3785);
    \coordinate (w18) at (-2.0820,1.0520);
    \coordinate (w19) at (-1.8774,0.6461);
    \coordinate (w20) at (-1.9074,1.0431);
    \coordinate (w21) at (-1.5210,-0.8220);
    \coordinate (w22) at (-0.9609,-1.9825);
    \coordinate (w23) at (-2.2645,-0.4885);
    \coordinate (w24) at (-1.4956,-1.4383);
    \coordinate (w25) at (-1.9599,-0.9065);
    \coordinate (w26) at (-1.7644,-1.3350);
    \coordinate (w27) at (-1.7758,-1.2557);
    \coordinate (w28) at (1.8396,1.4345);
    \coordinate (w29) at (1.0741,2.4374);
    \coordinate (w30) at (2.3005,0.9436);
    \coordinate (w31) at (1.6935,1.9988);
    \coordinate (w32) at (2.1583,1.4309);
    \coordinate (w33) at (1.8693,1.7999);
    \coordinate (w34) at (1.9451,1.7742);
    \coordinate (w35) at (1.6960,-1.3778);
    \coordinate (w36) at (0.9972,-0.2868);
    \coordinate (w37) at (2.2682,0.4489);
    \coordinate (w38) at (1.5661,-0.7653);
    \coordinate (w39) at (2.0418,-0.5056);
    \coordinate (w40) at (1.7711,-0.1140);
    \coordinate (w41) at (1.8247,-0.4746);
    \coordinate (w42) at (-1.3549,2.2385);
    \coordinate (w43) at (0.5186,2.5700);
    \coordinate (w44) at (-0.6859,1.7128);
    \coordinate (w45) at (-0.4897,2.5299);
    \coordinate (w46) at (-0.9289,2.2042);
    \coordinate (w47) at (-0.2604,2.3233);
    \coordinate (w48) at (-0.5716,2.3930);
    \coordinate (w49) at (-1.2456,-0.5041);
    \coordinate (w50) at (0.4843,-0.1418);
    \coordinate (w51) at (-0.6756,1.2305);
    \coordinate (w52) at (-0.4479,-0.1856);
    \coordinate (w53) at (-0.8762,0.3160);
    \coordinate (w54) at (-0.2433,0.4431);
    \coordinate (w55) at (-0.5325,0.1903);
    \fill[hpNeutral!90!hpInk,fill opacity=0.11] (w54)--(w55)--(w52)--(w50)--cycle;
    \fill[hpNeutral!90!hpInk,fill opacity=0.11] (w51)--(w53)--(w55)--(w54)--cycle;
    \fill[hpNeutral!90!hpInk,fill opacity=0.11] (w49)--(w52)--(w55)--(w53)--cycle;
    \fill[hpNeutral!90!hpInk,fill opacity=0.11] (w36)--(w38)--(w41)--(w40)--cycle;
    \fill[hpGreen!90!hpInk,fill opacity=0.11] (w44)--(w51)--(w54)--(w50)--(w36)--(w40)--(w37)--(w30)--(w33)--(w29)--(w43)--(w47)--cycle;
    \fill[hpNeutral!90!hpInk,fill opacity=0.11] (w40)--(w41)--(w39)--(w37)--cycle;
    \fill[hpNeutral!90!hpInk,fill opacity=0.11] (w39)--(w41)--(w38)--(w35)--cycle;
    \fill[hpNeutral!90!hpInk,fill opacity=0.11] (w47)--(w48)--(w46)--(w44)--cycle;
    \fill[hpGreen!90!hpInk,fill opacity=0.11] (w38)--(w36)--(w50)--(w52)--(w49)--(w21)--(w24)--(w22)--(w8)--(w10)--(w7)--(w35)--cycle;
    \fill[hpNeutral!90!hpInk,fill opacity=0.11] (w25)--(w27)--(w24)--(w21)--cycle;
    \fill[hpGreen!90!hpInk,fill opacity=0.11] (w46)--(w42)--(w14)--(w18)--(w16)--(w23)--(w25)--(w21)--(w49)--(w53)--(w51)--(w44)--cycle;
    \fill[hpNeutral!90!hpInk,fill opacity=0.11] (w43)--(w45)--(w48)--(w47)--cycle;
    \fill[hpNeutral!90!hpInk,fill opacity=0.11] (w46)--(w48)--(w45)--(w42)--cycle;
    \fill[hpNeutral!90!hpInk,fill opacity=0.11] (w22)--(w24)--(w27)--(w26)--cycle;
    \fill[hpNeutral!90!hpInk,fill opacity=0.11] (w26)--(w27)--(w25)--(w23)--cycle;
    \fill[hpNeutral!90!hpInk,fill opacity=0.11] (w30)--(w32)--(w34)--(w33)--cycle;
    \fill[hpNeutral!90!hpInk,fill opacity=0.11] (w33)--(w34)--(w31)--(w29)--cycle;
    \fill[hpNeutral!85!hpInk,fill opacity=0.65] (w7)--(w10)--(w13)--(w11)--cycle;
    \fill[hpNeutral!88!hpInk,fill opacity=0.65] (w12)--(w13)--(w10)--(w8)--cycle;
    \fill[hpGreen!64!hpInk,fill opacity=0.66] (w30)--(w37)--(w39)--(w35)--(w7)--(w11)--(w9)--(w2)--(w4)--(w0)--(w28)--(w32)--cycle;
    \fill[hpNeutral!72!hpInk,fill opacity=0.65] (w28)--(w31)--(w34)--(w32)--cycle;
    \fill[hpGreen!64!hpInk,fill opacity=0.66] (w28)--(w0)--(w3)--(w1)--(w15)--(w17)--(w14)--(w42)--(w45)--(w43)--(w29)--(w31)--cycle;
    \fill[hpNeutral!83!hpInk,fill opacity=0.65] (w9)--(w11)--(w13)--(w12)--cycle;
    \fill[hpNeutral!86!hpInk,fill opacity=0.65] (w14)--(w17)--(w20)--(w18)--cycle;
    \fill[hpNeutral!88!hpInk,fill opacity=0.65] (w16)--(w18)--(w20)--(w19)--cycle;
    \fill[hpGreen!76!hpInk,fill opacity=0.66] (w19)--(w15)--(w1)--(w5)--(w2)--(w9)--(w12)--(w8)--(w22)--(w26)--(w23)--(w16)--cycle;
    \fill[hpNeutral!83!hpInk,fill opacity=0.65] (w19)--(w20)--(w17)--(w15)--cycle;
    \fill[hpNeutral!73!hpInk,fill opacity=0.65] (w4)--(w6)--(w3)--(w0)--cycle;
    \fill[hpNeutral!76!hpInk,fill opacity=0.65] (w5)--(w6)--(w4)--(w2)--cycle;
    \fill[hpNeutral!76!hpInk,fill opacity=0.65] (w1)--(w3)--(w6)--(w5)--cycle;
    \draw[hp hidden,draw=hpInk!56,line width=.36pt,dash pattern=on 1.7pt off 1.35pt] (w44)--(w51) (w51)--(w54) (w50)--(w54) (w36)--(w50) (w36)--(w40)
      (w37)--(w40) (w30)--(w33) (w29)--(w33) (w43)--(w47) (w44)--(w47)
      (w42)--(w46) (w23)--(w25) (w21)--(w25) (w21)--(w49) (w49)--(w53)
      (w51)--(w53) (w44)--(w46) (w36)--(w38) (w50)--(w52) (w49)--(w52)
      (w21)--(w24) (w22)--(w24) (w35)--(w38) (w25)--(w27) (w24)--(w27)
      (w26)--(w27) (w33)--(w34) (w39)--(w41) (w38)--(w41) (w40)--(w41)
      (w46)--(w48) (w45)--(w48) (w47)--(w48) (w52)--(w55) (w53)--(w55)
      (w54)--(w55);
    \draw[hp edge,line width=.66pt] (w15)--(w19) (w1)--(w15) (w1)--(w5) (w2)--(w5) (w2)--(w9)
      (w9)--(w12) (w8)--(w12) (w16)--(w19) (w7)--(w11) (w9)--(w11)
      (w2)--(w4) (w0)--(w4) (w0)--(w28) (w28)--(w32) (w0)--(w3)
      (w1)--(w3) (w15)--(w17) (w14)--(w17) (w28)--(w31) (w4)--(w6)
      (w3)--(w6) (w5)--(w6) (w10)--(w13) (w11)--(w13) (w12)--(w13)
      (w17)--(w20) (w18)--(w20) (w19)--(w20);
    \draw[hp silhouette,line width=.92pt] (w8)--(w22) (w22)--(w26) (w23)--(w26) (w16)--(w23) (w30)--(w37)
      (w29)--(w43) (w37)--(w39) (w35)--(w39) (w7)--(w35) (w30)--(w32)
      (w14)--(w42) (w14)--(w18) (w16)--(w18) (w42)--(w45) (w43)--(w45)
      (w29)--(w31) (w8)--(w10) (w7)--(w10) (w31)--(w34) (w32)--(w34);
    \node[hp label] at (0,-2.55) {$Z_3$ \enspace (9 cubes)};
    \node[font=\footnotesize,text=hpInk] at (0,-3.10) {$DZ_3=24I^2+6G_{12}$};
  \end{scope}
  \newcommand*{\summandcube}[4]{
    \begin{scope}[shift={#2},scale=#3]
      \coordinate (#1-000) at (-.66,-.53); \coordinate (#1-001) at (-.66,.35);
      \coordinate (#1-010) at (-.24,-.19); \coordinate (#1-011) at (-.24,.69);
      \coordinate (#1-100) at (.24,-.69);  \coordinate (#1-101) at (.24,.19);
      \coordinate (#1-110) at (.66,-.35);  \coordinate (#1-111) at (.66,.53);
      \fill[#4!20] (#1-000)--(#1-100)--(#1-101)--(#1-001)--cycle;
      \fill[#4!52] (#1-100)--(#1-110)--(#1-111)--(#1-101)--cycle;
      \fill[#4!32] (#1-001)--(#1-101)--(#1-111)--(#1-011)--cycle;
      \draw[draw=hpInk!52,line width=.4pt,dash pattern=on 1.1pt off 1pt]
        (#1-000)--(#1-010)--(#1-110) (#1-010)--(#1-011);
      \draw[draw=hpInk,line width=.65pt]
        (#1-000)--(#1-100)--(#1-110)--(#1-111)--(#1-011)--(#1-001)--cycle;
      \draw[draw=hpInk,line width=.52pt] (#1-001)--(#1-101)--(#1-100) (#1-101)--(#1-111);
    \end{scope}}
  \newcommand*{\attachcube}[4][.54]{
    \summandcube{leaf}{#3}{#1}{hpGreen}
    \draw[draw=hpCutOchre!90!hpInk,line width=.8pt,dash pattern=on .65pt off 1.15pt]
      (hub-#2)--(leaf-#4);
    \foreach \point in {hub-#2,leaf-#4}
      \filldraw[fill=hpOchre,draw=hpCutOchre!85!hpInk,line width=.55pt]
        (\point) circle[radius=1.5pt];}
  \begin{scope}[shift={(0,-5.45)}]
    \summandcube{hub}{(.98,.50)}{1}{hpBlue}
    \attachcube[1]{000}{(-.98,-.50)}{111}
  \end{scope}
  \begin{scope}[shift={(5.49,-5.45)}]
    \summandcube{hub}{(0,0)}{1}{hpBlue}
    \attachcube{000}{(-1.40,-.97)}{111}
    \attachcube{011}{(-.60,1.35)}{100}
    \attachcube{101}{(1.45,.89)}{000}
    \attachcube{110}{(1.38,-.97)}{001}
  \end{scope}
  \begin{scope}[shift={(10.98,-5.45)}]
    \summandcube{hub}{(0,0)}{1}{hpBlue}
    \attachcube{000}{(-1.35,-1.05)}{111}
    \attachcube{001}{(-1.37,.93)}{110}
    \attachcube{010}{(-1.82,-.04)}{110}
    \attachcube{011}{(-.27,1.48)}{100}
    \attachcube{100}{(.27,-1.48)}{011}
    \attachcube{101}{(1.82,.04)}{001}
    \attachcube{110}{(1.37,-.93)}{001}
    \attachcube{111}{(1.35,1.05)}{000}
  \end{scope}
\end{tikzpicture}
\caption{Vertex connected sums of squares and cubes. At the top, the
two ochre edges join the surviving paths to form $I^2\mathbin{\#}I^2=G_6$.
Beneath each solid, a dotted line pairs the two vertices removed in one
gluing. The central cube has one marked vertex for $J_3$, four pairwise
nonadjacent vertices for $Y_3$, and all eight for $Z_3$. The three
edges created by the gluing in $J_3$ appear in ochre. The blue hexagons of $J_3$ meet pairwise along these
edges and have no common vertex. The ochre faces of $Y_3$ are octagons, and
the green faces of $Z_3$ are dodecagons.}
\label{fig:low-cube-sums}
\end{figure}

Which polygons can begin an infinite strict family of vertex connected sums
of cubes? In dimension two, gluing $N$ squares produces a $(2N+2)$-gon,
so every even polygon with at least six sides occurs at this first step.
Theorem~\ref{thm:cube-root-classification} shows that only three of them
extend to an infinite strict family. Each determines all the higher generators up to
combinatorial equivalence. In dimension $d\geq2$ their constructions and facet
counts are as follows.
\[
\begin{array}{c|c|l|c}
 f_0(X_2) & X_d & \text{attachment sites on a central } I^d & s(X_d) \\
 \hline
 6  & J_d & \text{one vertex} & 3d \\
 8  & Y_d & \text{all vertices of even coordinate sum} & d(2+2^{d-1}) \\
 12 & Z_d & \text{all vertices} & d(2+2^d)
\end{array}
\]
\Needspace{3\baselineskip}\noindent
To see why the list is so short, consider $X_{d+1}$ for $d\geq2$. Among
its facets there is a nontrivial cube sum built by attaching $d$-cubes
at vertices of a single central $d$-cube. Strictness identifies this
facet with $X_d$. Whenever a coordinate separates two attachment sites, both opposite
facets in that coordinate have type $X_{d-1}$. For a hexagonal root,
each square of the central cube can contain at most one site. Together
these restrictions force equality in the facet bounds of
Theorem~\ref{thm:cube-extremal} throughout every infinite family.

Figure~\ref{fig:low-cube-sums} shows the first gluing of squares and the
three-dimensional members of the three families. A cube attached at a vertex
of a square face adds two sides to that face. Thus the six original faces
of the cube become octagons in $Y_3$ and dodecagons in $Z_3$. Attaching
cubes at just the two endpoints of one edge produces both hexagons and
octagons on the boundary (Figure~\ref{fig:adjacent-cube-sum}).

\FloatBarrier

\section{Differential Polyhedral Rings}\label{sec:basics}

\subsection{Polytopes, Products, and the Facet Derivation}
All polytopes are convex and are considered up to combinatorial
equivalence. Let $\mathcal P_{\mathrm s}$ be the free abelian group on
classes of simple polytopes. Cartesian product makes it a commutative
graded ring; the point $1$ is its unit and the grading is dimension.
We write $I$ for a segment and $G_m$ for an $m$-gon. The facet operator is
\begin{equation}\label{eq:poly-derivation}
 DP=\sum_{M\text{ facet of }P}M,
 \qquad D(PQ)=(DP)Q+P(DQ),\qquad DI=2.
\end{equation}
This is the differential ring introduced by Buchstaber
\cite{Buchstaber,BE}. Its polynomial generators are the
Cartesian-indecomposable classes. Throughout, \emph{indecomposable}
means indecomposable as a Cartesian product of positive-dimensional
polytopes. The differential is unsigned: $D^2$ is usually nonzero.

The divided powers of $D$ and the differential shift operator are
\begin{equation}\label{eq:poly-flow}
 D^{[r]}P=\sum_{\substack{\varnothing\ne F\leq P\\
                    \operatorname{codim}_P F=r}}F,
 \qquad
 \rho_tP=\sum_{\varnothing\ne F\leq P}
              t^{\operatorname{codim}_P F}F.
\end{equation}
They satisfy $D^r=r!D^{[r]}$, $\rho_s\rho_t=\rho_{s+t}$, and
$\rho_t(PQ)=\rho_t(P)\rho_t(Q)$; over $\mathbb Q$, one has
$\rho_t=\exp(tD)$ \cite[Proposition~1.69]{BE}.
The face formula defines the flow over $\mathbb Z$, without dividing
by factorials. In particular,
\begin{equation}\label{eq:iota}
 \iota=\rho_tI=I+2t.
\end{equation}

\begin{definition}\label{def:strict}
A \emph{strict family of polytopes} (or simply a \emph{strict family}) is a sequence $(X_n)_{n\geq0}$ of simple
polytopes such that $X_0=1$, $X_1=I$, $\dim X_n=n$, every $X_n$ with
$n>0$ is indecomposable, and
\[
 R_X=\mathbb Z[X_1,X_2,\ldots]\subseteq\mathcal P_{\mathrm s},
 \qquad D R_X\subseteq R_X.
\]
A family is \emph{flag} if every collection of pairwise intersecting
facets of each member has nonempty total intersection.
\end{definition}

We use the same definition for a \emph{strict family through dimension
$N$}, with generators $X_1,\ldots,X_N$ and their $D$-stable subring.
Thus the indecomposable generator in each positive degree under
consideration is unique. For each $j\geq1$, every nonempty face of
$X_n$ of codimension $j$ occurs with positive coefficient in $D^jX_n$.
Since products of the generators span the subring and polytope types
form a basis of the ambient ring, each such face is a product of
lower-dimensional members. In particular the two-faces are squares
or copies of $X_2$. The quadrilateral $I^2$ is decomposable, and a
triangle fails the flag condition. Hence a strict flag family starts
with a polygon having at least five edges.

\subsection{Facet Nesting in Strict Families}\label{sec:strict}
The restriction on possible face types has an existence consequence
when combined with the following geometric lemma. Its proof uses
the graph reconstruction theorem for simple polytopes
\cite{BlindMani1987,Kalai1988}.

\begin{lemma}[An indecomposable facet]\label{lem:prime-facet}
Every Cartesian-indecomposable simple polytope of dimension at least two
has a Cartesian-indecomposable facet.
\end{lemma}

\begin{proof}
Suppose that $P$ is a counterexample of dimension $n$, and choose a
Cartesian-indecomposable proper face $F$ of maximum dimension $k$.
Edges are indecomposable, so
$1\leq k\leq n-2$.  We first observe that whenever a proper face $H$
contains an indecomposable $k$-face $F'$, the face $F'$ is a full Cartesian
factor of $H$.  Indeed, factor $H$ into indecomposable polytopes.  Its
factors occur as proper faces of $P$, so their dimensions are at most $k$.
As an indecomposable face of their product, $F'$ lies in one factor,
which must therefore have dimension exactly $k$ and equal $F'$.
In particular, every $(k+1)$-face containing $F'$ is $F'\times I$.

We use the canonical connection on the edge-stars of a simple polytope,
dual to the facet perspectivities of \cite[Section~4]{Joswig}.
Along an edge $vw$, it sends $vw$ to $wv$, and sends any other edge at
$v$ to the other edge at $w$ in their common two-face.  At a vertex of
$F$, mark the $k$ edges lying in $F$ and transport this marked set along
edge paths.  Across an edge in the current $F$-copy, its marked set
remains the edge-star of that face.  Across any other edge, the prism
observation transports it to the opposite $F$-copy.  Thus every
transported set is the edge-star of an indecomposable $k$-face.

Transport around every two-face $C$ preserves the marked set.  To check
this, let $F'$ be the current $k$-face at a vertex of $C$.  If both
directions of $C$ belong to $F'$, then $C\subset F'$.  If exactly one
belongs to $F'$, then $C$ is a mixed square in a prism $F'\times I$.
If neither belongs to $F'$, let $H$ be the $(k+2)$-face generated by
these two directions and the directions of $F'$.  When $H$ is proper,
the preceding observation gives $H=F'\times R$, with $\dim R=2$, and
$C$ is an $R$-slice.  When $H=P$, we have $k=n-2$, and the marked set
is the complement of the two directions of $C$; the connection
preserves this complement around $C$.  These cases prove the claim.
The two-skeleton of $P$ is simply connected, so transport is
path-independent as a set.

Consequently the edges have two globally consistent colors, according
to whether they are marked.  At each vertex the edges of either color
span a face.  Connection invariance shows that each monochromatic
component is precisely the graph of that face.  Components of opposite
colors meet in at most one vertex, since their intersection is a face
and cannot contain an edge of both colors.  They also meet in at least
one vertex: in any path between them, consecutive edges of different
colors can be interchanged across the mixed square they span, placing
all edges of the first color before those of the second.  The
transition vertex lies in both components. Fix a component of each
color. Project each vertex to the intersection of its component of the
other color with the fixed component. Sliding an edge across mixed
squares along a path of the other color projects it to an edge of the
same color. Reversing the slides lifts every such edge at each vertex
over its initial endpoint. Hence the graph
of $P$ is the Cartesian product of the graphs of $F$ and a face $Q$ of
dimension $n-k$.  By the graph reconstruction theorem for simple
polytopes \cite{Kalai1988}, $P\cong F\times Q$, a contradiction.
\end{proof}

\begin{proposition}[Indecomposable faces of a product]\label{prop:indecomposable-factor-slice}
Let $P$ be a decomposable convex polytope. Every positive-dimensional
indecomposable face $F$ of $P$ lies in a unique inclusion-maximal
indecomposable face of $P$. In any decomposition of $P$ into
indecomposable factors, this maximal face is a copy of one whole factor
with all other coordinates fixed at vertices.
\end{proposition}

\begin{proof}
Write $P\cong P_1\times\cdots\times P_s$, where $s\geq2$ and the $P_i$
are positive-dimensional and indecomposable. Every nonempty face is a
product of faces. Since $F$ is indecomposable and positive-dimensional,
exactly one of its coordinates, say $F_i$, has positive dimension.
Enlarging $F_i$ to $P_i$ gives the proper indecomposable face
\[
 \{v_1\}\times\cdots\times\{v_{i-1}\}\times P_i
       \times\{v_{i+1}\}\times\cdots\times\{v_s\},
\]
where $v_j$ is the vertex fixed by $F$ in coordinate $j\ne i$.
Every indecomposable face containing $F$ has positive dimension in
coordinate $i$ and must therefore fix the same vertices in all other
coordinates. Hence it is contained in the displayed face.
\end{proof}

\begin{corollary}[The prism over an indecomposable facet]\label{cor:indecomposable-facet-prism}
Let $P$ be a convex polytope with a Cartesian-indecomposable facet $F$.
Then either $P$ is Cartesian-indecomposable or $P$ is combinatorially
isomorphic to $F\times I$, with $F$ as one of its bases.
\end{corollary}

\begin{proof}
Suppose $P$ is decomposable. Then $\dim P\geq2$, so $F$ has positive
dimension. As a facet, $F$ is maximal among proper faces of $P$.
By Proposition~\ref{prop:indecomposable-factor-slice}, $F$ is a copy
of an entire Cartesian factor, with all other coordinates fixed at
vertices. Since $F$ has codimension one, the remaining factors have
total dimension one and hence consist of a single segment.
\end{proof}

\begin{corollary}[Splitting off a prescribed face]\label{cor:prescribed-face-factor}
Let $F$ be an indecomposable face of maximum dimension among the proper
indecomposable faces of a simple $n$-polytope $P$, where $n\geq2$.
If $\operatorname{codim}_P F\geq2$, there exist a face $Q$ of $P$, a
vertex $q_0$ of $Q$, and a combinatorial isomorphism
$P\cong F\times Q$ carrying the given face $F$ onto $F\times\{q_0\}$.
\end{corollary}

\begin{proof}
By maximality of $\dim F$, every facet of $P$ is decomposable.
Lemma~\ref{lem:prime-facet} implies that $P$ is decomposable.
The factor copy containing $F$ in
Proposition~\ref{prop:indecomposable-factor-slice} is itself a proper
indecomposable face, so it equals $F$. Fixing a vertex in this factor
gives the complementary face $Q$. The coordinates fixed by $F$ specify
the vertex $q_0$ of $Q$.
\end{proof}

In Corollary~\ref{cor:prescribed-face-factor}, inclusion-maximality
alone cannot replace the assumption that $F$ has maximum dimension
among the proper indecomposable faces. Truncate one vertex of a cube and take an edge incident
with the opposite vertex. Its two incident facets are still squares,
so the edge is inclusion-maximal among proper indecomposable faces.
The truncated cube itself is indecomposable. A decomposable
three-polytope is a polygonal prism, whereas the truncation has both
a triangular facet and a pentagonal facet.

\begin{remark}[Minkowski sums]\label{rem:minkowski-facets}
A polytope $P$ is \emph{Minkowski indecomposable} if every Minkowski
summand of $P$ is a translate of $\lambda P$ for some $\lambda\geq0$.
Smilansky~\cite{Smilansky1986} constructed a Minkowski-indecomposable
$4$-polytope all of whose facets are Minkowski decomposable.
Under the simplicity hypothesis of Lemma~\ref{lem:prime-facet}, the
Minkowski analogue does hold. By Shephard's theorem
\cite[Result~(15)]{Shephard1963}, every simple Minkowski-indecomposable
polytope is a simplex, and its facets are again simplices, hence
Minkowski indecomposable.

The prescribed-face conclusion of Corollary~\ref{cor:prescribed-face-factor}
can fail for Minkowski sums even when $P$ is simple. Let $P$ be the
frustum obtained by cutting off the apex of a right square pyramid
with a plane parallel to its base. All six facets are quadrilaterals,
so they are Minkowski decomposable by the same theorem. Thus any
lateral edge $E$ is a Minkowski-indecomposable proper face of maximum
dimension. It is the only edge of $P$ in its direction. If a segment
parallel to $E$ were a Minkowski summand of $P$, the fiber over each
vertex of the polygon obtained by projecting $P$ along $E$ would be
an edge parallel to $E$. Hence $E$ cannot be a summand.
\end{remark}

\begin{corollary}[Strictness implies facet nesting]\label{cor:facet-nesting}
Let $(X_n)$ be a strict family of Cartesian-indecomposable simple
polytopes, with one generator in each positive dimension.
For every $n\geq2$, the polytope $X_n$ has a facet combinatorially
equivalent to $X_{n-1}$.
\end{corollary}

\begin{proof}
Strictness makes every facet a product of the family generators.
Lemma~\ref{lem:prime-facet} supplies an indecomposable facet, so that product consists
of one positive-dimensional factor, necessarily $X_{n-1}$.
\end{proof}

This gives a choice of predecessor facet at every stage. Later, when two
disjoint predecessor facets are needed, we impose that additional
hypothesis explicitly.

\begin{corollary}[Moment-angle manifolds of a strict family]
\label{cor:strict-tower-topology}
Let $(X_n)$ be any strict family of simple polytopes. Choosing an
identification of $X_j$ with a facet of $X_{j+1}$ for every $j\geq1$
gives embeddings of moment-angle manifolds
\begin{equation}\label{eq:moment-angle-tower}
 \mathbb{S}^3\cong\mathcal Z_{X_1}\hookrightarrow\mathcal Z_{X_2}
 \hookrightarrow\mathcal Z_{X_3}\hookrightarrow\cdots .
\end{equation}
Suppose now that the chosen facet links are full subcomplexes of
the ambient dual boundaries, as holds in every flag family.
Then the restriction maps form an inverse system of split epimorphisms
of cohomology rings. For $d<n$, let $i_{d,n}$ be the composite embedding
and $r_{d,n}$ the composite of the successive retractions. For every defined
rational Massey product of length $k\geq3$ on $\mathcal Z_{X_d}$,
\[
 i_{d,n}^{*}\bigl\langle r_{d,n}^{*}a_1,\ldots,r_{d,n}^{*}a_k\bigr\rangle
      =\langle a_1,\ldots,a_k\rangle
\]
as sets of cohomology classes. In particular, a product excluding
zero at stage $d$ excludes zero on the lifted inputs at every stage
$n\geq d$.
\end{corollary}

\begin{proof}
Corollary~\ref{cor:facet-nesting} supplies the facets.
Buchstaber and Limonchenko's face embeddings give
\eqref{eq:moment-angle-tower} for simple polytopes
\cite[Construction~2.22]{BuchstaberLimonchenko2019}. In the dual
nerve of $X_{j+1}$ the nerve of the chosen facet is the link of its
vertex. When this link is full on its vertices, projection onto the
corresponding coordinates gives a retraction in the polyhedral product
model. Every vertex link in a flag complex is full
\cite[Proposition~2.26 and Theorem~2.31]{BuchstaberLimonchenko2019}.
It follows that $i_{d,n}^{*}r_{d,n}^{*}=\mathrm{id}$.
Restriction of a defining system upstairs gives a defining system
downstairs. Conversely, every defining system downstairs pulls back
along $r_{d,n}$, and its value is recovered under $i_{d,n}^{*}$.
These two observations give the asserted equality.
\end{proof}

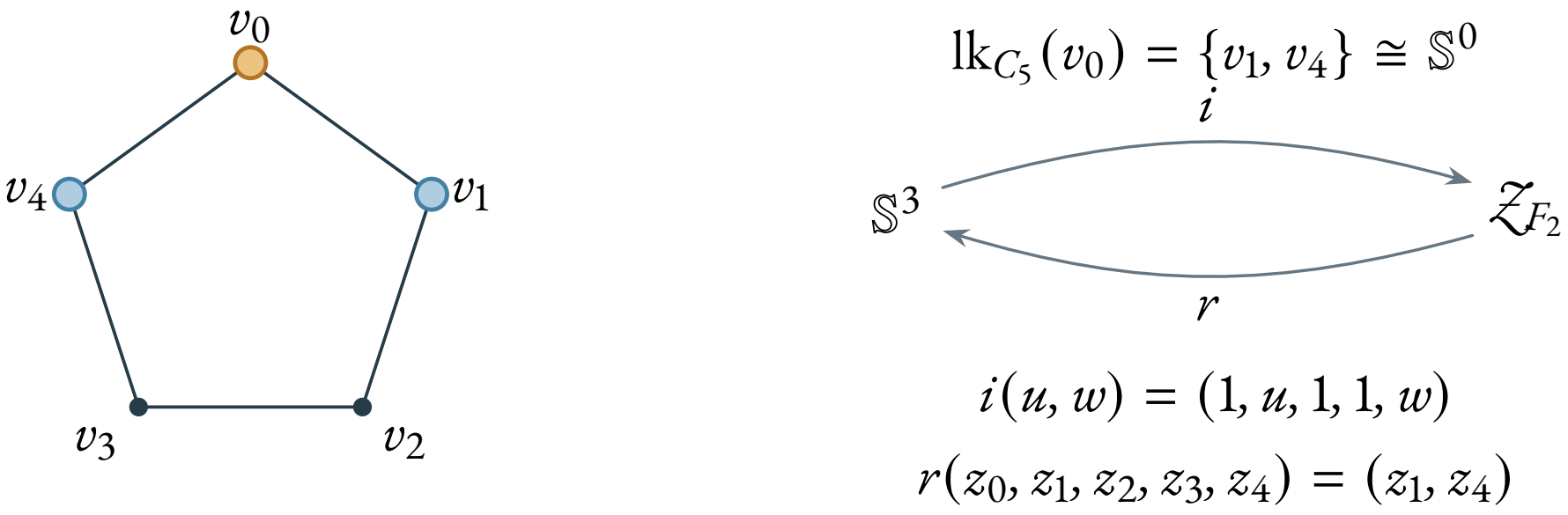
\begin{figure}[!htb]
\centering\small
\begin{tikzpicture}[font=\small,line join=round,line cap=round]
  \begin{scope}[shift={(0,.12)}]
    \foreach \v/\a in {0/90,1/18,2/-54,3/-126,4/162}
      \coordinate (p\v) at (\a:1.43);
    \draw[hp edge] (p0)--(p1)--(p2)--(p3)--(p4)--cycle;
    \foreach \v in {2,3} \fill[hpInk] (p\v) circle (2pt);
    \foreach \v in {1,4}
      \filldraw[draw=hpCutBlue,fill=hpBlue,line width=.9pt] (p\v) circle (3.3pt);
    \filldraw[draw=hpCutOchre,fill=hpOchre,line width=.9pt] (p0) circle (3.3pt);
    \node[above] at (p0) {$v_0$};
    \node[right] at (p1) {$v_1$};
    \node[below right] at (p2) {$v_2$};
    \node[below left] at (p3) {$v_3$};
    \node[left] at (p4) {$v_4$};
  \end{scope}
  \node at (7.25,1.62) {$\operatorname{lk}_{C_5}(v_0)=\{v_1,v_4\}\cong \mathbb{S}^0$};
  \node (small) at (4.85,.45) {$\mathbb{S}^3$};
  \node (large) at (9.6,.45) {$\mathcal Z_{F_2}$};
  \draw[hp arrow] (small.25) to[bend left=16] node[above] {$i$} (large.155);
  \draw[hp arrow] (large.205) to[bend left=16] node[below] {$r$} (small.-25);
  \node at (7.25,-.96) {$i(u,w)=(1,u,1,1,w)$};
  \node at (7.25,-1.58) {$r(z_0,z_1,z_2,z_3,z_4)=(z_1,z_4)$};
\end{tikzpicture}
\caption{The two blue neighbors of $v_0$ span a full copy of $\mathbb{S}^0$ in the pentagon nerve. Projection onto their disk coordinates gives $r$, with $r\circ i=\mathrm{id}_{\mathbb{S}^3}$.}
\label{fig:pentagon-retract}
\end{figure}

Figure~\ref{fig:pentagon-retract} gives the coordinate maps for an edge of the pentagon $F_2$.

A nontrivial triple product of rational degree-three classes, each
supported on a single pair of disjoint facets, exists precisely when
the facet intersection graph contains an induced copy of one of the
eight graphs in \cite[Theorem and Figure~1]{GrbicLinton}.
For arbitrary rational degree-three inputs, Corollary~\ref{cor:strict-tower-topology}
shows that the dimensions admitting a nontrivial triple product in a
strict flag family form either the empty set or a tail
$\{d,d+1,d+2,\ldots\}$.

\FloatBarrier

\subsection{An Obstruction to Extending the Pentagonal Root}\label{sec:dodecahedron}

Facet nesting tells us what an extension must contain. Closure also
restricts the types of its lower-dimensional faces, and these
restrictions can prevent an extension altogether. Consider a pentagonal
root followed by the dodecahedron $\mathrm{Dod}$. The regular
$120$-cell shows that this choice extends through dimension four.
To test the next dimension, only the three-dimensional face types
are needed.

\begin{lemma}\label{lem:pentagonal-product}
Let $P$ be a simple polytope of dimension at least three. If every
three-dimensional face of $P$ is a cube, a pentagonal prism, or a
dodecahedron, then $P$ is a Cartesian product of intervals and polytopes
all of whose two-dimensional faces are pentagons.
\end{lemma}

\begin{proof}
At a vertex, join two incident edge directions when they span a pentagon.
Every three directions induce zero, one, or three edges, according to
the type of their three-face. Thus this graph is a disjoint union of
cliques, which we call blocks.

Figure~\ref{fig:pentagonal-directions} records these incidences at a marked vertex of each solid.

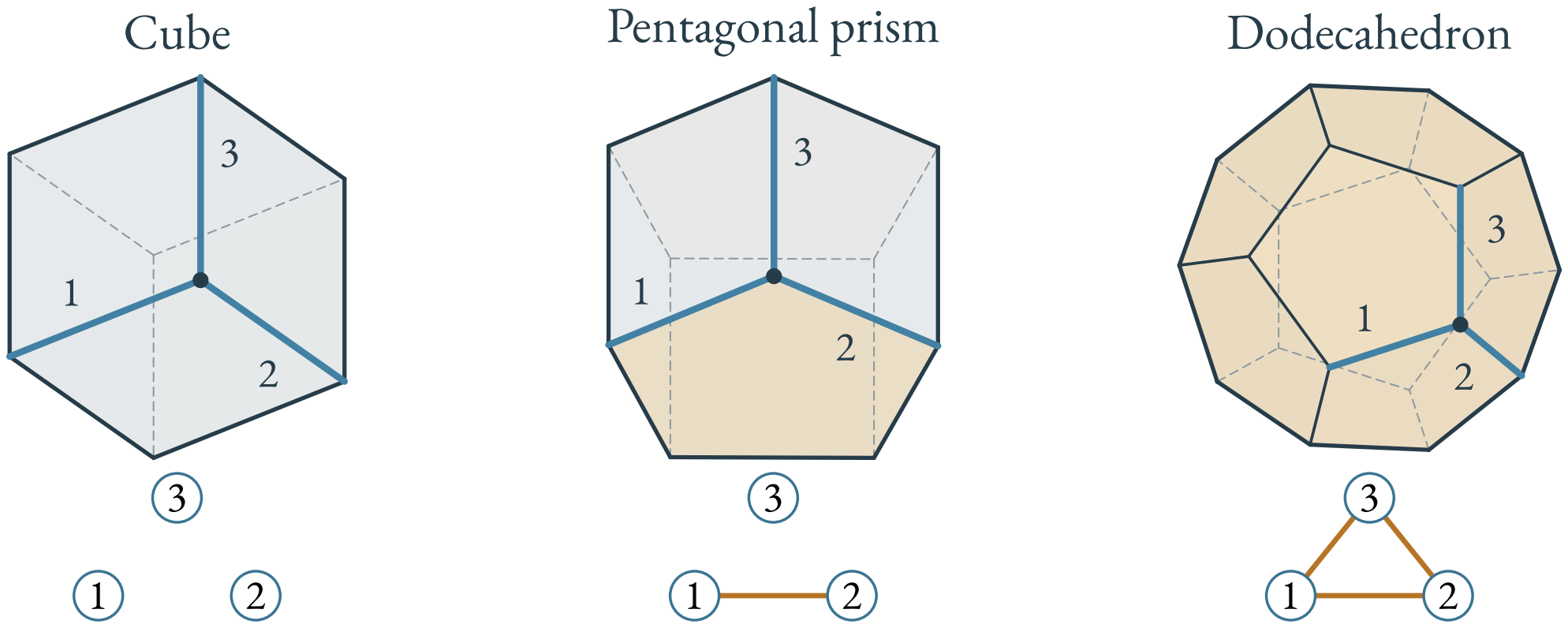
\begin{figure}[!htb]
\centering\small
\begin{tikzpicture}[x=1cm,y=1cm,line cap=round,line join=round]
  \begin{scope}[xshift=0.0cm]
    \coordinate (v0) at (-0.1973,0.1050);
    \coordinate (v1) at (-0.1973,-1.5950);
    \coordinate (v2) at (-1.4043,0.9547);
    \coordinate (v3) at (-1.4043,-0.7453);
    \coordinate (v4) at (1.4043,0.7453);
    \coordinate (v5) at (1.4043,-0.9547);
    \coordinate (v6) at (0.1973,1.5950);
    \coordinate (v7) at (0.1973,-0.1050);
    \fill[hpNeutral!75!hpInk,fill opacity=0.11] (v1)--(v0)--(v4)--(v5)--cycle;
    \fill[hpNeutral!77!hpInk,fill opacity=0.11] (v4)--(v0)--(v2)--(v6)--cycle;
    \fill[hpNeutral!77!hpInk,fill opacity=0.11] (v2)--(v0)--(v1)--(v3)--cycle;
    \fill[hpNeutral!91!hpInk,fill opacity=0.4] (v5)--(v4)--(v6)--(v7)--cycle;
    \fill[hpNeutral!91!hpInk,fill opacity=0.4] (v3)--(v1)--(v5)--(v7)--cycle;
    \fill[hpNeutral!93!hpInk,fill opacity=0.4] (v6)--(v2)--(v3)--(v7)--cycle;
    \draw[hp hidden,draw=hpInk!52,line width=.39pt] (v0)--(v2) (v0)--(v1) (v0)--(v4);
    \draw[hp edge] (v5)--(v7) (v3)--(v7) (v6)--(v7);
    \draw[hp silhouette] (v1)--(v3) (v2)--(v3) (v4)--(v5) (v1)--(v5) (v2)--(v6) (v4)--(v6);
    \draw[hpCutBlue,line width=1.6pt] (v7)--(v3);
    \node[font=\footnotesize,text=hpInk,inner sep=.4pt] at (-.883,-.208) {$1$};
    \draw[hpCutBlue,line width=1.6pt] (v7)--(v5);
    \node[font=\footnotesize,text=hpInk,inner sep=.4pt] at (.766,-.888) {$2$};
    \draw[hpCutBlue,line width=1.6pt] (v7)--(v6);
    \node[font=\footnotesize,text=hpInk,inner sep=.4pt] at (.442,.959) {$3$};
    \fill[hpInk] (v7) circle[radius=1.9pt];
    \node[hp label] at (0,1.98) {Cube};
    \coordinate (g1) at (-0.66,-2.75);
    \coordinate (g2) at (0.66,-2.75);
    \coordinate (g3) at (0,-1.93);
    \node[circle,fill=white,draw=hpCutBlue!90!black,line width=.65pt,inner sep=.9pt,minimum size=4.1mm,font=\footnotesize] at (g1) {$1$};
    \node[circle,fill=white,draw=hpCutBlue!90!black,line width=.65pt,inner sep=.9pt,minimum size=4.1mm,font=\footnotesize] at (g2) {$2$};
    \node[circle,fill=white,draw=hpCutBlue!90!black,line width=.65pt,inner sep=.9pt,minimum size=4.1mm,font=\footnotesize] at (g3) {$3$};
  \end{scope}
  \begin{scope}[xshift=5.0cm]
    \coordinate (v0) at (0.0059,1.5950);
    \coordinate (v1) at (-1.3815,1.0190);
    \coordinate (v2) at (-0.8633,0.0775);
    \coordinate (v3) at (0.8443,0.0717);
    \coordinate (v4) at (1.3815,1.0096);
    \coordinate (v5) at (0.0059,-0.0717);
    \coordinate (v6) at (-1.3815,-0.6478);
    \coordinate (v7) at (-0.8633,-1.5892);
    \coordinate (v8) at (0.8443,-1.5950);
    \coordinate (v9) at (1.3815,-0.6571);
    \fill[hpNeutral!73!hpInk,fill opacity=0.11] (v7)--(v2)--(v3)--(v8)--cycle;
    \fill[hpOchre!76!hpInk,fill opacity=0.11] (v2)--(v1)--(v0)--(v4)--(v3)--cycle;
    \fill[hpNeutral!81!hpInk,fill opacity=0.11] (v9)--(v8)--(v3)--(v4)--cycle;
    \fill[hpNeutral!81!hpInk,fill opacity=0.11] (v6)--(v1)--(v2)--(v7)--cycle;
    \fill[hpOchre!92!hpInk,fill opacity=0.4] (v8)--(v9)--(v5)--(v6)--(v7)--cycle;
    \fill[hpNeutral!93!hpInk,fill opacity=0.4] (v9)--(v4)--(v0)--(v5)--cycle;
    \fill[hpNeutral!93!hpInk,fill opacity=0.4] (v6)--(v5)--(v0)--(v1)--cycle;
    \draw[hp hidden,draw=hpInk!52,line width=.39pt] (v2)--(v7) (v2)--(v3) (v3)--(v8) (v3)--(v4) (v1)--(v2);
    \draw[hp edge] (v5)--(v9) (v5)--(v6) (v0)--(v5);
    \draw[hp silhouette] (v7)--(v8) (v8)--(v9) (v4)--(v9) (v1)--(v6) (v6)--(v7) (v0)--(v1) (v0)--(v4);
    \draw[hpCutBlue,line width=1.6pt] (v5)--(v6);
    \node[font=\footnotesize,text=hpInk,inner sep=.4pt] at (-1.104,-.196) {$1$};
    \draw[hpCutBlue,line width=1.6pt] (v5)--(v9);
    \node[font=\footnotesize,text=hpInk,inner sep=.4pt] at (.608,-.667) {$2$};
    \draw[hpCutBlue,line width=1.6pt] (v5)--(v0);
    \node[font=\footnotesize,text=hpInk,inner sep=.4pt] at (.251,.972) {$3$};
    \fill[hpInk] (v5) circle[radius=1.9pt];
    \node[hp label] at (0,1.98) {Pentagonal prism};
    \coordinate (g1) at (-0.66,-2.75);
    \coordinate (g2) at (0.66,-2.75);
    \coordinate (g3) at (0,-1.93);
    \draw[hpCutOchre,line width=1.25pt] (g1)--(g2);
    \node[circle,fill=white,draw=hpCutBlue!90!black,line width=.65pt,inner sep=.9pt,minimum size=4.1mm,font=\footnotesize] at (g1) {$1$};
    \node[circle,fill=white,draw=hpCutBlue!90!black,line width=.65pt,inner sep=.9pt,minimum size=4.1mm,font=\footnotesize] at (g2) {$2$};
    \node[circle,fill=white,draw=hpCutBlue!90!black,line width=.65pt,inner sep=.9pt,minimum size=4.1mm,font=\footnotesize] at (g3) {$3$};
  \end{scope}
  \begin{scope}[xshift=10.0cm]
    \coordinate (v0) at (-0.7621,0.4778);
    \coordinate (v1) at (-1.2769,-0.9558);
    \coordinate (v2) at (-0.4980,1.5278);
    \coordinate (v3) at (-1.0128,0.0942);
    \coordinate (v4) at (1.0128,-0.0942);
    \coordinate (v5) at (0.4980,-1.5278);
    \coordinate (v6) at (1.2769,0.9558);
    \coordinate (v7) at (0.7621,-0.4778);
    \coordinate (v8) at (0.3348,0.8354);
    \coordinate (v9) at (-0.4980,-1.4843);
    \coordinate (v10) at (0.4980,1.4843);
    \coordinate (v11) at (-0.3348,-0.8354);
    \coordinate (v12) at (-1.2769,0.9058);
    \coordinate (v13) at (1.5950,-0.0197);
    \coordinate (v14) at (-1.5950,0.0197);
    \coordinate (v15) at (1.2769,-0.9058);
    \coordinate (v16) at (-0.7621,-0.6727);
    \coordinate (v17) at (-0.3348,1.0262);
    \coordinate (v18) at (0.3348,-1.0262);
    \coordinate (v19) at (0.7621,0.6727);
    \fill[hpOchre!71!hpInk,fill opacity=0.11] (v18)--(v16)--(v0)--(v8)--(v4)--cycle;
    \fill[hpOchre!77!hpInk,fill opacity=0.11] (v10)--(v8)--(v0)--(v12)--(v2)--cycle;
    \fill[hpOchre!78!hpInk,fill opacity=0.11] (v14)--(v12)--(v0)--(v16)--(v1)--cycle;
    \fill[hpOchre!78!hpInk,fill opacity=0.11] (v6)--(v13)--(v4)--(v8)--(v10)--cycle;
    \fill[hpOchre!79!hpInk,fill opacity=0.11] (v5)--(v9)--(v1)--(v16)--(v18)--cycle;
    \fill[hpOchre!79!hpInk,fill opacity=0.11] (v5)--(v18)--(v4)--(v13)--(v15)--cycle;
    \fill[hpOchre!89!hpInk,fill opacity=0.4] (v3)--(v17)--(v2)--(v12)--(v14)--cycle;
    \fill[hpOchre!89!hpInk,fill opacity=0.4] (v6)--(v10)--(v2)--(v17)--(v19)--cycle;
    \fill[hpOchre!90!hpInk,fill opacity=0.4] (v3)--(v14)--(v1)--(v9)--(v11)--cycle;
    \fill[hpOchre!90!hpInk,fill opacity=0.4] (v15)--(v13)--(v6)--(v19)--(v7)--cycle;
    \fill[hpOchre!91!hpInk,fill opacity=0.4] (v11)--(v9)--(v5)--(v15)--(v7)--cycle;
    \fill[hpOchre!97!hpInk,fill opacity=0.4] (v19)--(v17)--(v3)--(v11)--(v7)--cycle;
    \draw[hp hidden,draw=hpInk!52,line width=.39pt] (v0)--(v12) (v0)--(v16) (v1)--(v16) (v8)--(v10) (v0)--(v8) (v16)--(v18) (v4)--(v8) (v4)--(v18) (v5)--(v18) (v4)--(v13);
    \draw[hp edge] (v3)--(v17) (v2)--(v17) (v3)--(v14) (v9)--(v11) (v3)--(v11) (v17)--(v19) (v6)--(v19) (v7)--(v11) (v7)--(v19) (v7)--(v15);
    \draw[hp silhouette] (v12)--(v14) (v1)--(v14) (v2)--(v12) (v2)--(v10) (v1)--(v9) (v5)--(v9) (v6)--(v10) (v6)--(v13) (v5)--(v15) (v13)--(v15);
    \draw[hpCutBlue,line width=1.6pt] (v7)--(v11);
    \node[font=\footnotesize,text=hpInk,inner sep=.4pt] at (-.036,-.422) {$1$};
    \draw[hpCutBlue,line width=1.6pt] (v7)--(v15);
    \node[font=\footnotesize,text=hpInk,inner sep=.4pt] at (.792,-.912) {$2$};
    \draw[hpCutBlue,line width=1.6pt] (v7)--(v19);
    \node[font=\footnotesize,text=hpInk,inner sep=.4pt] at (1.067,.326) {$3$};
    \fill[hpInk] (v7) circle[radius=1.9pt];
    \node[hp label] at (0,1.98) {Dodecahedron};
    \coordinate (g1) at (-0.66,-2.75);
    \coordinate (g2) at (0.66,-2.75);
    \coordinate (g3) at (0,-1.93);
    \draw[hpCutOchre,line width=1.25pt] (g1)--(g2);
    \draw[hpCutOchre,line width=1.25pt] (g1)--(g3);
    \draw[hpCutOchre,line width=1.25pt] (g2)--(g3);
    \node[circle,fill=white,draw=hpCutBlue!90!black,line width=.65pt,inner sep=.9pt,minimum size=4.1mm,font=\footnotesize] at (g1) {$1$};
    \node[circle,fill=white,draw=hpCutBlue!90!black,line width=.65pt,inner sep=.9pt,minimum size=4.1mm,font=\footnotesize] at (g2) {$2$};
    \node[circle,fill=white,draw=hpCutBlue!90!black,line width=.65pt,inner sep=.9pt,minimum size=4.1mm,font=\footnotesize] at (g3) {$3$};
  \end{scope}
\end{tikzpicture}
\caption{The graph of edge directions at the marked vertex. Join $i$ and $j$ when the two directions lie in a common pentagonal face. In the prism only $1$ and $2$ lie in its pentagonal base. The three possible graphs have zero, one, or three edges, so edges $12$ and $23$ always force $13$.}
\label{fig:pentagonal-directions}
\end{figure}

An edge transports incident directions to its other endpoint: each
other direction is continued through the unique two-face containing it
and the edge. Inspection in the three allowed three-faces shows that
transport preserves blocks. A direction transverse to a two-face
$C$ and the two directions of $C$ span a unique three-face. Within
that three-face the transverse direction is uniquely determined at
each vertex of $C$, so it returns to itself around $C$. The two
directions tangent to $C$ return individually around a square and
are exchanged around a pentagon, where they belong to the same block. Consequently transport has trivial
permutation on blocks around every two-face. The two-skeleton of a
convex polytope of dimension at least three is simply connected, so
the blocks have consistent labels throughout $P$.

For a set $S$ of labels, its edge-connected components are faces.
Indeed, at a vertex the directions with labels in $S$ span a unique
face, and transport along this face preserves precisely those
directions. Its connected graph therefore equals the entire
$S$-component. Split the labels into nonempty sets $S,T$.
An $S$-component and a $T$-component meet in at most one vertex,
since a positive-dimensional intersection would contain an edge.
They meet in at least one: take a path between the two components
and interchange consecutive $T,S$ steps across their square until
all $S$ steps precede all $T$ steps. The transition vertex lies in
both components.

Fix one component of each kind. Sliding edges across mixed squares
identifies the graphs of all components of the same kind. The unique
intersections just proved consequently identify the graph of $P$
with the Cartesian product of these two face graphs. The reconstruction
theorem for simple polytopes \cite{BlindMani1987,Kalai1988} identifies $P$ with the
corresponding product of faces. Repeat this splitting. A factor with
one block has only pentagonal two-faces, or is an interval.
\end{proof}

\begin{theorem}\label{thm:dodecahedral-obstruction}
There is no strict family of Cartesian-indecomposable simple polytopes
through dimension five with
\[
 X_1=I,\qquad X_2=G_5,\qquad X_3=\mathrm{Dod}.
\]
\end{theorem}

\begin{proof}
Strictness makes every three-face of $X_5$ a cube, a pentagonal prism,
or a dodecahedron. Apply Lemma~\ref{lem:pentagonal-product}.
There is no simple five-polytope $Q$ all of whose two-faces are
pentagons: counting vertex--two-face incidences gives
$5f_2(Q)=10f_0(Q)$, whereas the five-dimensional Dehn--Sommerville
identity \cite{Ziegler} gives
\[
 f_2(Q)-2f_0(Q)=2f_4(Q)-4.
\]
It would follow that $f_4(Q)=2$. A higher-dimensional example would
have an impossible five-face. Thus every factor provided by the
lemma has dimension at most four, and $X_5$ is decomposable.
\end{proof}

Consequently a dodecahedron cannot occur as a three-face of any member
of an infinite strict family. Its indecomposability would identify it
with $X_3$, and its pentagonal facets would identify $X_2$ with $G_5$,
giving the excluded initial sequence.

\subsection{The Simplicial Enlargement}
Let $\B$ be the free abelian group on isomorphism classes of finite
abstract simplicial complexes, with multiplication given by join.
We allow $\one=\{\varnothing\}$, the unit of dimension $-1$, exclude
the void complex, and retain no ghost vertices. Addition is formal
addition. The Ayzenberg--Buchstaber derivation is
\begin{equation}\label{eq:link-derivation}
 DK=\sum_{v\in V(K)}\lk_Kv,
 \qquad D(K*L)=(DK)*L+K*(DL).
\end{equation}
The nerve of a simple polytope is the complex of its intersecting
facets. It gives an injective differential ring homomorphism
\begin{equation}\label{eq:nerve-map}
 N:\mathcal P_{\mathrm s}\hookrightarrow\B,
 \qquad N(PQ)=N(P)*N(Q),\qquad N(DP)=DN(P).
\end{equation}
We use $D$ for both unsigned derivations because the nerve intertwines
them. These facts are established in \cite[Section~3]{AB}. If a geometric
polar is chosen, then $N(P)=\partial(P^*)$.
The grading on $\B$ is $\deg K=\dim K+1$; $D$ has degree $-1$ on
pure complexes, but need not be homogeneous on nonpure ones.

For later use, retain the integral class-valued link operators
\begin{equation}\label{eq:higher-links}
 D^{[r]}K=\sum_{\substack{\sigma\in K\\|\sigma|=r}}\lk_K\sigma,
 \qquad T_tK=\sum_{\sigma\in K}t^{|\sigma|}\lk_K\sigma.
\end{equation}
The face decomposition of a join and the identity
$\lk_{\lk_K\sigma}\tau=\lk_K(\sigma\cup\tau)$ give
\begin{equation}\label{eq:hs-identities}
 D^{[r]}(KL)=\sum_{i+j=r}D^{[i]}K\,D^{[j]}L,
 \qquad D^{[r]}D^{[s]}=\binom{r+s}{r}D^{[r+s]}.
\end{equation}
Indeed, a face of size $r+s$ has $\binom{r+s}{s}$ choices of its
first $s$ vertices. Consequently $T_t$ is a ring homomorphism,
$T_sT_t=T_{s+t}$, and $N\rho_t=T_tN$ on polytopes.
Over $\mathbb Q$, $T_t=\exp(tD)$.
These formulas retain the complex classes in the face-link calculus
of \cite{AB}.

\begin{proposition}[Positive closure criterion]\label{thm:criterion}
Let $\mathscr F$ be a family of complexes, let $M(\mathscr F)$ be
the monoid of their finite joins, and let $R$ be its integer span in
$\B$. The following conditions are equivalent:
\begin{enumerate}
\item $DR\subseteq R$;
\item every vertex link of every member of $\mathscr F$ belongs to
      $M(\mathscr F)$;
\item every face link of every member of $M(\mathscr F)$ belongs to
      $M(\mathscr F)$.
\end{enumerate}
In that case $R$ is preserved by every $D^{[r]}$ and by $T_t$, and is
polynomial on the distinct join-indecomposable classes it contains.
The analogous statement holds in $\mathcal P_{\mathrm s}$.
\end{proposition}
\begin{proof}
In the basis of complex classes, $DK$ is a positive sum. Hence it
lies in $R$ exactly when each of its summands belongs to the specified
monoid. The product rule and iterated links prove the equivalences
and higher-link closure. A finite complex has a unique finest join
decomposition: its factors are the connected components of the
hypergraph of minimal nonfaces, with isolated vertices retained
\cite[Proposition~4.27]{DaoEtAl}. If $P*Q$ belongs to a link-closed
monoid, linking a facet of $Q$ extracts $P$. Thus the monoid contains
all its indecomposable factors and is free on them. For simple
polytopes the same argument applies through \eqref{eq:nerve-map}.
\end{proof}

\subsection{Numerical Invariants and Classical Equations}
\label{sec:numerical-invariants}
For a simple $n$-polytope $P$, put $f_n(P)=1$ and write
$s(P)=f_{n-1}(P)$ for the number of facets when $n\geq1$. We use
the conventions
\begin{equation}\label{eq:hgamma}
 h_P(z)=\sum_{j=0}^n f_{n-j}(P)z^j(1-z)^{n-j}
       =\sum_{k=0}^{\lfloor n/2\rfloor}
              \gamma_k(P)z^k(1+z)^{n-2k},
 \qquad \gamma_P(t)=\sum_k\gamma_k(P)t^k.
\end{equation}
The second expansion follows from the Dehn--Sommerville relations
\cite[Section~2]{BuchstaberVolodin}. Since each nonempty face of
$P\times Q$ is a product of nonempty faces of its factors, the
first expansion gives $h_{P\times Q}=h_P h_Q$ and the second gives
$\gamma_{P\times Q}=\gamma_P\gamma_Q$. We take
$\gamma_1$ to be zero when absent from the expansion.
The constant and linear terms in $z$ give
\begin{equation}\label{eq:gamma-first-coefficients}
 \gamma_0(P)=1\quad(n\geq0),\qquad \gamma_1(P)=s(P)-2n\quad(n\geq1).
\end{equation}
In particular $\gamma_I=1$ and $\gamma_{G_m}=1+(m-4)t$.
A codimension-two truncation along $G\subset P$ changes the gamma-polynomial by
\begin{equation}\label{eq:gamma-cut}
 \gamma_{\widetilde P}(t)=\gamma_P(t)+t\gamma_G(t)
 \quad\text{\cite[Corollary~3.6]{BuchstaberVolodinCubes}.}
\end{equation}
The parameter in a gamma-polynomial is independent of the flow
parameter when both are present.

We recall three strict examples and their known equations
\cite{Buchstaber,BuchstaberVeselov}. Write $\Delta_n$, $\As_n$,
and $\Pe_n$ for the $n$-simplex, $n$-associahedron, and
$n$-permutohedron. With degree-zero member $1$, define
\[
 \mathcal D(t,z)=\sum_{n\geq0}\rho_t\Delta_n
                        \frac{z^{n+1}}{(n+1)!},\quad
 \mathcal A(t,z)=\sum_{n\geq0}\rho_t\As_n z^{n+2},\quad
 \mathcal P(t,z)=\sum_{n\geq0}\rho_t\Pe_n
                        \frac{z^{n+1}}{(n+1)!}.
\]
Their facet rules, for $n\geq1$, and equations are
\begin{align}
 D\Delta_n&=(n+1)\Delta_{n-1},
 &\mathcal D_t&=z\mathcal D,\label{eq:classical-simplex}\\
 D\As_n&=\sum_{a+b=n-1}(b+2)\As_a\As_b,
 &\mathcal A_t&=\mathcal A\mathcal A_z,\label{eq:classical-assoc}\\
 D\Pe_n&=\sum_{a+b=n-1}\binom{n+1}{a+1}\Pe_a\Pe_b,
 &\mathcal P_t&=\mathcal P^2.\label{eq:classical-perm}
\end{align}
All series are formal; products are products in the relevant
combinatorial ring, and initial values are obtained by setting $t=0$.
The normalizations are part of the statements. Passing to a numerical
character preserves the equations, but may lose distinctions between
nonisomorphic polytopes.

\section{Hochschild Polytopes and Their Differential Flow}
\label{sec:hochschild}

\subsection{Origins, Models, and Operadic Meaning}

Saneblidze introduced the freehedra in his model of the free loop
fibration and of the Hochschild chain complex~\cite{SaneblidzeFree};
Rivera and Saneblidze subsequently used freehedral and cubical cells
in the realization of closed necklical sets~\cite{RiveraSaneblidze}.
Poliakova identified their cellular chains with an operadic bimodule
for morphisms of $A_\infty$-modules over differential graded
algebras~\cite[Propositions~5.2--5.3]{PoliakovaFree}.
Pilaud and Poliakova introduced the two-parameter Hochschild polytopes
and constructed convex realizations compatible with the rotation
lattices of lighted shades~\cite{PilaudPoliakova}.
Choi and Yoon identified their combinatorial types as
nestohedra~\cite[Proposition~2.5]{ChoiYoon}.
We use these known models to obtain a class-valued facet equation and
its explicit flow.

Write $H_{m,n}=[\operatorname{Hoch}(m,n)]$, where $m,n\geq0$ and
$m+n\geq1$. The first parameter counts labelled lights; the second
counts the total weight of an ordered sequence. Thus
\[
 \dim H_{m,n}=m+n-1.
\]
An \emph{$m$-lighted $n$-shade} is a sequence
$S=((s_1,A_1),\ldots,(s_r,A_r))$ in which the $s_i$ are possibly empty
tuples of positive integers of total weight $n$. The $A_i$ are pairwise
disjoint, possibly empty subsets with union $[m]$. For each $i$, at
least one of $s_i$ and $A_i$ is nonempty. Coarsening
concatenates consecutive tuples and unites their light sets, or splits
one positive entry into two positive entries of the same sum.
The coarsening order is the nonempty face order of $H_{m,n}$, and
\[
 \dim S=m-r+\sum_i |s_i|;
\]
here $|s_i|$ is the number of entries, rather than their sum
\cite[Definitions~17 and~21, Remark~22, Propositions~23 and~57]{PilaudPoliakova}.

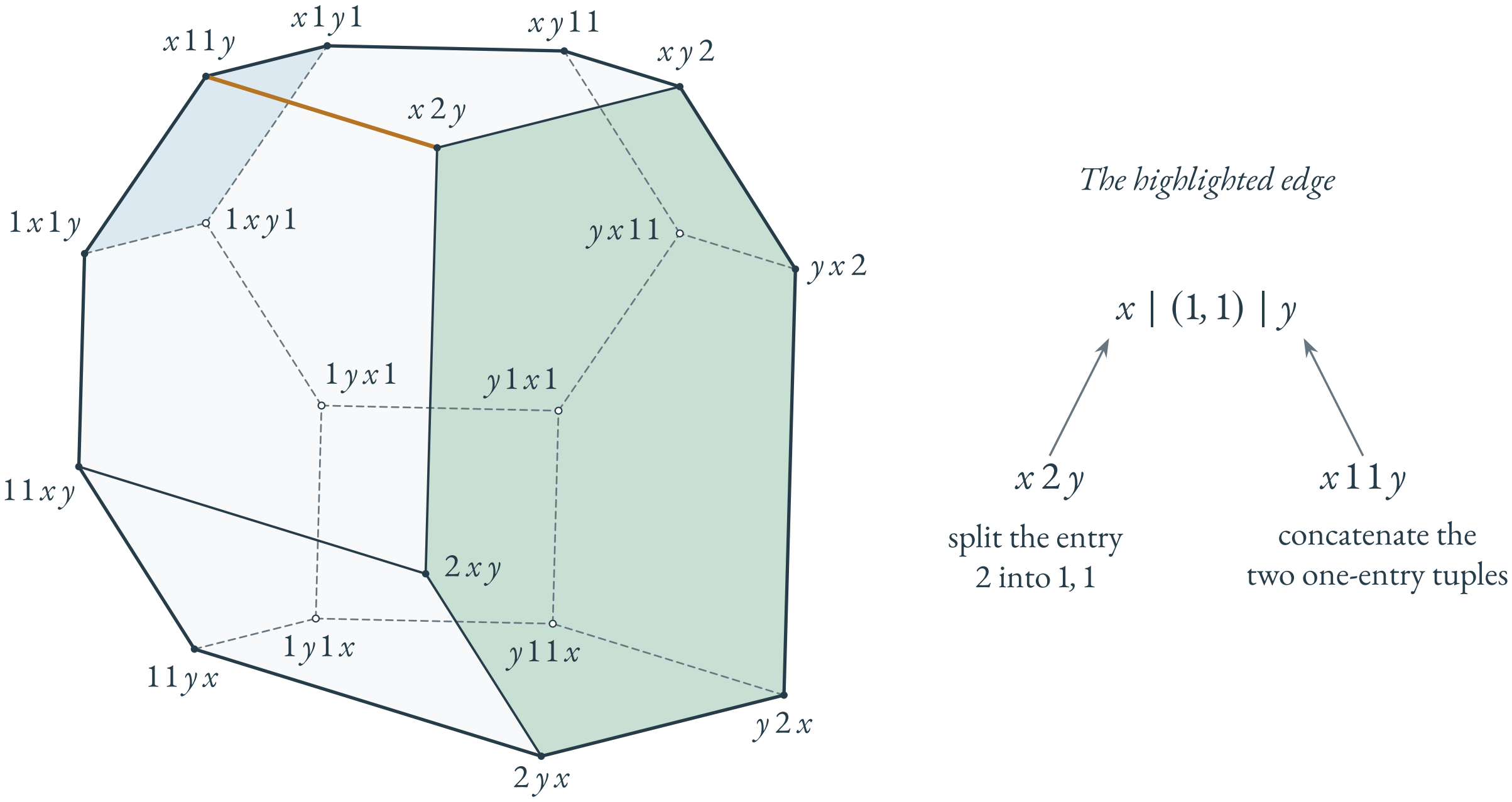
\begin{figure}[!htb]
\centering
\begin{tikzpicture}[
  sWord/.style={font=\footnotesize,inner sep=1.3pt,outer sep=0pt,
    text=hpInk},
  sExample/.style={font=\small,inner sep=2pt,text=hpInk},
  sText/.style={font=\footnotesize,inner sep=1.5pt,text=hpInk}]
  \coordinate (s5) at (-0.1209,-1.8194); 
  \coordinate (s0) at (1.0964,-3.741); 
  \coordinate (s13) at (0,2.6671); 
  \coordinate (s16) at (2.5556,3.3106); 
  \coordinate (s3) at (3.6521,-3.0976); 
  \coordinate (s11) at (3.773,1.389); 
  \coordinate (s6) at (-3.773,-0.6912); 
  \coordinate (s1) at (-2.5556,-2.6128); 
  \coordinate (s9) at (-3.7125,1.5521); 
  \coordinate (s10) at (-2.4347,1.8738); 
  \coordinate (s2) at (-1.2778,-2.2911); 
  \coordinate (s7) at (-1.2174,-0.0478); 
  \coordinate (s14) at (-2.4347,3.4193); 
  \coordinate (s15) at (-1.1569,3.741); 
  \coordinate (s17) at (1.3383,3.6866); 
  \coordinate (s4) at (1.2174,-2.3454); 
  \coordinate (s8) at (1.2778,-0.1022); 
  \coordinate (s12) at (2.5556,1.7651); 
  \fill[hpNeutral,fill opacity=.06] (s4) -- (s3) -- (s0) -- (s1) -- (s2) -- cycle; 
  \fill[hpNeutral,fill opacity=.06] (s12) -- (s8) -- (s7) -- (s10) -- (s15) -- (s17) -- cycle; 
  \fill[hpNeutral,fill opacity=.06] (s4) -- (s2) -- (s7) -- (s8) -- cycle; 
  \fill[hpBlue,fill opacity=.41] (s10) -- (s9) -- (s14) -- (s15) -- cycle; 
  \fill[hpNeutral,fill opacity=.06] (s16) -- (s11) -- (s12) -- (s17) -- cycle; 
  \fill[hpNeutral,fill opacity=.06] (s7) -- (s2) -- (s1) -- (s6) -- (s9) -- (s10) -- cycle; 
  \fill[hpNeutral,fill opacity=.06] (s12) -- (s11) -- (s3) -- (s4) -- (s8) -- cycle; 
  \fill[hpNeutral,fill opacity=.12] (s9) -- (s6) -- (s5) -- (s13) -- (s14) -- cycle; 
  \fill[hpGreen,fill opacity=.58] (s13) -- (s5) -- (s0) -- (s3) -- (s11) -- (s16) -- cycle; 
  \fill[hpNeutral,fill opacity=.12] (s1) -- (s0) -- (s5) -- (s6) -- cycle; 
  \fill[hpNeutral,fill opacity=.12] (s15) -- (s14) -- (s13) -- (s16) -- (s17) -- cycle; 
  \draw[hp hidden] (s3) -- (s4)
    (s1) -- (s2)
    (s2) -- (s4)
    (s8) -- (s12)
    (s7) -- (s8)
    (s7) -- (s10)
    (s10) -- (s15)
    (s12) -- (s17)
    (s2) -- (s7)
    (s4) -- (s8)
    (s9) -- (s10)
    (s11) -- (s12);
  \draw[hp edge] (s5) -- (s6)
    (s5) -- (s13)
    (s13) -- (s14)
    (s0) -- (s5)
    (s13) -- (s16);
  \draw[hp silhouette] (s0) -- (s3)
    (s0) -- (s1)
    (s6) -- (s9)
    (s9) -- (s14)
    (s3) -- (s11)
    (s11) -- (s16)
    (s15) -- (s17)
    (s1) -- (s6)
    (s14) -- (s15)
    (s16) -- (s17);
  \draw[hpCutOchre,line width=1.25pt] (s13) -- (s14);
  \foreach \s in {s0,s1,s3,s5,s6,s9,s11,s13,s14,s15,s16,s17} \fill[hpInk] (\s) circle[radius=1.1pt];
  \foreach \s in {s2,s4,s7,s8,s10,s12} \filldraw[draw=hpInk,fill=white,line width=.4pt] (\s) circle[radius=1.0pt];
  \node[sWord] at (0.3702,-1.7843) {$2\,x\,y$};
  \node[sWord] at (1.0964,-4.006) {$2\,y\,x$};
  \node[sWord] at (0.0000,3.0375) {$x\,2\,y$};
  \node[sWord] at (2.6259,3.6459) {$x\,y\,2$};
  \node[sWord] at (3.6521,-3.4329) {$y\,2\,x$};
  \node[sWord] at (4.229,1.389) {$y\,x\,2$};
  \node[sWord] at (-4.1914,-0.9824) {$1\,1\,x\,y$};
  \node[sWord] at (-2.6786,-2.9477) {$1\,1\,y\,x$};
  \node[sWord] at (-4.1309,1.8433) {$1\,x\,1\,y$};
  \node[sWord] at (-1.8516,1.8738) {$1\,x\,y\,1$};
  \node[sWord] at (-1.2427,-2.6264) {$1\,y\,1\,x$};
  \node[sWord] at (-0.7990,0.2434) {$1\,y\,x\,1$};
  \node[sWord] at (-2.5050,3.7546) {$x\,1\,1\,y$};
  \node[sWord] at (-1.1569,4.006) {$x\,1\,y\,1$};
  \node[sWord] at (1.3383,3.9516) {$x\,y\,1\,1$};
  \node[sWord] at (1.1296,-2.6804) {$y\,1\,1\,x$};
  \node[sWord] at (0.8945,0.1891) {$y\,1\,x\,1$};
  \node[sWord] at (1.9725,1.7651) {$y\,x\,1\,1$};
  \begin{scope}[shift={(8.1,0)}]
    \node[sText] at (0,2.3) {\textit{The highlighted edge}};
    \node[sExample] (shade-edge) at (0,.95) {$x\mid(1,1)\mid y$};
    \node[sExample] (left-word) at (-1.65,-.85) {$x\,2\,y$};
    \node[sExample] (right-word) at (1.65,-.85) {$x\,1\,1\,y$};
    \draw[hp arrow] (left-word.north) -- (shade-edge.south west);
    \draw[hp arrow] (right-word.north) -- (shade-edge.south east);
    \node[sText,align=center] at (-1.8,-1.65) {split the entry\\$2$ into $1,1$};
    \node[sText,align=center] at (1.8,-1.65) {concatenate the\\two one-entry tuples};
  \end{scope}
\end{tikzpicture}
\caption{All eighteen vertices of $H_{2,2}$ as lighted shades. Read a word
from left to right, with one block per symbol. The letters $x,y$ denote empty tuples
carrying the indicated light, and $1,2$ denote unlit one-entry tuples
of that weight. The six words containing $2$ form the green hexagon.
The blue square consists of the four words whose first two symbols are
$x,1$ in either order. On the right, $(1,1)$ is a single tuple.}
\label{fig:labelled-shades}
\end{figure}

In Figure~\ref{fig:labelled-shades}, the vertices of $H_{2,2}$ are the six orders of $x,y,2$ and the twelve orders of $x,y,1,1$. The highlighted edge shows how two different vertex shades coarsen to the same one-dimensional face.

For an explicit convex model, put $E=[m+n]$ and
\begin{equation}\label{eq:hoch-building}
 \mathcal B_{m,n}=\bigl\{\varnothing\ne A\subseteq E:
 |A|=1\ \text{or}\ A\cap\{m+1,\ldots,m+n\}
 \text{ is empty or a final interval}\bigr\}.
\end{equation}
Let $\Delta_A=\operatorname{conv}\{e_i:i\in A\}$. The following
three descriptions give the same combinatorial type: the shade face
poset; Pilaud--Poliakova's simple polytope
\begin{equation}\label{eq:hoch-halfspaces}
 \left\{z\in\mathbb R^{m+n}:
 \sum_{i\in E}z_i=\binom{m+n+1}{2},\quad
 \sum_{i\in A}z_i\geq\binom{|A|+1}{2}
 \ (A\in\mathcal B_{m,n}\setminus\{E\})\right\};
\end{equation}
and the nestohedron
$P_{\mathcal B_{m,n}}=\sum_{A\in\mathcal B_{m,n}}\Delta_A$
\cite[Definition~55, Proposition~57]{PilaudPoliakova}
\cite[Proposition~2.5]{ChoiYoon}.
These realizations need not be affinely equivalent.

\begin{proposition}[Known identifications and cubical realization]
\label{prop:hoch-known}
If $\mathrm{Pe}_d$ denotes the $d$-dimensional permutohedron, then
\[
\begin{aligned}
 H_{0,n}&\cong I^{n-1}\quad(n\geq1),&
 H_{1,n}&\cong F_n\quad(n\geq0),\\
 H_{m,0}&\cong\mathrm{Pe}_{m-1}\quad(m\geq1),&
 H_{m,1}&\cong\mathrm{Pe}_{m}\quad(m\geq0).
\end{aligned}
\]
Every $H_{m,n}$ is flag and is combinatorially a $2$-truncated
$(m+n-1)$-cube: it has a convex realization obtained from a cube by
successive truncations of codimension-two faces.
\end{proposition}

The identifications follow from the shade or building-set descriptions
\cite{PilaudPoliakova,ChoiYoon}. The building set
\eqref{eq:hoch-building} is chordal, hence its nestohedron is flag
\cite[Proposition~9.7]{PostnikovReinerWilliams}; the assertion about
truncations is the flag-nestohedron theorem
\cite[Corollary~8]{Volodin}. It concerns combinatorial realization,
not a prescribed affine image of \eqref{eq:hoch-halfspaces}.

The operadic statement concerns the one-light family: freehedra form
a CW-operadic bimodule over cubes, and their cellular chains give the
corresponding differential graded operadic pair
\cite[Theorem~5.4]{PoliakovaFree}.
The unsigned facet derivation $D$ used here forgets orientations and
incidence signs; it is not the square-zero cellular boundary.
Also, the face lattice, the unoriented graph, and an orientation of
that graph are distinct data. Pilaud--Poliakova's realization of $F_n$
has the Hochschild lattice as a linear-functional orientation, whereas
the older freehedron realization does not
\cite[Example~63]{PilaudPoliakova}.

\subsection{Face Products and the Hochschild Equation}

\begin{proposition}[Face factorization]\label{prop:hoch-faces}
For a shade $S=((s_i,A_i))_{i=1}^r$, put $a_i=|A_i|$ and $b_i=|s_i|$.
Its face is combinatorially
\begin{equation}\label{eq:hoch-face-product}
 H(S)\cong\prod_{i=1}^r H_{a_i,b_i}.
\end{equation}
Consequently the classes $H_{m,n}$ generate a differential subring,
and their complete face flow is
\begin{equation}\label{eq:hoch-face-flow}
 \rho_tH_{m,n}
  =\sum_{S=((s_i,A_i))_{i=1}^r}
    t^{\,n+r-1-\sum_i|s_i|}
    \prod_{i=1}^r H_{|A_i|,|s_i|}.
\end{equation}
\end{proposition}
\begin{proof}
Refining $S$ never mixes two of its original tuples. Within its $i$th
tuple, replace the $b_i$ entries by ordered symbols of weight one.
Partitioning these symbols into consecutive blocks records exactly
which original entries have been merged; positive weights make this
record reversible. Distributing the $a_i$ lights then gives the
nonempty face poset of $H_{a_i,b_i}$. Independent refinements yield
\eqref{eq:hoch-face-product}. The exponent in
\eqref{eq:hoch-face-flow} is the codimension of $S$.
\end{proof}

\begin{theorem}[Hochschild facet equation and flow]\label{thm:hoch-flow}
Set $H_{0,0}=0$ as a formal zero coefficient. For $n\geq1$,
\begin{equation}\label{eq:hoch-derivative}
 DH_{m,n}=(n-1)H_{m,n-1}
 +\sum_{a=0}^m\sum_{p=0}^n
    \binom ma H_{a,p}H_{m-a,n-p}.
\end{equation}
For $n=0$, omit the first term. Define, over the rationalized polytope ring,
\[
 \mathcal H_0(u,x)=
 \sum_{\substack{m,n\geq0\\m+n\geq1}}
 H_{m,n}\frac{u^m}{m!}x^n,
 \qquad \mathcal H(t;u,x)=\rho_t\mathcal H_0(u,x).
\]
Then
\begin{equation}\label{eq:hoch-pde}
 \partial_t\mathcal H=x^2\partial_x\mathcal H+\mathcal H^2,
 \qquad \mathcal H(0;u,x)=\mathcal H_0(u,x),
\end{equation}
with the unique formal solution
\begin{equation}\label{eq:hoch-solution}
 \mathcal H(t;u,x)=
 \frac{\mathcal H_0\!\left(u,\dfrac{x}{1-tx}\right)}
 {1-t\mathcal H_0\!\left(u,\dfrac{x}{1-tx}\right)}.
\end{equation}
\end{theorem}
\begin{proof}
The top shade is one tuple of $n$ ones carrying all $m$ lights.
For $n\geq1$, merging adjacent entries produces $n-1$ facets of
type $H_{m,n-1}$; when $n=0$ there is no merger.
Alternatively, split after the $p$th entry and assign an $a$-element
subset of the lights to the first part. Its facet is
$H_{a,p}H_{m-a,n-p}$; the zero convention excludes empty parts
carrying no lights. This proves \eqref{eq:hoch-derivative}.
The two terms sum respectively to $x^2\partial_x\mathcal H_0$ and
$\mathcal H_0^2$, giving \eqref{eq:hoch-pde} after applying $\rho_t$.
For $L=\partial_t-x^2\partial_x$ and
$U=\mathcal H_0(u,x/(1-tx))$, one has $LU=0$ and
$L(U/(1-tU))=(U/(1-tU))^2$. This proves the solution; coefficient
recursion gives uniqueness.
\end{proof}

\begin{figure}[!htb]
\centering
\begin{tikzpicture}[
  topShade/.style={font=\normalsize,inner sep=2pt,text=hpInk},
  shadeStep/.style={font=\footnotesize,text=hpInk,inner sep=2pt},
  faceword/.style={font=\footnotesize,text=hpInk,inner sep=1.8pt},
  result/.style={font=\small,text=hpInk,inner sep=1.2pt}]
  \node[topShade] (top) at (0,0)
      {$\overset{\{x,y\}}{(1,1)}$};
  \node[topShade] (merger) at (-3.85,-1.48)
      {$\overset{\{x,y\}}{(2)}$};
  \node[topShade] (split) at (3.85,-1.48)
      {$\overset{\{x\}}{(1)}\mid\overset{\{y\}}{(1)}$};
  \draw[hp arrow] (top.west) -- (merger.north)
       node[midway,above left,shadeStep] {merge the entries};
  \draw[hp arrow] (top.east) -- (split.north)
       node[midway,above right,shadeStep] {split and distribute the lights};
  \begin{scope}[shift={(-3.85,-3.17)}]
    \foreach \i/\angle in {1/0,2/60,3/120,4/180,5/240,6/300}
      \coordinate (hex\i) at (\angle:1.05);
    \filldraw[hp edge,fill=hpGreen!55] (hex1)--(hex2)--(hex3)--(hex4)--(hex5)--(hex6)--cycle;
    \foreach \i in {1,...,6} \fill[hpInk] (hex\i) circle[radius=.85pt];
    \node[faceword,right] at (hex1) {$x\,2\,y$};
    \node[faceword,above] at (hex2) {$x\,y\,2$};
    \node[faceword,above] at (hex3) {$y\,x\,2$};
    \node[faceword,left] at (hex4) {$y\,2\,x$};
    \node[faceword,below] at (hex5) {$2\,y\,x$};
    \node[faceword,below] at (hex6) {$2\,x\,y$};
    \node[result] at (0,0) {$H_{2,1}$};
  \end{scope}
  \begin{scope}[shift={(3.85,-3.17)}]
    \filldraw[hp edge,fill=hpBlue!60] (-.78,-.78) rectangle (.78,.78);
    \foreach \x in {-.78,.78} \foreach \y in {-.78,.78}
      \fill[hpInk] (\x,\y) circle[radius=.85pt];
    \node[faceword,above left] at (-.78,.78) {$x\,1\,1\,y$};
    \node[faceword,above right] at (.78,.78) {$1\,x\,1\,y$};
    \node[faceword,below left] at (-.78,-.78) {$x\,1\,y\,1$};
    \node[faceword,below right] at (.78,-.78) {$1\,x\,y\,1$};
    \node[result] at (0,0) {$I\!\times\! I$};
  \end{scope}
\end{tikzpicture}
\caption{Two facets of the top shade of $H_{2,2}$. The superscript on a tuple
gives its lights. The only merger gives the hexagon at left.
The square at right corresponds to one choice of a split, with shape
$H_{1,1}\times H_{1,1}$. Altogether the splits give four squares,
four pentagons and two further hexagons. These are the two contributions
to the facet equation in Theorem~\ref{thm:hoch-flow}.}
\label{fig:shade-facet-operations}
\end{figure}
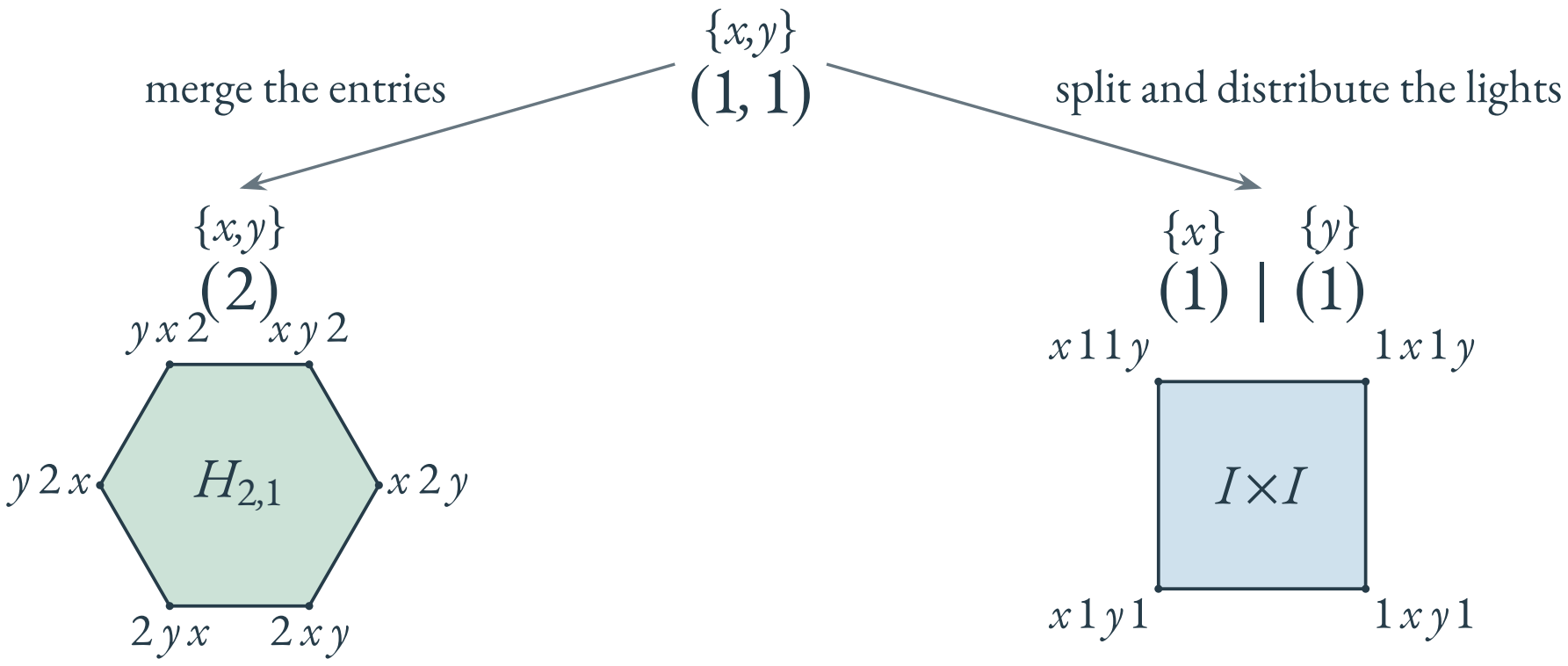

For $H_{2,2}$ the two terms of \eqref{eq:hoch-derivative} can be read on the solid itself. Figure~\ref{fig:shade-facet-operations} opens out the hexagon and the square highlighted in Figure~\ref{fig:labelled-shades}.

\subsubsection{A One-Parameter Subgroup of Formal Substitutions}
Put $R=\mathcal P_{\mathrm s}\otimes\mathbb Q$. The series
$\phi_t(q)=q/(1-tq)$ is a formal change of coordinate tangent to the
identity, with
\[
 \phi_0(q)=q,\qquad \phi_s(\phi_t(q))=\phi_{s+t}(q),\qquad
 \phi_t^{-1}=\phi_{-t}.
\]
Thus the $\phi_t$ form a one-parameter subgroup of the group of
formal power series under substitution. Its action on the formal
line has infinitesimal generator $q^2\partial_q$.
For $f\in(u,x)R[[u,x]]$, this subgroup
also acts on the series $f$ by the rule
\begin{equation}\label{eq:hoch-formal-action}
 (\Phi_t f)(u,x)=\phi_t\bigl(f(u,\phi_t(x))\bigr).
\end{equation}
Indeed, substitution first at time $t$ and then at time $s$ gives
$\Phi_s\Phi_t=\Phi_{s+t}$, with inverse $\Phi_{-t}$. Differentiation
at $t=0$ gives $x^2\partial_xf+f^2$. Hence the solution
\eqref{eq:hoch-solution} is the orbit $\Phi_t\mathcal H_0$ under
this action. Equivalently, on the graph $y=f(u,x)$ the characteristic
flow acts by $(x,y)\mapsto(\phi_{-t}(x),\phi_t(y))$. The opposite
sign in the first coordinate accounts for the positive transport
term when the transformed graph is written as a function of $x$.

\begin{figure}[!htb]
\centering\small
\begin{tikzpicture}[line cap=round,line join=round,font=\small]
  \begin{scope}[x=4.8cm,y=1.83cm]
    \draw[hp arrow] (0,0)--(1.38,0) node[right] {$x$};
    \draw[hp arrow] (0,0)--(0,2.55) node[above] {$y$};
    \node[below left] at (0,0) {$0$};
    \foreach \x/\lab in {{2/3}/{\frac23},1/1}
      \draw[hpInk] (\x,-.033)--(\x,.033) node[below=2.4pt] {$\lab$};
    \foreach \y in {1,2}
      \draw[hpInk] (-.012,\y)--(.012,\y) node[left=2pt] {$\y$};
    \draw[hpInk!23,densely dotted] (1,0)--(1,1)--(0,1);
    \draw[hpInk!23,densely dotted] ({2/3},0)--({2/3},2)--(0,2);
    \draw[hpCutBlue,line width=1.15pt] (0,0)--(1.35,1.35);
    \draw[hpCutOchre,line width=1.25pt]
      plot[variable=\q,domain=0:.706,samples=70] (\q,{\q/(1-\q)});
    \draw[hpInk,line width=.9pt,dash pattern=on 2.8pt off 1.9pt,-{Stealth[length=2.2mm]}]
      plot[variable=\q,domain=1:.681,samples=36] (\q,{\q/(2*\q-1)});
    \filldraw[draw=hpCutBlue,fill=white,line width=1pt] (1,1) circle[radius=2.35pt];
    \filldraw[draw=hpCutOchre,fill=white,line width=1pt] ({2/3},2) circle[radius=2.35pt];
  \end{scope}
  \begin{scope}[shift={(7.65,3.9)}]
    \draw[hpCutBlue,line width=1.15pt] (0,0)--(.66,0);
    \node[anchor=west] at (.83,0) {$t=0\qquad y=x$};
    \draw[hpCutOchre,line width=1.25pt] (0,-.85)--(.66,-.85);
    \node[anchor=west] at (.83,-.85) {$t=\tfrac12\qquad y=\dfrac{x}{1-x}$};
    \draw[hpInk,dash pattern=on 2.8pt off 1.9pt,-{Stealth[length=2mm]}] (0,-2.03)--(.66,-2.03);
    \node[anchor=west] at (.83,-2.03) {characteristic through $(1,1)$};
    \node[anchor=west] at (.83,-2.88) {$\displaystyle\Bigl(\frac1{1+t},\frac1{1-t}\Bigr)$};
  \end{scope}
\end{tikzpicture}
\caption{The action $\Phi_t$ on the real initial graph $y=x$. The characteristic
carries $(1,1)$ to $(2/3,2)$ at $t=1/2$. Its first coordinate moves left as
its second coordinate rises. Eliminating the initial coordinate gives the
transformed graph $y=x/(1-x)$.}
\label{fig:characteristic-flow}
\end{figure}
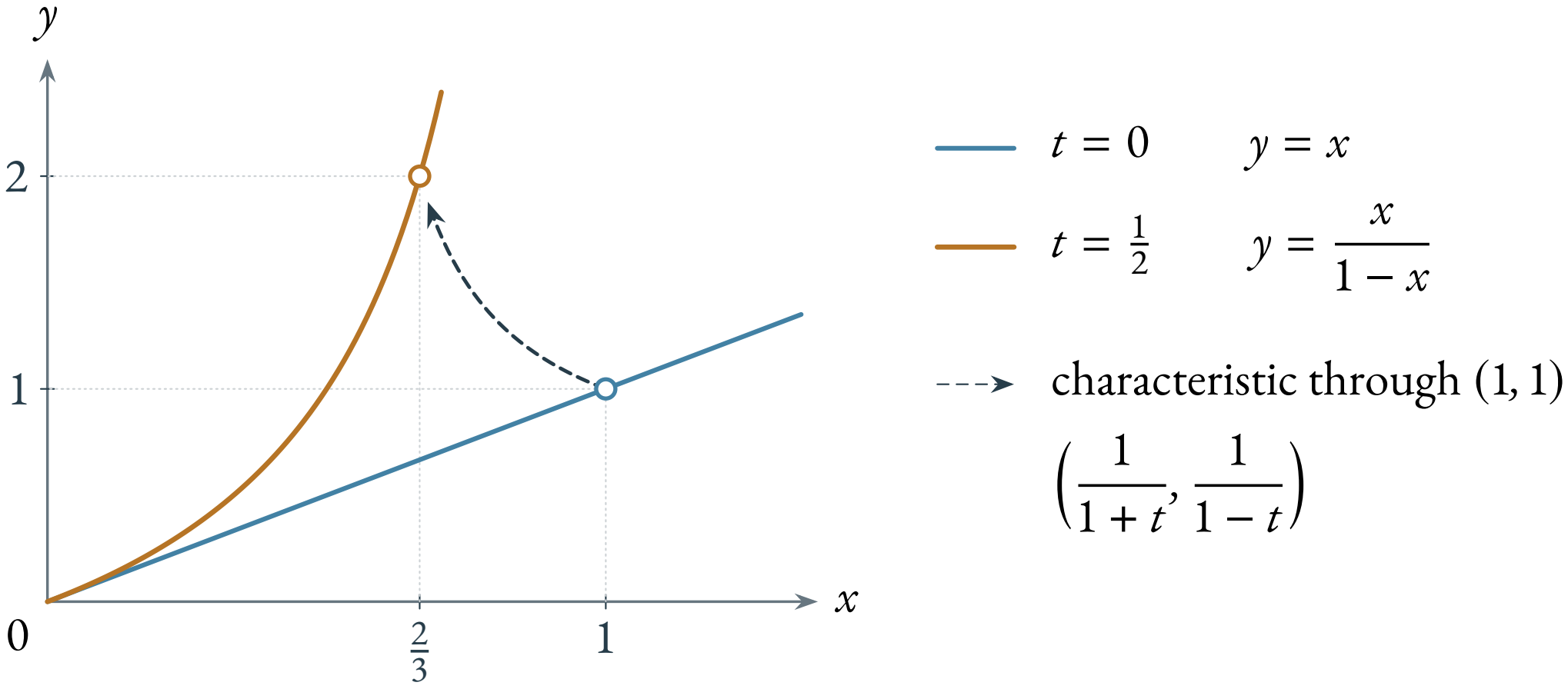

For the real initial graph $y=x$, Figure~\ref{fig:characteristic-flow} follows one point under the two changes of coordinate.

The exponential normalization applies only to the labelled lights;
\eqref{eq:hoch-derivative} and \eqref{eq:hoch-face-flow} are integral.
For $m+n\geq2$, the numerical facet count
\[
 f_{m+n-2}(H_{m,n})=(2^m+1)(n+1)-4+\delta_{n,0}
\]
is already known~\cite[Proposition~31]{PilaudPoliakova}.
Transport equations with a quadratic term also occur for numerical
series of graph associahedra~\cite[Section~12.4]{PostnikovReinerWilliams}.
Here the coefficients retain the full polytope classes, and the
two summands of \eqref{eq:hoch-pde} distinguish merging ordered entries
from distributing labelled lights.

At $x=0$, $\mathcal E(t,u)=\mathcal H(t;u,0)$ is the permutohedral
series and satisfies the known Riccati equation
\[
 \partial_t\mathcal E=\mathcal E^2,
 \qquad \mathcal E(t,u)=\frac{\mathcal E(0,u)}{1-t\mathcal E(0,u)}.
\]
Thus permutohedra occur both as the boundary family $H_{m,0}$ and,
with a shifted index, as $H_{m,1}$.

\FloatBarrier

\subsection{The Freehedral Differential Ring}

\begin{corollary}\label{cor:free-ring-flow}
The family $F_n=H_{1,n}$, $F_0=1$, is strict. Its polynomial
differential ring $\mathbb Z[F_1,F_2,\ldots]$ has facet rule
\begin{equation}\label{eq:free-derivative}
 DF_n=(n-1)F_{n-1}+2\sum_{k=0}^{n-1}F_k I^{n-1-k}
 \qquad(n\geq1).
\end{equation}
For $\Phi_0(x)=\sum_{n\geq0}F_nx^n$ and
$\Phi(t,x)=\rho_t\Phi_0(x)$,
\begin{align}
 \partial_t\Phi
 &=x^2\partial_x\Phi+
   \frac{2x}{1-(I+2t)x}\Phi,\label{eq:free-pde}\\
 \Phi(t,x)
 &=\left(\frac{1-(I+t)x}{1-(I+2t)x}\right)^2
   \Phi_0\!\left(\frac{x}{1-tx}\right).
 \label{eq:free-solution}
\end{align}
\end{corollary}
\begin{proof}
Setting $m=1$ in \eqref{eq:hoch-derivative} gives
\eqref{eq:free-derivative}, since $H_{0,n}=I^{n-1}$.
For completeness, indecomposability can be read from
$\mathcal B_{1,n}$. Label the light $a$ and the ordered elements
$q_1,\ldots,q_n$, and write $R_i=\{q_i,\ldots,q_n\}$
for $1\leq i\leq n$, so $R_n=\{q_n\}$.
The facets are $\{a\}$, the $\{q_i\}$, the $R_i$ for $i<n$, and
$\{a\}\cup R_i$ for $i>1$. In the graph joining disjoint facets,
$\{a\}$ joins every $R_i$, $\{q_i\}$ joins $R_{i+1}$ for $i<n$,
and $\{a\}\cup R_i$ joins $R_{i-1}$ for $i>1$.
This graph is connected, whereas a Cartesian product of two positive
dimensional simple polytopes has a disconnected disjointness graph.
Thus $F_n$ is indecomposable; the displayed facet rule and unique
Cartesian factorization give strictness and polynomiality.
Finally $[u^0]\mathcal H(t;u,x)=x/(1-(I+2t)x)$, so taking $[u]$
in \eqref{eq:hoch-pde} and \eqref{eq:hoch-solution} proves
\eqref{eq:free-pde}--\eqref{eq:free-solution}.
\end{proof}

For example,
\[
 DF_2=5I,\qquad DF_3=4F_2+4I^2,\qquad
 DF_4=5F_3+2IF_2+4I^3.
\]
The freehedral equation is linear because the unique light belongs
to a single factor. All other positive-dimensional factors are cubes,
so a facet has at most one freehedral factor of dimension at least two. The full
Hochschild equation is quadratic because lights may occur on both sides.

\section{Prismatic Families and Differential Laws}
\label{sec:prismatic-catalogue}

Let $P$ be a simple polytope and $M$ one of its facets.
Form $P\times I$ and cut off its codimension-two face
$M\times\{0\}$ by a hyperplane sufficiently close to that face
and separating it from the other vertices.
Then cut off the intersection of the newest facet with the surviving
$0$-base, and repeat until exactly $r$ cuts have been made.
Denote the result by $T_r(P,M)$.  Every cut is an ordinary convex
truncation; both bases survive as disjoint facets combinatorially
isomorphic to $P$.

For clarity, an edge stellar subdivision is the corresponding
operation on the entire dual boundary complex, not merely an
insertion of collinear points into one geometric edge.
For an edge $e=\{u,v\}$ of a simplicial complex $K$, a new vertex $w$
replaces its closed star $e*\operatorname{lk}_K(e)$ by
$w*\partial e*\operatorname{lk}_K(e)$; explicitly the new complex is
\[
 \{\sigma\in K:e\not\subseteq\sigma\}
 \ \cup\ \bigl(w*\partial e*\operatorname{lk}_K(e)\bigr).
\]
Thus every simplex incident to the edge is subdivided.
Here the dual boundary is $\partial(P^*)$, and the boundary of a prism
is represented dually by its suspension.

The construction produces several different families over the same
polygon.

\begin{definition}[Marked prismatic families]\label{def:prismatic-families}
Fix an integer $r\geq1$. Set $X_1=I$ and mark an endpoint $M_1$.
For $n\geq2$, let $X_n=T_r(X_{n-1},M_{n-1})$, where $M_{n-1}$
is the marked facet from the preceding step. In the dual suspension,
let $v$ correspond to the side $M_{n-1}\times I$, and let $a,b$
correspond to the $0$- and $1$-bases, respectively. The edge $va$
is replaced by
\[
 v-c_1-\cdots-c_r-a.
\]
The following choices of the next marked facet $M_n$, recorded by
its dual vertex, define three stationary constructions:
\[
\begin{array}{c|c|c}
\text{family}&\text{next marked vertex}&\text{marked facet}\\ \hline
F_n^{(r)}&v&I^{n-1}\\
L_n^{(r)}&b&L_{n-1}^{(r)}\\
B_n^{(r,j)}&c_j&I^{n-1}
\end{array}
\]
For the third row $r\geq2$ and $1\leq j<r$; $j$ is held fixed.
All degree-zero members are the point. We call $F_n^{(r)}$ and
$L_n^{(r)}$ the generalized freehedra and generalized pellytopes,
respectively, and write $F_n=F_n^{(1)}$ and $L_n=L_n^{(1)}$ for the
ordinary families.
\end{definition}

For $r=1$ the $F$ construction recovers the ordinary freehedra.
In the prism model of
\cite[Definition~4.2]{PoliakovaFree}, the side $M\times I$ splits into
two facets and its upper half is marked. Truncating $M\times\{0\}$
gives the same face incidences: the new facet corresponds to the lower
half and the surviving marked side to the upper half.

For $r=1$ the $L$ construction recovers the ordinary pellytopes
recalled in the Introduction. Dually, its single cut is the edge
subdivision in the recursive construction of the normal fan of
$\mathcal P_n$ in \cite[proof of Proposition~3.1 and Lemma~3.3]{BossingerTelekTillmann}.
The product decompositions of its facets are given in
\cite[Lemma~3.5]{BossingerTelekTillmann}.

The identification with the Newton realization can also be seen
directly. That realization is the Minkowski sum
\[
 [0,1]^n+\sum_{i=1}^{n-1}
 \operatorname{conv}\{0,e_i,e_i+e_{i+1}\},
\]
where $e_1,\ldots,e_n$ are the coordinate vectors. For an inner
normal $w$, the $i$th triangle contributes
$\min(0,w_i,w_i+w_{i+1})$ to the minimum support function.
Within a coordinate orthant, this is linear unless
$w_i>0>w_{i+1}$; in that case the wall $w_i+w_{i+1}=0$
subdivides $\operatorname{cone}(e_i,-e_{i+1})$ by the ray
$e_i-e_{i+1}$. These sign pairs cannot overlap, so the subdivisions
act on disjoint coordinate pairs within each orthant. The inner
normal fan is therefore the cube fan with precisely these edge
subdivisions. For $n\geq2$, passing from dimension $n-1$ to $n$ adds the
subdivision of $\operatorname{cone}(e_{n-1},-e_n)$ and marks $e_n$.
After relabelling the endpoints of the new prism factor if necessary,
this is the $L$ rule in Definition~\ref{def:prismatic-families}.

For $r>1$, the notation $L_n^{(r)}$ refers to the generalized
construction in that definition.

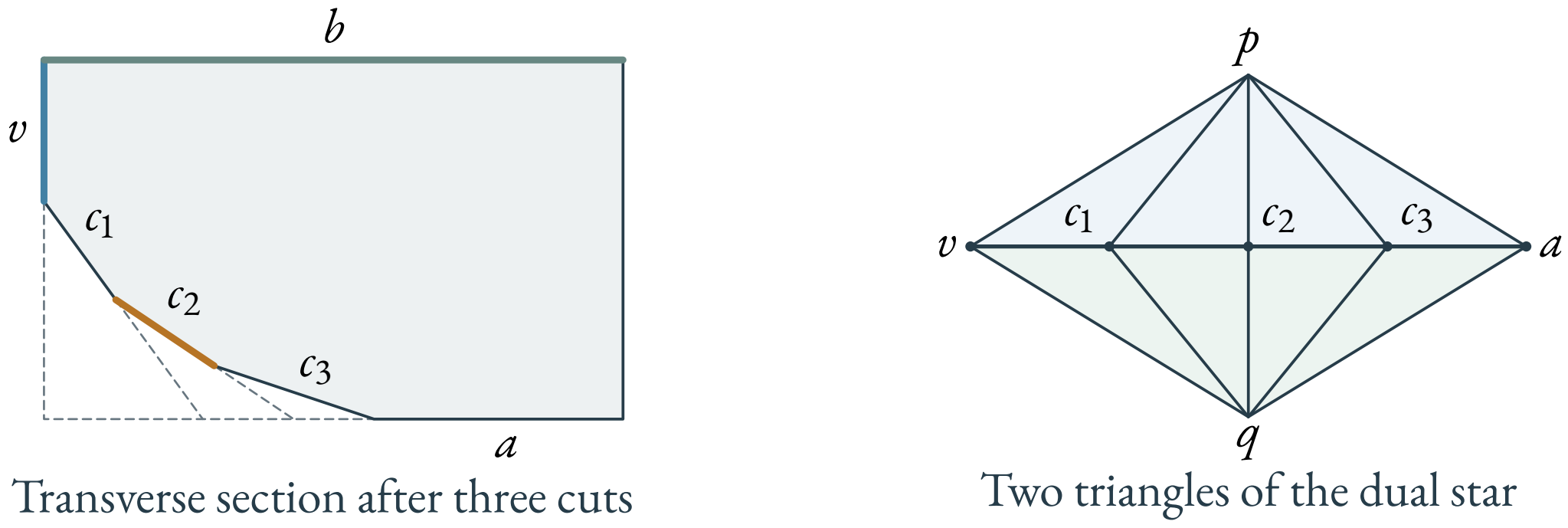
\begin{figure}[!htb]
\centering\small
\begin{tikzpicture}[x=1cm,y=1cm,line join=round,line cap=round]
  \begin{scope}
    \coordinate (vFoot) at (0,1.88);
    \coordinate (c12) at (.62,1.03);
    \coordinate (c23) at (1.47,.46);
    \coordinate (aFoot) at (2.85,0);
    \fill[hpNeutral!51] (vFoot)--(c12)--(c23)--(aFoot)--(5,0)--(5,3.1)--(0,3.1)--cycle;
    \draw[hp hidden] (vFoot)--(0,0)--(aFoot);
    \draw[hp hidden] (c12)--(1.3713,0) (c23)--(2.156,0);
    \draw[hp edge] (vFoot)--(c12)--(c23)--(aFoot)--(5,0)--(5,3.1)--(0,3.1)--cycle;
    \draw[draw=hpCutBlue,line width=1.7pt] (0,3.1)--(vFoot);
    \draw[draw=hpGreen!53!hpInk,line width=1.7pt] (0,3.1)--(5,3.1);
    \draw[draw=hpCutOchre,line width=1.7pt] (c12)--(c23);
    \node[left] at (0,2.48) {$v$};
    \node[above] at (2.5,3.1) {$b$};
    \node[below] at (4,0) {$a$};
    \node[above right,inner sep=2pt] at (.28,1.49) {$c_1$};
    \node[above right,inner sep=2pt] at (.99,.82) {$c_2$};
    \node[above right,inner sep=2pt] at (2.13,.22) {$c_3$};
    \node[hp label] at (2.4,-.66) {Transverse section after three cuts};
  \end{scope}
  \begin{scope}[xshift=8cm]
    \coordinate (p) at (2.4,2.97);
    \coordinate (q) at (2.4,.02);
    \foreach \k/\x in {0/0,1/1.2,2/2.4,3/3.6,4/4.8}
      \coordinate (w\k) at (\x,1.49);
    \fill[hpBlue!21] (w0)--(p)--(w4)--cycle;
    \fill[hpGreen!21] (w0)--(q)--(w4)--cycle;
    \foreach \k in {0,...,4} \draw[hp edge] (p)--(w\k)--(q);
    \draw[hp silhouette] (w0)--(w4);
    \foreach \k/\lab/\side in {0/v/left,1/c_1/above left,2/c_2/above right,3/c_3/above right,4/a/right}{
      \fill[hpInk] (w\k) circle (1.25pt);
      \node[\side=2pt,inner sep=1.2pt] at (w\k) {$\lab$};
    }
    \node[above,inner sep=2pt] at (p) {$p$};
    \node[below,inner sep=2pt] at (q) {$q$};
    \node[hp label] at (2.4,-.66) {Two triangles of the dual star};
  \end{scope}
\end{tikzpicture}
\caption{One prism step with $r=3$. The facets at left carry the labels of their dual vertices. The first cut truncates the intersection of the side $v$ with the base $a$. Each later cut meets the same base along the newest facet. For the next step $F^{(3)}$ keeps the side $v$ (blue), $L^{(3)}$ chooses the opposite base $b$ (green), and $B^{(3,2)}$ chooses $c_2$ (ochre). On the right each triangle incident to the dual edge $va$ is subdivided along the same path.}
\label{fig:prism-step-marks}
\end{figure}

Figure~\ref{fig:prism-step-marks} locates the three choices of mark on the same truncated prism.

\begin{proposition}\label{prop:prismatic-families}
The families in Definition~\ref{def:prismatic-families} are strict flag
families with polygonal root $G_{r+4}$ and $2n+r(n-1)$ facets for
$n\geq1$. In the following formulas and their proof, $F_n,L_n,B_n$
abbreviate $F_n^{(r)},L_n^{(r)},B_n^{(r,j)}$ for the fixed parameters:
\begin{align}
 DF_n&=(n+1)F_{n-1}
       +2\sum_{k=2}^{n}I^{k-1}F_{n-k}
       +(r-1)(n-1)I^{n-1},\label{eq:generalized-F-diff}\\
 DL_n&=2\sum_{a+b=n-1}L_aL_b
       +rI\sum_{a+b=n-2}L_aL_b,\label{eq:generalized-L-diff}\\
 DB_n&=I\,DB_{n-1}+4B_{n-1}+(r-2)I^{n-1}.
 \label{eq:internal-B-diff}
\end{align}
The first two formulas hold for $n\geq1$; the last holds for $n\geq2$,
with $DB_1=2$.  All summation indices are nonnegative.
\end{proposition}

\begin{proof}
We record the link calculation, including the labels needed to check
it.  If $N\ne M$ is a facet of $P$, the facet of $T_r(P,M)$ inherited
from $N$ is $I\times N$ when $N\cap M=\varnothing$, and is
$T_r(N,N\cap M)$ otherwise.  The two bases are $P$, while the old
marked facet and the $r$ new facets are all $I\times M$.
Dually, subdividing $uv$ deletes that edge. The new vertex is
adjacent to $u$, $v$, and the vertices of the edge link. In a flag
complex the vertices of this link are exactly the common neighbors
of $u$ and $v$.  These facts
also hold after taking a Cartesian factor.

Figure~\ref{fig:prism-facet-types} applies the facet rule to a hexagon with one marked edge.

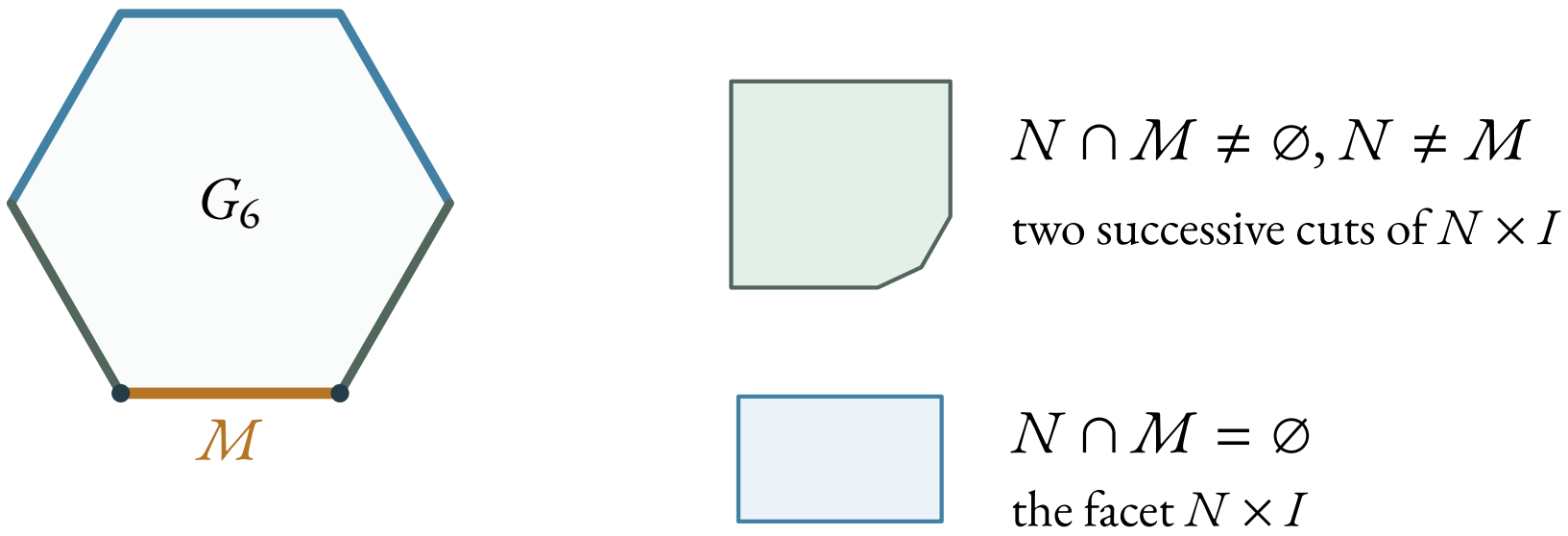
\begin{figure}[!htb]
\centering\small
\begin{tikzpicture}[font=\small,line cap=round,line join=round]
  \foreach \k/\a in {0/240,1/300,2/0,3/60,4/120,5/180}
    \coordinate (base\k) at (\a:1.51);
  \fill[hpNeutral!15] (base0)--(base1)--(base2)--(base3)--(base4)--(base5)--cycle;
  \draw[hpCutBlue,line width=1.75pt] (base2)--(base3)--(base4)--(base5);
  \draw[hpGreen!50!black,line width=1.75pt] (base5)--(base0) (base1)--(base2);
  \draw[hpCutOchre,line width=2.2pt] (base0)--(base1) node[midway,below] {$M$};
  \fill[hpInk] (base0) circle (1.8pt) (base1) circle (1.8pt);
  \node at (0,0) {$G_6$};
  \begin{scope}[shift={(4.2,.14)}]
    \draw[hpGreen!50!black,fill=hpGreen!30,line width=.8pt]
       (-.75,-.72)--(.26,-.72)--(.56,-.58)--(.76,-.23)--(.76,.70)--(-.75,.70)--cycle;
    \node[anchor=west] at (1.03,.27) {$N\cap M\ne\varnothing$, $N\ne M$};
    \node[anchor=west,font=\footnotesize] at (1.03,-.30) {two successive cuts of $N\times I$};
  \end{scope}
  \begin{scope}[shift={(4.2,-1.76)}]
    \draw[hpCutBlue,fill=hpBlue!25,line width=.8pt] (-.7,-.43) rectangle (.7,.43);
    \node[anchor=west] at (1.03,.18) {$N\cap M=\varnothing$};
    \node[anchor=west,font=\footnotesize] at (1.03,-.34) {the facet $N\times I$};
  \end{scope}
\end{tikzpicture}
\caption{The facets of $T_2(G_6,M)$ can be read off the marked hexagon. Its two green edges give hexagonal side facets, and its three blue edges give square side facets. The two bases add two hexagons. The old marked edge and the two cuts supply three more squares. Thus $D T_2(G_6,M)=4G_6+6I^2$.}
\label{fig:prism-facet-types}
\end{figure}

Label the original suspension pairs by $a_i,b_i$, $0\leq i<n$,
and label the vertices introduced at stage $d$ by $c_{d,h}$,
$2\leq d\leq n$, $1\leq h\leq r$.
For $B$, the vertices $a_i,b_i$, $1\leq i<n$, give two facets
$I^{n-i-1}B_i$.  Let $\ell_d,u_d$ be the two neighbors of the new
mark $c_{d,j}$ along its subdivision path at stage $d$.  Each gives
$I^{d-2}B_{n-d+1}$.  If $j=1$, $\ell_d$ is the preceding marked
vertex; otherwise $\ell_d=c_{d,j-1}$, and always $u_d=c_{d,j+1}$.
The remaining $2+(r-2)(n-1)$ vertices give cubes.

For $F$, the initial mark
$a_0$ is retained.  The following table gives the facet types for $F$ and $L$.
\[
\begin{array}{c|c|c}
\text{family}&\text{dual vertex}&\text{facet}\\ \hline
F&a_0,b_0&I^{n-1}\\
F&a_i\ (1\leq i<n)&I^{n-i-1}F_i\\
F&b_i\ (1\leq i<n)&F_{n-1}\\
F&c_{d,1}&I^{d-2}F_{n-d+1}\\
F&c_{d,h}\ (h>1)&I^{n-1}\\[2pt]
L&a_i,b_i\ (0\leq i<n)&L_iL_{n-i-1}\\
L&c_{d,h}&I L_{d-2}L_{n-d}
\end{array}
\]
These descriptions
follow inductively from the same link rule: a link meeting the marked
edge undergoes its indicated prism cut, and a link disjoint from the
mark gains an interval factor.  Summing the displayed types proves
\eqref{eq:generalized-F-diff}--\eqref{eq:internal-B-diff}.

Edge subdivisions preserve flagness and are dual to honest
codimension-two truncations of simple convex polytopes.  To check
indecomposability, use the complement of the graph of the dual flag
sphere.  It is connected for $I$.  At a new step the deleted edge $va$
connects the old complement to the opposite pair $a,b$; every new
subdivision vertex is nonadjacent to $b$.  The complement therefore
remains connected, so the sphere is not a nontrivial join.  The facet
identities prove differential closure.  Finally, each step adds $r+2$
facets, giving the stated count.
\end{proof}

\FloatBarrier

\subsection{Subdividing All Positive Coordinate Edges}
For $r\geq2$, start with the boundary of the $n$-cross-polytope,
\[
 K_n^0=\{a_0,b_0\}*\cdots*\{a_{n-1},b_{n-1}\},
 \qquad\{a_i,b_i\}=\mathbb{S}^0.
\]
In lexicographic order of $(i,j)$, $0\leq i<j<n$, subdivide the
original edge $a_i a_j$ $r$ times, always on the remaining edge
incident to $a_j$.  Write its final path as
$a_i-x_{ij}^0-\cdots-x_{ij}^{r-1}-a_j$.
Let $Q_n^{(r)}$ be the dual simple polytope, and put $Q_0^{(r)}=1$.

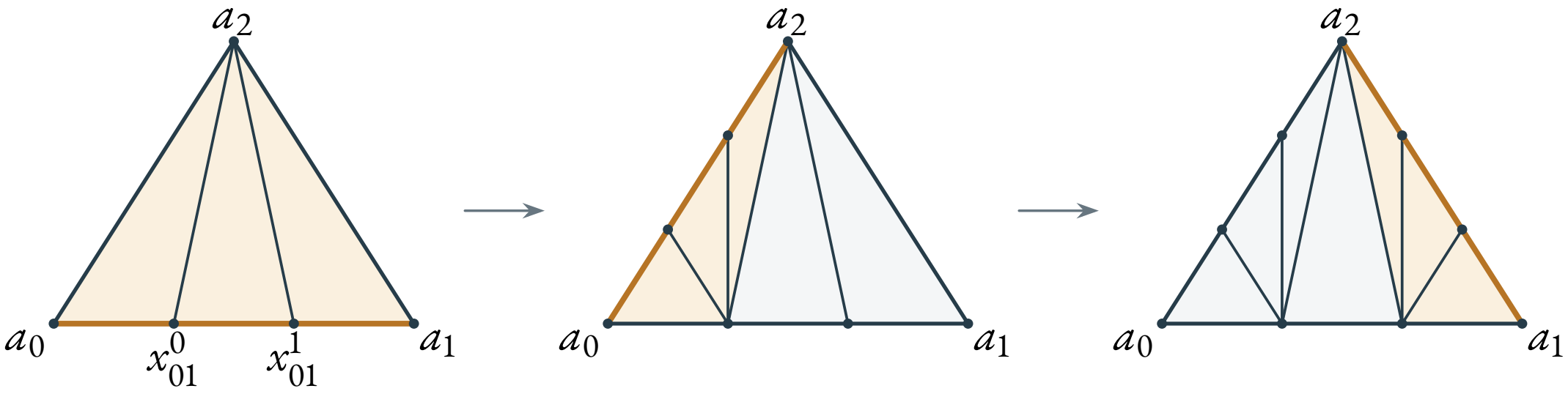
\begin{figure}[!htb]
\centering\small
\begin{tikzpicture}[x=1cm,y=1cm,line cap=round,line join=round]
  \foreach \stage/\x in {1/0,2/5,3/10}{
    \begin{scope}[xshift=\x cm]
      \coordinate (a0) at (0,0);
      \coordinate (a1) at (3.25,0);
      \coordinate (a2) at (1.625,2.55);
      \coordinate (p) at (1.0833,0);
      \coordinate (q) at (2.1667,0);
      \coordinate (u) at (.5417,.85);
      \coordinate (v) at (1.0833,1.70);
      \coordinate (s) at (2.7083,.85);
      \coordinate (t) at (2.1667,1.70);
      \fill[hpNeutral!32] (a0)--(a1)--(a2)--cycle;
      \ifnum\stage=1
        \fill[hpOchre!25] (a0)--(a1)--(a2)--cycle;
      \fi
      \ifnum\stage=2
        \fill[hpOchre!25] (a0)--(p)--(a2)--cycle;
      \fi
      \ifnum\stage=3
        \fill[hpOchre!25] (a1)--(q)--(a2)--cycle;
      \fi
      \draw[hp silhouette] (a0)--(a1)--(a2)--cycle;
      \draw[hp edge] (p)--(a2)--(q);
      \ifnum\stage>1 \draw[hp edge] (u)--(p)--(v);\fi
      \ifnum\stage>2 \draw[hp edge] (s)--(q)--(t);\fi
      \ifnum\stage=1 \draw[draw=hpCutOchre,line width=1.45pt] (a0)--(a1);\fi
      \ifnum\stage=2 \draw[draw=hpCutOchre,line width=1.45pt] (a0)--(a2);\fi
      \ifnum\stage=3 \draw[draw=hpCutOchre,line width=1.45pt] (a1)--(a2);\fi
      \foreach \nodeid in {a0,a1,a2,p,q} \fill[hpInk] (\nodeid) circle (1.3pt);
      \ifnum\stage>1 \foreach \nodeid in {u,v} \fill[hpInk] (\nodeid) circle (1.3pt);\fi
      \ifnum\stage>2 \foreach \nodeid in {s,t} \fill[hpInk] (\nodeid) circle (1.3pt);\fi
      \node[below left,inner sep=1.4pt] at (a0) {$a_0$};
      \node[below right,inner sep=1.4pt] at (a1) {$a_1$};
      \node[above,inner sep=1.4pt] at (a2) {$a_2$};
      \ifnum\stage=1
        \node[below,inner sep=1.8pt] at (p) {$x_{01}^{0}$};
        \node[below,inner sep=1.8pt] at (q) {$x_{01}^{1}$};
      \fi
    \end{scope}
  }
  \draw[hp arrow] (3.71,1.02)--(4.43,1.02);
  \draw[hp arrow] (8.71,1.02)--(9.43,1.02);
\end{tikzpicture}
\caption{The positive triangular facet of the octahedron in the construction of $Q_3^{(2)}$. The highlighted edges are processed in order $a_0a_1$, $a_0a_2$, $a_1a_2$. Each pair of subdivisions adds two vertices to the highlighted edge and divides the shaded triangle into three. The original positive facet has three, five, and finally seven triangles. Each subdivision also acts on the triangle across the highlighted edge.}
\label{fig:complete-edge-order}
\end{figure}

The three steps on the positive octahedral facet $a_0a_1a_2$ are drawn in Figure~\ref{fig:complete-edge-order}.

\begin{proposition}\label{prop:complete-edge-families}
For every fixed $r\geq2$, $(Q_n^{(r)})$ is a strict flag family with
root $G_{r+4}$ and $2n+r\binom n2$ facets for $n\geq1$.
For $n\geq1$ its differential is
\begin{align}
 DQ_n={}&nQ_{n-1}+\sum_{i=0}^{n-1}Q_iI^{n-i-1}\notag\\
 &+2\sum_{0\leq i<j<n}Q_iI^{j-i-1}Q_{n-j}
 +(r-2)\sum_{0\leq i<j<n}Q_iI^{j-i}Q_{n-j-1}.
 \label{eq:complete-edge-diff}
\end{align}
\end{proposition}

\begin{proof}
The vertex-link calculation is
\[
\begin{array}{c|c}
\text{dual vertex}&\text{facet}\\ \hline
b_i&Q_{n-1}\\
a_i&Q_iI^{n-i-1}\\
x_{ij}^0, x_{ij}^{r-1}&Q_iI^{j-i-1}Q_{n-j}\\
x_{ij}^h\ (0<h<r-1)&Q_iI^{j-i}Q_{n-j-1}.
\end{array}
\]
For completeness, these links can be read during the lexicographic
subdivision process.  Deleting coordinate $i$ at $b_i$ preserves the
order of all remaining subdivisions. In the link of $a_i$, each
subdivision incident to $a_i$ replaces the vertex in that direction
by its new neighbor on the path. For $k<\ell<i$, the edge $a_ka_\ell$
is processed before either endpoint has been replaced in this link.
For $k<i<\ell$, the edge $a_ka_i$ is processed before $a_ka_\ell$,
and for $i<k<\ell$, both $a_ia_k$ and $a_ia_\ell$ are processed first.
Thus the first $i$ directions give the nerve of $Q_i$, and each later
direction contributes an opposite pair.

Immediately before processing $(i,j)$, the link of $a_ia_j$ has
the same first $i$ directions and $n-i-2$ opposite pairs. Subdividing
the edge gives each new path vertex this link joined with its two
path neighbors. Of the original positive vertices, only $a_\ell$
with $\ell>j$ and any original endpoint adjacent to the path vertex
can participate in later subdivisions within its link. The former
undergo all their mutual subdivisions. At $x_{ij}^0$ and $x_{ij}^{r-1}$
the adjacent endpoint ($a_i$ and $a_j$, respectively) also undergoes
its subdivisions with those later vertices, before their mutual ones.
These directions therefore give the nerve of $Q_{n-j}$ at either end.
At an internal vertex they give the nerve of $Q_{n-j-1}$, and the
two path neighbors supply a separate opposite pair. Summing gives
\eqref{eq:complete-edge-diff}.

Convexity and flagness follow from edge subdivision.  In the
complement graph all $a_i$ become pairwise adjacent, every $b_i$
is joined to $a_i$, and every $x_{ij}^h$ is joined to both $b_i,b_j$.
It is connected, so the polytope is indecomposable.  The formula
proves closure, and every subdivided edge contributes $r$ new facets.
\end{proof}

The restriction $r\geq2$ is necessary for this differential law:
with a single subdivision, $Q_2^{(1)}$ is a pentagon but $Q_3^{(1)}$
has a hexagonal facet.

\begin{proposition}[Face enumerators]\label{prop:catalogue-gamma}
For $n\geq1$ the four families defined above satisfy
\begin{align*}
 \gamma_{F_n^{(r)}}(t)=\gamma_{B_n^{(r,j)}}(t)
   &=1+r(n-1)t,\\
 \gamma_{L_n^{(r)}}(t)
   &=\sum_{k=0}^{\lfloor n/2\rfloor}\binom{n-k}{k}r^kt^k,\\
 \gamma_{Q_n^{(r)}}(t)
   &=\sum_{k=0}^{\lfloor n/2\rfloor}\binom n{2k}r^kt^k.
\end{align*}
Consequently,
\begin{align*}
 f_0(F_n^{(r)})=f_0(B_n^{(r,j)})
   &=2^{n-2}\bigl(4+r(n-1)\bigr),\\
 f_0(L_n^{(r)})&=2f_0(L_{n-1}^{(r)})+r f_0(L_{n-2}^{(r)}),\\
 f_0(Q_n^{(r)})
   &=\frac{(2+\sqrt r)^n+(2-\sqrt r)^n}{2}.
\end{align*}
The second recurrence applies for $n\geq2$, with initial values $1,2$.
\end{proposition}

\begin{proof}
Apply the codimension-two truncation formula.  All $r$ cut faces at
a prismatic step are copies of the marked facet; these are cubes
for $F,B$ and $L_{n-2}^{(r)}$ for $L$.  This gives the first two
recurrences for $\gamma$.  Immediately before the original edge
$a_i a_j$ is subdivided in the $Q$-construction, its link is dual to
$Q_i^{(r)}\times I^{n-i-2}$: earlier coordinate indices have undergone
all their mutual subdivisions, and the remaining directions are
opposite pairs.  Subsequent subdivisions of that path have the
same link.  Writing $q_n=\gamma_{Q_n^{(r)}}$ therefore gives
\[
 q_n=1+rt\sum_{i=0}^{n-2}(n-i-1)q_i,
 \qquad q_0=q_1=1.
\]
Twice taking differences yields
$q_n=2q_{n-1}+(rt-1)q_{n-2}$, whose solution is the displayed even
binomial sum.  Finally $f_0(P)=2^{\dim P}\gamma_P(1/4)$.
\end{proof}

\subsection{Evolution Equations and Indistinguishable Differential Laws}

Recall the three choices of mark after the $r$ cuts of a prism.
The generalized freehedra $F_n^{(r)}$ retain the inherited cubical
facet as the next mark. The generalized pellytopes $L_n^{(r)}$ mark
the opposite base. The family $B_n^{(r,j)}$ marks the new cubical facet
created by cut $j$, with the same $j$ at every step. The simple
polytope $Q_n^{(r)}$ is dual to a subdivided cross-polytope boundary.
Choose one vertex from each opposite pair and subdivide every edge
between chosen vertices $r$ times in the order of
Proposition~\ref{prop:complete-edge-families}.

Write $\mathcal F,\mathcal L,\mathcal B,\mathcal Q$ for their respective
ordinary generating series. We fix $r\geq1$ for $F,L$ and $r\geq2$ for $B,Q$,
with $1\leq j<r$ for $B$.
With $I$ the segment, the common convention is
\[
 \mathcal X(t,z)=\sum_{n\geq0}\rho_t(X_n)z^n,\qquad
 \rho_t=e^{tD},\qquad \iota=\rho_t(I)=I+2t.
\]
Applying $\rho_t$ to the facet recurrences
\eqref{eq:generalized-F-diff}, \eqref{eq:generalized-L-diff},
\eqref{eq:internal-B-diff}, and~\eqref{eq:complete-edge-diff},
multiplying by $z^n$, and summing over $n$ gives
\begin{align}
 \mathcal F_t&=z^2\mathcal F_z+
 \frac{2z\mathcal F}{1-\iota z}
 +\frac{(r-1)\iota z^2}{(1-\iota z)^2},\label{eq:general-F-PDE}\\
 \mathcal L_t&=(2z+r\iota z^2)\mathcal L^2,
 \label{eq:general-L-PDE}\\
 \mathcal B_t&=\frac{4z\mathcal B-2z}{1-\iota z}
 +\frac{(r-2)\iota z^2}{(1-\iota z)^2},\label{eq:internal-B-PDE}\\
 \mathcal Q_t&=z^2\mathcal Q_z+
 \frac{z(2+(r-2)\iota z)}{1-\iota z}\mathcal Q^2
 -\frac{\iota z^2}{1-\iota z}\mathcal Q.
 \label{eq:complete-edge-PDE}
\end{align}
Every initial series retains the polytope generators as independent
coefficients.  In particular,
\begin{align*}
\mathcal L(t,z)
 &=\frac{\mathcal L(0,z)}
 {1-\bigl(2tz+r(It+t^2)z^2\bigr)\mathcal L(0,z)},\\
\mathcal B(t,z)
 &=\frac{(1-Iz)^2\mathcal B(0,z)-2tz+r(It+t^2)z^2}
 {(1-(I+2t)z)^2},\\
\mathcal F(t,z)
 &=\frac{(1-(I+t)z)^2\mathcal F(0,z/(1-tz))
       +(r-1)(It+t^2)z^2}
 {(1-(I+2t)z)^2}.
\end{align*}
These are identities of formal power series; the formulas follow by
separation, an integrating factor, and characteristics, respectively.

\begin{proposition}[Differential rings of the internal-mark families $B^{(r,j)}$]
\label{prop:internal-distinction}
Fix $r\geq2$. For each $1\leq j<r$, let
$R_{r,j}=\mathbb Z[B_1^{(r,j)},B_2^{(r,j)},\ldots]$ be the subring
of $\mathcal P_{\mathrm s}$ generated by marking the $j$th new facet at
each prism step. The subrings $R_{r,j}$ for
$1\leq j\leq\lfloor r/2\rfloor$ are pairwise distinct.
For any $1\leq j,j'<r$, the assignment
$B_n^{(r,j)}\mapsto B_n^{(r,j')}$ in every positive degree extends
to an isomorphism $R_{r,j}\cong R_{r,j'}$ of graded differential rings.
\end{proposition}

\begin{proof}
In dimension four, the intersection graph of the cubical facets is
\[
 \operatorname{Path}_{r+1}\sqcup\operatorname{Path}_{r+1}
 \sqcup\operatorname{Path}_{j-1}\sqcup\operatorname{Path}_{r-j-1},
\]
where the subscript counts vertices and empty paths are omitted.
The first component is the initial polygonal cycle with the mark
$c_{2,j}$ and its two neighbors deleted.  The second has vertices
$c_{3,j},c_{4,1},\ldots,c_{4,r}$ in this order.  The remaining
components are the path $c_{2,j},c_{3,1},\ldots,c_{3,j-2}$ when
$j\geq2$, and the path $c_{3,j+2},\ldots,c_{3,r}$.
The link labels used above identify exactly these facets as cubes;
the subdivision adjacency rule gives the indicated path edges and
no edges between the four lists.  Their component sizes distinguish
$j$ up to the reflection $j\leftrightarrow r-j$.  On the other hand,
\eqref{eq:internal-B-diff} is independent of $j$, as is the evolution equation
\eqref{eq:internal-B-PDE} for the corresponding series
$\mathcal B^{(r,j)}(t,z)=\sum_{n\geq0}\rho_t(B_n^{(r,j)})z^n$.
The generators are algebraically independent.  The indicated polynomial-ring
isomorphism therefore commutes with $D$.
\end{proof}

\begin{figure}[!htb]
\centering\small
\begin{tikzpicture}[font=\small,line cap=round,line join=round]
  \foreach \row/\j in {0/1,-1.05/2}{
    \node[anchor=east] at (-.45,\row) {$B_4^{(4,\j)}$};
    \foreach \start in {0,3.65}{
      \draw[hpInk!80,line width=1pt] (\start,\row)--({\start+2.48},\row);
      \foreach \i in {0,...,4}
        \filldraw[draw=hpInk,fill=hpBlue] ({\start+.62*\i},\row) circle (2.9pt);
    }
    \ifnum\j=1
      \draw[hpCutOchre,line width=1.2pt] (7.35,\row)--(8.60,\row);
    \fi
    \foreach \x in {7.35,8.60}
      \filldraw[draw=hpCutOchre,fill=hpOchre] (\x,\row) circle (3pt);
  }
\end{tikzpicture}
\caption{Each dot is a cubical facet and an edge indicates intersection. Moving the mark from $j=1$ to $j=2$ leaves the two five-vertex paths and separates the two ochre vertices. This distinguishes the polytopes although both families satisfy the same facet equation.}
\label{fig:internal-mark-graphs}
\end{figure}
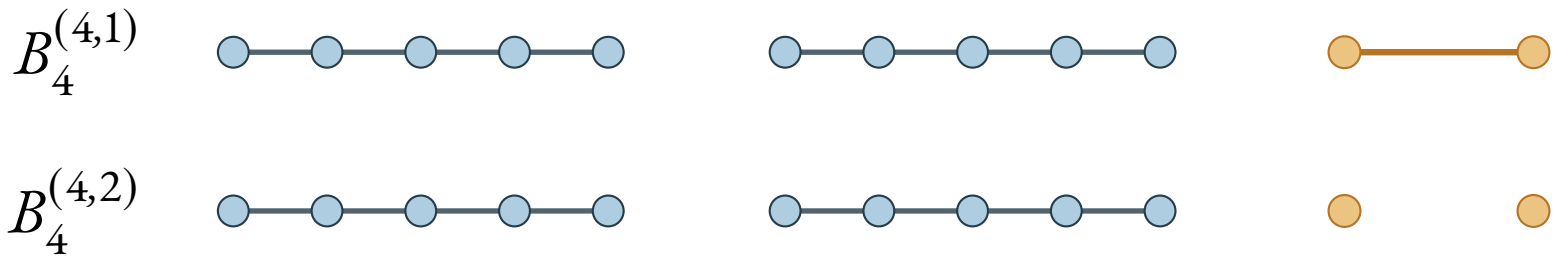

For example, at $r=4$ the component sizes are $(5,5,2)$ for $j=1$
and $(5,5,1,1)$ for $j=2$ (Figure~\ref{fig:internal-mark-graphs}). Thus even the complete differential law
does not determine the embedded polyhedral family.

If $N_m$ denotes the number of complete strict families rooted at
$G_m$, these constructions, together with associahedra, permutohedra,
and the two-cube family, give
\[
 N_5\geq3,\qquad N_6\geq6,\qquad
 N_m\geq3+\left\lfloor\frac{m-4}{2}\right\rfloor\quad(m\geq6).
\]
The first three prismatic constructions are separated in dimension
four by their facet types, and $Q$ already has more facets in dimension
three.  No claim of infinitely many families at a fixed polygonal
root follows from these estimates.

\FloatBarrier

\section{Real-Rootedness of Hochschild Polynomials}\label{sec:hoch-polynomials}

Pilaud and Poliakova introduced the polytopes $H_{m,n}$ and enumerated
their faces by the ranks of lighted shades
\cite[Proposition~32]{PilaudPoliakova}. We call the corresponding
$h$-polynomials $h_{m,n}(z)=h_{H_{m,n}}(z)$ the \emph{Hochschild
polynomials}. Thus their coefficients are determined by the face
enumeration in that work. The location and multiplicities of their
zeros were not addressed there. We derive an exponential generating
series from the face flow and use it to determine both. Throughout
this section $m,n\geq0$, $m+n\geq1$, and $d=m+n-1$.

\begin{theorem}[The Hochschild polynomial series]\label{thm:hoch-h-series}
Put $E=\exp((1-z)u)$. Then
\begin{equation}\label{eq:hoch-h-series}
 \mathscr H(u,x;z)
 :=\sum_{m+n\geq1}h_{m,n}(z)\frac{u^m}{m!}x^n
 =\frac{E(1-zx)-(1-x)}{(1-x)-zE(1-zx)} .
\end{equation}
For $m\geq1$, the $h$-polynomial of the $(m-1)$-dimensional
permutohedron $\Pe_{m-1}$ is the $m$th Eulerian polynomial
\cite[p.~222, equation~(4)]{PostnikovReinerWilliams}
\[
 h_{\Pe_{m-1}}(z)=A_m(z):=\sum_{\pi\in\mathfrak S_m}z^{\operatorname{des}(\pi)},
\]
where $\operatorname{des}(\pi)$ counts the indices $1\leq i<m$
with $\pi(i)>\pi(i+1)$. Set $A_0(z)=1$ and write
$A(u)=\sum_{m\geq0}A_m(z)u^m/m!$. The coefficient series are
\begin{equation}\label{eq:hoch-h-eulerian}
 [x^0]\mathscr H=A(u)-1,\qquad
 [x^n]\mathscr H=A'(u)\bigl(1+zA(u)\bigr)^{n-1}
 \quad(n\geq1).
\end{equation}
Here the prime denotes differentiation in $u$. For fixed $m\geq1$, put
$q=x/(1-(1+z)x)$. Then
\[
 \sum_{n\geq0}h_{m,n}(z)x^n
 =(1+q)(1+zq)^m A_m\!\left(\frac{z(1+q)}{1+zq}\right).
\]
\end{theorem}

\begin{proof}
Apply the multiplicative character $[P]\mapsto1$ to the face flow
\eqref{eq:hoch-solution}. Its initial series is
$W(u,x)=e^u/(1-x)-1$, and the coefficient for $P$ at time $t$ is
$c_P(t)=\sum_{j=0}^d f_{d-j}(P)t^j$.
By \eqref{eq:hgamma},
$h_P(z)=(1-z)^d c_P(z/(1-z))$. In the specialized flow replace
$(t,u,x)$ by $(z/(1-z),(1-z)u,(1-z)x)$ and divide the series by
$1-z$. This gives \eqref{eq:hoch-h-series} since $d=m+n-1$.
Euler's generating function gives $A(u)=(1-z)E/(1-zE)$
\cite[Theorem~1.6]{PetersenEulerian}.
Setting $x=0$ in \eqref{eq:hoch-h-series} gives
$\mathscr H(u,0;z)=(E-1)/(1-zE)=A(u)-1$. Comparing coefficients
of $u^m/m!$ gives $h_{m,0}(z)=A_m(z)$ for $m\geq1$.
Since $H_{m,0}\cong\Pe_{m-1}$ by Proposition~\ref{prop:hoch-known},
$A_m(z)$ is the $h$-polynomial of this permutohedron.
For $n\geq1$, expansion in $x$ gives the second identity
in \eqref{eq:hoch-h-eulerian}. For the fixed-$m$ formula put
$y=z(1+q)/(1+zq)$ and write $A_y(v)=\sum_{j\geq0}A_j(y)v^j/j!$.
Since $(1-y)(1+zq)=1-z$, Euler's generating function gives
\[
 1+\mathscr H(u,x;z)
 =(1+q)\frac{(1-y)E}{1-yE}
 =(1+q)A_y\bigl((1+zq)u\bigr),
\]
where the first equality follows from \eqref{eq:hoch-h-series}.
Taking the coefficient of $u^m/m!$ gives the asserted series.
The coefficients are polynomials in $z$, so all specializations are
taken coefficientwise.
\end{proof}

The two boundary series also determine the whole numerical series by
a formal group law. Put $e_z(u)=\mathscr H(u,0;z)$ and
$w_z(x)=\mathscr H(0,x;z)=x/(1-(1+z)x)$. Then
\begin{equation}\label{eq:hoch-todd-addition}
 \mathscr H(u,x;z)=F_z(e_z(u),w_z(x)),\qquad
 F_z(v,w)=\frac{v+w+(1+z)vw}{1-zvw}.
\end{equation}
This is the two-parameter Todd formal group of Buchstaber and Veselov
at parameters $(s,t)=(1,z)$ \cite[Section~4, (24)--(25)]{BVTheta}.
Indeed $c_z(y)=(1+y)/(1+zy)$ satisfies
$c_z(F_z(v,w))=c_z(v)c_z(w)$. Formula~\eqref{eq:hoch-h-series} gives
$c_z(e_z(u))=E$ and $c_z(w_z(x))=(1-zx)/(1-x)$, whose product is
$c_z(\mathscr H(u,x;z))$. In particular,
$F_z(e_z(u),e_z(v))=e_z(u+v)$. Since $e_z'(0)=1$, we may
substitute $v=e_z^{\langle-1\rangle}(q)$ with $q=w_z(x)$ to obtain
\[
 \mathscr H(u,x;z)=e_z\!\left(u+e_z^{\langle-1\rangle}(q)\right).
\]
For the second substitution formula in the introduction, write
$c_z(v)=1+(1-z)\phi_{-z}(v)$, with $\phi_t$ as in
\eqref{eq:intro-substitution-flow}. Since $\phi_{-z}(q)=\phi_1(x)$,
the identity $c_z(\mathscr H)=E c_z(q)$ gives
\[
 \phi_{-z}(\mathscr H(u,x;z))
 =E\phi_1(x)+\frac{E-1}{1-z}.
\]
Applying $\phi_z$ gives the stated formula. These identities hold
coefficientwise in $\mathbb Q[z]$, including at $z=1$ by specialization.

The permutohedral boundary gives $h_{m,0}=A_m$ and
$h_{m,1}=A_{m+1}$ in the admissible ranges. On the opposite boundary,
$h_{0,n}=(1+z)^{n-1}$. For $n\geq2$ one recovers the freehedral polynomial of \cite[Proposition~11, equation~(39)]{CombeHochschild}
\[
 h_{1,n}(z)=(1+z)^n+(n-1)z(1+z)^{n-2}.
\]

\begin{theorem}[Zeros of the Hochschild polynomials]\label{thm:hoch-real-roots}
All zeros of $h_{m,n}$ are real and strictly negative. Every zero
different from $-1$ is simple. The multiplicity of $-1$ is
\[
                \max\{n-m-1,\ d\bmod 2\},
\]
where $d\bmod 2$ is $0$ or $1$, and multiplicity zero means that
$-1$ is not a root. In particular, $h_{m,n}$ has no
multiple roots if and only if $n\leq m+2$. The constant polynomials
in dimension zero satisfy this criterion.
\end{theorem}

\begin{figure}[!htb]
\centering
\begin{tikzpicture}[font=\footnotesize,line join=round,line cap=round,
  hp three/.style={draw=hpCutBlue,line width=1.12pt},
  hp four/.style={draw=hpCutOchre,line width=1.20pt,dash pattern=on 5pt off 2pt},
  hp five/.style={draw=hpGreen!45!black,line width=1.25pt,dash pattern=on 1pt off 1.9pt}]
\foreach \side/\shift/\xmin/\xmax/\ymin/\ymax in
 {1/0/-1.36/-.64/-.55/.94,2/8.15/-.4/0/-.36/1.05}{
  \begin{scope}[xshift=\shift cm]
    \def\pw{6.45}\def\ph{3.80}
    \pgfmathsetmacro{\sx}{\pw/(\xmax-\xmin)}
    \pgfmathsetmacro{\sy}{\ph/(\ymax-\ymin)}
    \pgfmathsetmacro{\axisH}{-\ymin*\sy}
    \path[fill=hpNeutral!10] (0,0) rectangle (\pw,\ph);
    \draw[hpInk!45,line width=.35pt] (0,0) rectangle (\pw,\ph);
    \ifnum\side=1
      \def\xticks{-1.3,-1.2,-1,-0.8,-0.7}
      \def\yticks{-0.5,0,0.5}
      \node[font=\small,anchor=south] at ({.5*\pw},\ph) {At the common zero};
      \draw[hpInk!34,densely dashed,line width=.4pt]
            ({(-1-\xmin)*\sx},0)--({(-1-\xmin)*\sx},\ph);
    \else
      \def\xticks{-0.4,-0.3,-0.2,-0.1,0}
      \def\yticks{0,0.5,1}
      \node[font=\small,anchor=south] at ({.5*\pw},\ph) {The other zeros in $(-1,0)$};
    \fi
    \foreach \val in \xticks {
      \pgfmathsetmacro{\xt}{(\val-\xmin)*\sx}
      \draw[hpInk!70,line width=.4pt] (\xt,0)--(\xt,-.083)
        node[below,inner sep=2pt] {$\pgfmathprintnumber[fixed,precision=1]{\val}$};
    }
    \foreach \val in \yticks {
      \pgfmathsetmacro{\yt}{(\val-\ymin)*\sy}
      \draw[hpInk!70,line width=.4pt] (0,\yt)--(-.08,\yt)
        node[left,inner sep=2pt] {$\pgfmathprintnumber[fixed,precision=1]{\val}$};
    }
    \draw[hpInk!68,line width=.55pt] (0,\axisH)--(\pw,\axisH);
    \node[anchor=north east,inner sep=0pt] at (\pw,-.49) {$z$};
    \begin{scope}
      \clip (0,0) rectangle (\pw,\ph);
      \foreach \n/\sty in {3/three,4/four,5/five}
        \draw[hp \sty] plot[variable=\zz,domain=\xmin:\xmax,samples=96]
              ({(\zz-\xmin)*\sx},{((1+\zz)^(\n-2)*(\zz*\zz+(\n+1)*\zz+1)-\ymin)*\sy});
    \end{scope}
    \ifnum\side=2
      \foreach \n/\col in {3/hpCutBlue,4/hpCutOchre,5/hpGreen!45!black}{
        \pgfmathsetmacro{\rr}{-2/((\n+1)+sqrt((\n+1)*(\n+1)-4))}
        \filldraw[draw=white,fill=\col,line width=.40pt]
           ({(\rr-\xmin)*\sx},\axisH) circle[radius=2.4pt];
      }
    \fi
  \end{scope}
}
\foreach \xx/\sty/\n in {3/three/3,6.5/four/4,10/five/5}{
  \draw[hp \sty] (\xx,-.96)--({\xx+.88},-.96);
  \node[right,inner sep=3pt] at ({\xx+.88},-.96) {$h_{1,\n}(z)$};
}
\end{tikzpicture}
\caption{Graphs of the freehedral Hochschild polynomials
$h_{1,n}(z)=(1+z)^{n-2}\bigl(z^2+(n+1)z+1\bigr)$ for $n=3,4,5$.
At $z=-1$ the blue curve crosses the horizontal axis transversely, the
ochre curve touches the axis and turns back, and the green curve crosses
it with a horizontal tangent. The
multiplicities are $1,2,3$, respectively. Each marked zero in the right
panel has a reciprocal zero in $(-\infty,-1)$, accounting for all roots.}
\label{fig:hoch-polynomial-curves}
\end{figure}
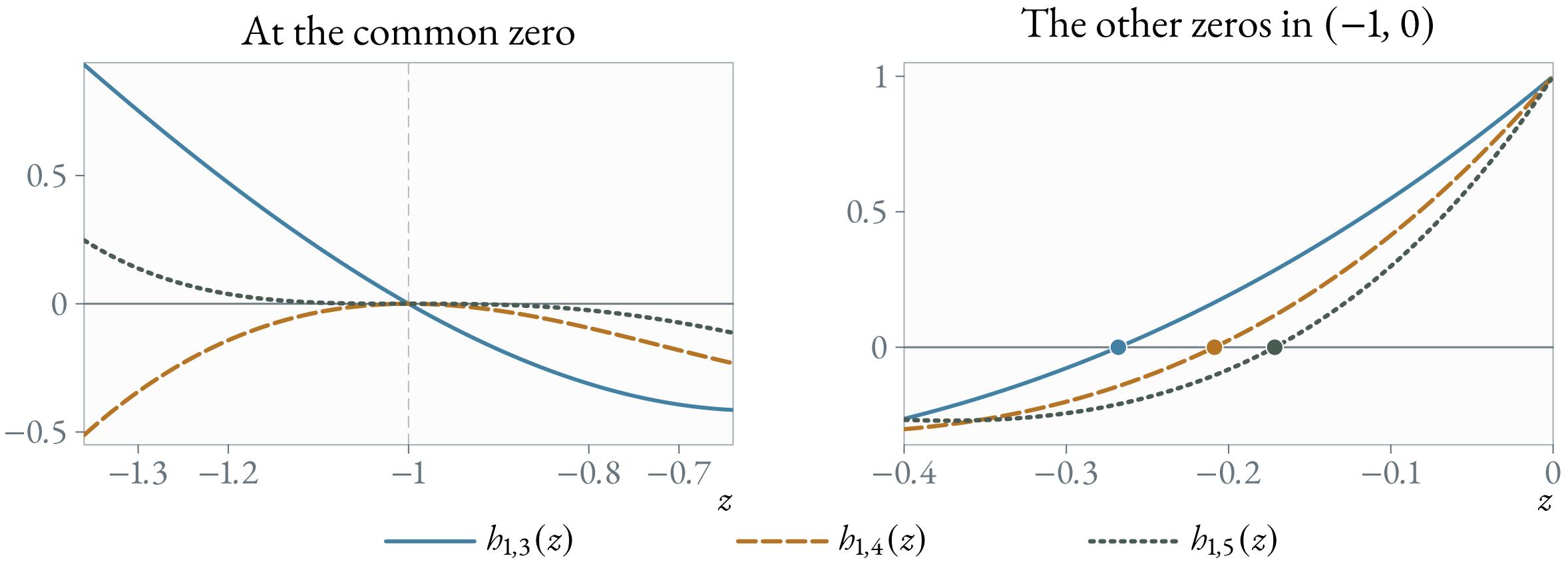

For one light the freehedral formula factors as $(1+z)^{n-2}(z^2+(n+1)z+1)$ for $n\geq2$. Figure~\ref{fig:hoch-polynomial-curves} shows how the graph changes at $-1$ when one more unit of weight is added.

\begin{proof}
First take $n\geq1$. The change of variables $a=(1+z)/(1-z)$
identifies the negative real $z$-axis with $-1<a<1$. Introduce a
second variable $b$ and define
\[
 G_{0,n}(a,b)=(a+b)^{n-1},\qquad
 G_{m+1,n}(a,b)=\partial_b\bigl((b^2-1)G_{m,n}(a,b)\bigr).
\]
The coefficient formula of Theorem~\ref{thm:hoch-h-series} gives
\begin{equation}\label{eq:hoch-cayley-roots}
 h_{m,n}(z)=\left(\frac{1-z}{2}\right)^d G_{m,n}(a,a).
\end{equation}
Indeed, put $b=(1+zE)/(1-zE)$, so that $b=a$ at $u=0$.
Then $1+zA=(1-z)(a+b)/2$, $A'=(b^2-1)/(a^2-1)$, and
$\partial_u=((1-z)/2)(b^2-1)\partial_b$. Applying $\partial_u^m$
to $A'(1+zA)^{n-1}$ at $u=0$ proves
\eqref{eq:hoch-cayley-roots}.

For $-1\leq a\leq1$ fixed, $G_{m,n}(a,b)$ has degree $d$ in $b$.
Its $d$ roots, counted with multiplicity, lie in $[-1,1]$. Indeed,
each recursion step adjoins the roots $-1,1$ and then differentiates,
so the assertion follows by Rolle's theorem from the initial root
$-a$ of multiplicity $n-1$. For $-1<a<1$, both endpoints remain
simple roots of the polynomial being differentiated. Between each
pair of consecutive distinct roots its derivative has one simple
root, and at an old root of multiplicity $k$ it has multiplicity
$k-1$. Thus the only possible repeated root of $G_{m,n}(a,b)$
as a polynomial in $b$ is the inherited root $b=-a$, when
$n-1-m\geq2$.

Order the roots as $r_1(a)\leq\cdots\leq r_d(a)$. Each is continuous
and nonincreasing in $a$. To see monotonicity, recall that the ordered
roots of a derivative are nondecreasing functions of each ordered root
of the original polynomial. For distinct roots $t_i$, a derivative
root $w$ in a gap satisfies $\sum_i(w-t_i)^{-1}=0$, so
\[
 \frac{\partial w}{\partial t_j}
   =\frac{(w-t_j)^{-2}}{\sum_i(w-t_i)^{-2}}>0.
\]
Continuity gives the assertion for repeated roots. Initially all
roots equal $-a$, and the recursion only adjoins two fixed endpoints
and differentiates. Hence $r_i(a)-a$ is strictly decreasing.
Moreover, $G_{m,n}(-1,-1)=(-2)^d$ and $G_{m,n}(1,1)=2^d$, so each
$r_i(a)-a$ changes sign exactly once in $(-1,1)$.

Figure~\ref{fig:roots-crossing} shows the crossings for $h_{1,4}$, including the two branches that coincide identically at $b=-a$.

\begin{figure}[!htb]
\centering\small
\begin{tikzpicture}[font=\small,line join=round,line cap=round]
  \begin{scope}[x=2.55cm,y=2.55cm]
    \path[fill=hpNeutral!15] (-1,-1) rectangle (1,1);
    \draw[hpInk!45,line width=.35pt] (-1,-1) rectangle (1,1);
    \draw[hp arrow] (-1.08,0)--(1.12,0) node[right] {$a$};
    \draw[hp arrow] (0,-1.09)--(0,1.14) node[above] {$b$};
    \foreach \i in {-1,1}{
      \draw[hpInk!65] (\i,.023)--(\i,-.023);
      \draw[hpInk!65] (.02,\i)--(-.02,\i);
    }
    \node[below left,font=\footnotesize] at (-1,0) {$-1$};
    \node[below right,font=\footnotesize] at (1,0) {$1$};
    \node[above left,font=\footnotesize] at (0,1) {$1$};
    \node[below left,font=\footnotesize] at (0,-1) {$-1$};
    \draw[hpCutBlue,line width=1.05pt] plot[variable=\x,domain=-1:1,samples=65]
      (\x,{(-\x+sqrt(\x*\x+15))/5});
    \draw[hpCutBlue,line width=1.05pt] plot[variable=\x,domain=-1:1,samples=65]
      (\x,{(-\x-sqrt(\x*\x+15))/5});
    \draw[hpCutOchre,line width=1.35pt] (-1,1)--(1,-1);
    \draw[hpInk,dash pattern=on 3.5pt off 2.3pt,line width=.95pt] (-1,-1)--(1,1);
    \foreach \s in {-1,1}
      \filldraw[fill=hpCutBlue,draw=white,line width=.55pt]
        ({\s*sqrt(3/7)},{\s*sqrt(3/7)}) circle[radius=2.5pt];
    \draw[fill=white,draw=hpCutOchre,line width=.95pt] (0,0) circle[radius=3.6pt];
    \fill[hpCutOchre] (0,0) circle[radius=1.4pt];
  \end{scope}
  \draw[hpCutBlue,line width=1.05pt] (4.15,1.73)--(4.96,1.73);
  \node[right] at (5.12,1.73) {$5b^2+2ab-3=0$};
  \draw[hpCutOchre,line width=1.35pt] (4.15,.90)--(4.96,.90);
  \node[right] at (5.12,.90) {$b=-a$\quad (double)};
  \draw[hpInk,dash pattern=on 3.5pt off 2.3pt,line width=.95pt] (4.15,.07)--(4.96,.07);
  \node[right] at (5.12,.07) {$b=a$};
  \node[anchor=west] at (4.13,-1.01) {$h_{1,4}(z)=(1+z)^2(z^2+5z+1)$};
  \node[anchor=west] at (4.13,-1.79) {$z=(a-1)/(a+1)$};
\end{tikzpicture}
\caption{Diagonal crossings for $G_{1,4}(a,b)=(a+b)^2(5b^2+2ab-3)$. The blue branches meet $b=a$ at $a=\pm\sqrt{3/7}$. At the origin the diagonal meets the double branch, giving the double zero $z=-1$.}
\label{fig:roots-crossing}
\end{figure}
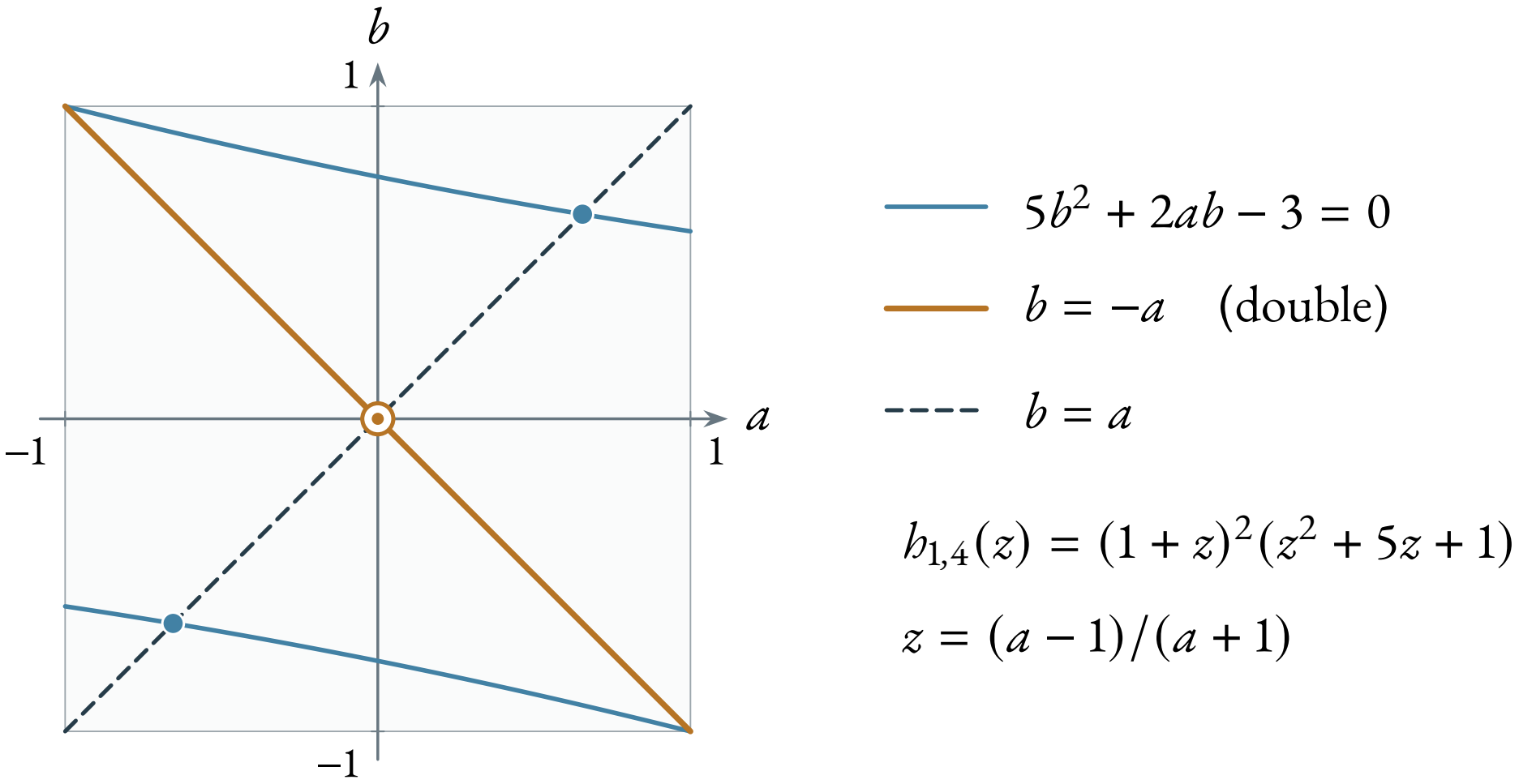

Two crossings at the same $a$ require a repeated root in $b$, hence
$b=-a$. On the diagonal this can occur only at $a=0$. When
$e=n-1-m\geq1$, repeated differentiation gives
\[
 G_{m,n}(a,b)=(a+b)^e
 \left(\frac{(n-1)!}{e!}(b^2-1)^m+(a+b)R(a,b)\right)
\]
for some polynomial $R$. The diagonal root at zero then has
multiplicity exactly $e$. Thus every crossing is a simple zero
apart from the stated multiplicity at zero: counting the $d$
crossings already accounts for the full degree, since
$\deg G_{m,n}(a,a)\leq d$. If $e\leq0$ the crossings are all
distinct, and $G_{m,n}(-a,-a)=(-1)^d G_{m,n}(a,a)$ shows that zero
is a root precisely when $d$ is odd. Formula~\eqref{eq:hoch-cayley-roots}
transports the conclusions to $z$, with $a=0$ corresponding to $z=-1$.
Finally, for $n=0$ and $m\geq1$, $h_{m,0}=A_m=h_{m-1,1}$.
The case just proved gives simple negative roots and multiplicity
$(m-1)\bmod 2$ at $-1$, as asserted.
\end{proof}

\begin{remark}[Euler-like polynomials and Simion's recurrence]\label{rem:hoch-simion}
Theorem~\ref{thm:hoch-h-series} describes the Hochschild polynomials
as Euler-like polynomials. For each $n\geq1$ their exponential
generating series in $m$ is $A'(u)(1+zA(u))^{n-1}$, where $A(u)$
is the classical Eulerian series. To relate their zeros to Simion's
Sturm theorem for multiset compositions \cite[Theorem~1]{Simion},
fix $-1<a<1$ and put $P_m(x)=2^{-m}xG_{m,n}(a,2x+1)$ in the
preceding proof. Then
\[
 P_0(x)=x(a+2x+1)^{n-1},\qquad
 P_{m+1}(x)=xP_m(x)+x(x+1)P_m'(x).
\]
This is Simion's recurrence for adjoining a new singleton type to a
multiset \cite[\S3.2, (7)]{MaWang}. For fixed $a$, the zeros of $P_0$
lie in $[-1,0]$, so the zeros of successive $P_m$ interlace in that
interval \cite[Corollary~3]{MaWang}.
As $a$ varies, the diagonal specialization $b=a$ in
\eqref{eq:hoch-cayley-roots} gives the negative real zeros of
$h_{m,n}$. The crossings are simple away from $a=0$, and the
multiplicity at $a=0$ gives the criterion $n\leq m+2$ for all
zeros to be simple.
\end{remark}

\begin{corollary}\label{cor:hoch-gamma-degree}
For $n\geq1$,
$\deg\gamma_{H_{m,n}}=\min\{m,\lfloor d/2\rfloor\}$.
If $n\geq m+1$, the leading coefficient of $\gamma_{H_{m,n}}$ is
$(n-1)!/(n-1-m)!$.
\end{corollary}
\begin{proof}
The multiplicity of $-1$ in the $\gamma$-expansion \eqref{eq:hgamma}
is $d-2\deg\gamma_{H_{m,n}}$. For $e=n-1-m\geq0$, the
factorization in the proof also holds at $e=0$. Dividing
\eqref{eq:hoch-cayley-roots} by $(1+z)^e$ and taking $z=-1$
gives $(-1)^m(n-1)!/e!$. In the $\gamma$-expansion this is
$(-1)^m$ times the coefficient of degree $m$.
\end{proof}

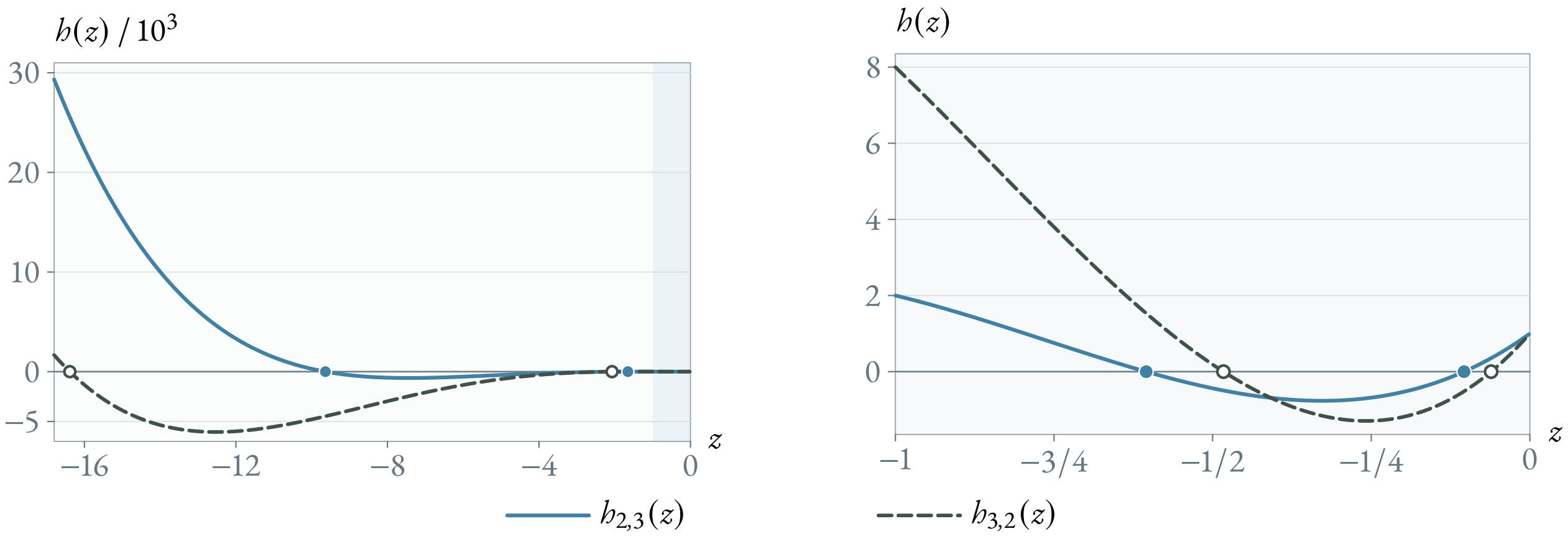
\begin{figure}[!htb]
\centering
\begin{tikzpicture}[font=\footnotesize,line cap=round,line join=round,
  q blue/.style={draw=hpCutBlue,line width=1.15pt},
  q green/.style={draw=hpGreen!40!black,line width=1.1pt,dash pattern=on 4pt off 2pt}]
  \begin{scope}[x=4.03cm,y=.106cm]
    \fill[hpNeutral!11] (-1.68,-7) rectangle (0,31);
    \fill[hpBlue!25] (-.1,-7) rectangle (0,31);
    \draw[hpInk!45,line width=.36pt] (-1.68,-7) rectangle (0,31);
    \foreach \yy/\lab in {-5/{-5},0/0,10/10,20/20,30/30}{
      \draw[hpInk!17,line width=.3pt] (-1.68,\yy)--(0,\yy);
      \draw[hpInk!70,line width=.4pt] (-1.68,\yy)--(-1.697,\yy)
        node[left,inner sep=2pt] {$\lab$};
    }
    \node[anchor=south west,inner sep=0pt] at (-1.68,32.5) {$h(z)\,/\,10^3$};
    \foreach \xx/\lab in {-1.6/{-16},-1.2/{-12},-.8/{-8},-.4/{-4},0/0}{
      \draw[hpInk!70,line width=.4pt] (\xx,-7)--(\xx,-7.6)
        node[below,inner sep=2pt] {$\lab$};
    }
    \node[right,inner sep=0pt] at (.046,-7) {$z$};
    \draw[hpInk!65,line width=.5pt] (-1.68,0)--(0,0);
    \draw[q blue] plot[variable=\u,domain=-1.68:0,samples=150]
      (\u,{(((10*\u+12)*\u+2.4)*\u+.12)*\u+.001});
    \draw[q green] plot[variable=\u,domain=-1.68:0,samples=150]
      (\u,{(((10*\u+19)*\u+4.4)*\u+.19)*\u+.001});
    \foreach \rr in {-9.63790035,-1.65360227}
      \filldraw[fill=hpCutBlue,draw=white,line width=.45pt] ({\rr/10},0) circle[radius=1.85pt];
    \foreach \rr in {-16.38519128,-2.07089500}
      \filldraw[fill=white,draw=hpGreen!40!black,line width=.8pt] ({\rr/10},0) circle[radius=1.65pt];
  \end{scope}
  \begin{scope}[xshift=2.18cm,x=6.75cm,y=.405cm]
    \fill[hpBlue!11] (0,-1.65) rectangle (1,8.35);
    \draw[hpInk!45,line width=.36pt] (0,-1.65) rectangle (1,8.35);
    \foreach \yy in {0,2,4,6,8}{
      \draw[hpInk!18,line width=.30pt] (0,\yy)--(1,\yy);
      \draw[hpInk!70,line width=.4pt] (0,\yy)--(-.011,\yy)
        node[left,inner sep=2pt] {$\yy$};
    }
    \node[anchor=south west,inner sep=0pt] at (0,8.76) {$h(z)$};
    \foreach \xx/\lab in {0/{-1},.25/{-3/4},.5/{-1/2},.75/{-1/4},1/0}{
      \draw[hpInk!70,line width=.4pt] (\xx,-1.65)--(\xx,-1.82)
        node[below,inner sep=2pt] {$\lab$};
    }
    \node[right,inner sep=0pt] at (1.029,-1.65) {$z$};
    \draw[hpInk!65,line width=.5pt] (0,0)--(1,0);
    \draw[q blue] plot[variable=\zz,domain=-1:0,samples=96]
      ({1+\zz},{(((\zz+12)*\zz+24)*\zz+12)*\zz+1});
    \draw[q green] plot[variable=\zz,domain=-1:0,samples=96]
      ({1+\zz},{(((\zz+19)*\zz+44)*\zz+19)*\zz+1});
    \foreach \rr in {-.60474034,-.10375704}
      \filldraw[fill=hpCutBlue,draw=white,line width=.45pt] ({1+\rr},0) circle[radius=2.15pt];
    \foreach \rr in {-.48288300,-.06103072}
      \filldraw[fill=white,draw=hpGreen!40!black,line width=.8pt] ({1+\rr},0) circle[radius=1.85pt];
  \end{scope}
  \draw[q blue] (-1.95,-1.53)--(-1.08,-1.53);
  \node[right,inner sep=3pt] at (-1.08,-1.53) {$h_{2,3}(z)$};
  \draw[q green] (2,-1.53)--(2.87,-1.53);
  \node[right,inner sep=3pt] at (2.87,-1.53) {$h_{3,2}(z)$};
\end{tikzpicture}
\caption{Two quartic Hochschild polynomials on an interval containing all
their zeros. The shaded strip $[-1,0]$ is enlarged at right. The two
marked zeros of each polynomial on the left are the reciprocals of the two
marked on the right. The values $h_{2,3}(-1)=2$ and $h_{3,2}(-1)=8$
give the leading coefficients of the corresponding $\gamma$-polynomials.}
\label{fig:reciprocal-quartics}
\end{figure}

Interchanging the two parameters gives the quartics
\[
 \begin{aligned}
 h_{2,3}(z)&=z^4+12z^3+24z^2+12z+1,\\
 h_{3,2}(z)&=z^4+19z^3+44z^2+19z+1 .
 \end{aligned}
\]
Their palindromic coefficients pair each zero in $(-1,0)$ with its reciprocal below $-1$ (Figure~\ref{fig:reciprocal-quartics}). Both $\gamma$-polynomials have degree two. Their leading coefficients give $h_{2,3}(-1)=2$ and $h_{3,2}(-1)=8$.

The value at $z=-1$ has a geometric interpretation. Let
$X_{m,n}^{\mathbb R}$ be the real Hochschild variety associated with
$H_{m,n}$~\cite{ChoiYoon}. Its mod~$2$ Betti numbers are the
coefficients of $h_{m,n}(z)$ by the small-cover theorem
\cite[Theorem~3.1]{DavisJanuszkiewicz}. Thus
$\chi(X_{m,n}^{\mathbb R})=h_{m,n}(-1)$, and the multiplicity
formula in Theorem~\ref{thm:hoch-real-roots} gives
\[
 \chi(X_{m,n}^{\mathbb R})\ne0
 \quad\Longleftrightarrow\quad
 m+n-1\text{ is even and }n\leq m+1.
\]
Specializing \eqref{eq:hoch-h-series} at $z=-1$ gives the generating
series of these Euler characteristics.
\begin{equation}\label{eq:hoch-tanh}
 \sum_{\substack{m,n\geq0\\m+n\geq1}}
 \chi(X_{m,n}^{\mathbb R})\frac{u^m}{m!}x^n
 =\mathscr H(u,x;-1)=\frac{\tanh u+x}{1+x\tanh u}.
\end{equation}

\FloatBarrier

\section{Extremality of the Family of Truncated Prisms}\label{sec:prism}

\subsection{Facet Bounds for Strict Flag Families}

Corollary~\ref{cor:facet-nesting} supplies an indecomposable predecessor facet
in every strict family. We now use flagness and the possible polygonal
two-faces to bound the number of other facets. The marked prism
construction of Section~\ref{sec:prismatic-catalogue} attains this
bound. The local theorem also characterizes the equality step when two
disjoint copies of the predecessor occur.

\begin{theorem}[Local prism bound]\label{thm:local-prism}
Let $P$ be a Cartesian-indecomposable simple flag $n$-polytope,
$n\geq3$, whose two-faces are squares or $m$-gons, where $m\geq5$.
If $M$ is an indecomposable facet, then
\[
 f_{n-1}(P)\geq f_{n-2}(M)+m-2.
\]
Suppose equality holds.  Then $P\cong T_{m-4}(M,Q)$ for some facet
$Q$ of $M$ if and only if $P$ contains two disjoint facets
combinatorially equivalent to $M$.
\end{theorem}

\begin{proof}
Put $K=\partial(P^*)$, let $v$ represent $M$, and set $S=\operatorname{lk}_K v$.
Let $A$ be the vertices other than $v$ that are not adjacent to $v$.
Since $K$ is flag, $S$ is the induced complex on the remaining vertices,
and
\[
 f_{n-1}(P)-f_{n-2}(M)=1+|A|.
\]
Each top simplex of $S$ lies in exactly two top simplices of $K$;
their additional vertices are $v$ and a unique vertex of $A$, which
we call its label.  For two adjacent top simplices of $S$, the link
in $K$ of their common ridge is a square or an $m$-cycle.  A square
forces their labels to coincide.  If all these links were squares,
connectivity of the dual graph of $S$ would give a single label $a$;
the full-dimensional sphere $\{v,a\}*S$ would then equal $K$,
contrary to indecomposability.  Hence one such link is an $m$-cycle.
Besides $v$ and its two neighbors it has $m-3$ vertices, all in $A$
by flagness.  This proves the bound.

Figure~\ref{fig:ridge-links} compares a square link with the case $m=7$.

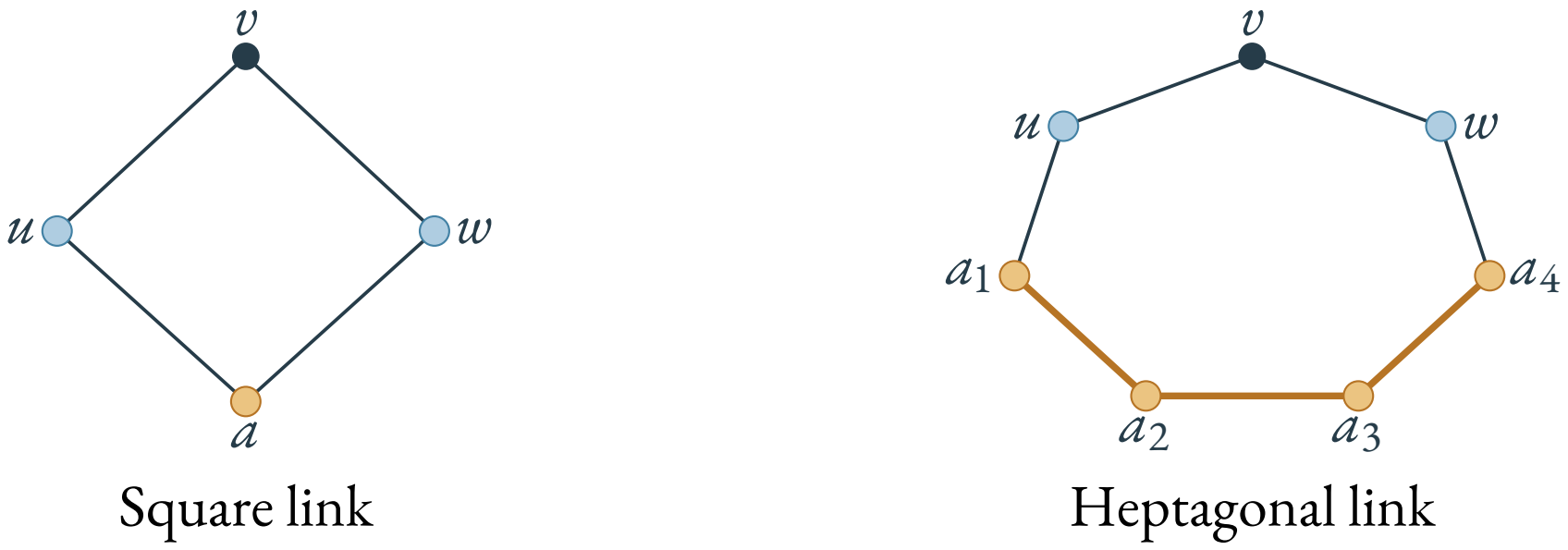
\begin{figure}[!htb]
\centering\small
\begin{tikzpicture}[font=\small,line join=round,line cap=round]
  \begin{scope}[shift={(0,0)}]
    \coordinate (v) at (0,1.25); \coordinate (u) at (-1.35,0);
    \coordinate (w) at (1.35,0); \coordinate (a) at (0,-1.22);
    \draw[hp edge] (v)--(u)--(a)--(w)--cycle;
    \fill[hpInk] (v) circle (2.8pt) node[above] {$v$};
    \foreach \p/\pos in {u/left,w/right}
      \filldraw[fill=hpBlue,draw=hpCutBlue] (\p) circle (3pt) node[\pos,text=hpInk] {$\p$};
    \filldraw[fill=hpOchre,draw=hpCutOchre] (a) circle (3pt) node[below,text=hpInk] {$a$};
    \node at (0,-2.02) {Square link};
  \end{scope}
  \begin{scope}[shift={(7.2,0)}]
    \coordinate (v) at (0,1.25); \coordinate (u) at (-1.35,.75);
    \coordinate (w) at (1.35,.75); \coordinate (a1) at (-1.70,-.32);
    \coordinate (a2) at (-.76,-1.18); \coordinate (a3) at (.76,-1.18);
    \coordinate (a4) at (1.70,-.32);
    \draw[hp edge] (u)--(v)--(w)--(a4) (a1)--(u);
    \draw[hpCutOchre,line width=1.4pt] (a1)--(a2)--(a3)--(a4);
    \fill[hpInk] (v) circle (2.8pt) node[above] {$v$};
    \foreach \p/\pos in {u/left,w/right}
      \filldraw[fill=hpBlue,draw=hpCutBlue] (\p) circle (3pt) node[\pos,text=hpInk] {$\p$};
    \foreach \p/\k/\pos in {a1/1/left,a2/2/below,a3/3/below,a4/4/right}
      \filldraw[fill=hpOchre,draw=hpCutOchre] (\p) circle (3pt) node[\pos,text=hpInk] {$a_{\k}$};
    \node at (0,-2.02) {Heptagonal link};
  \end{scope}
\end{tikzpicture}
\caption{Two possible links of a ridge of $S=\operatorname{lk}_K(v)$. In each link the blue vertices $u,w$ are neighbors of $v$. In an $m$-cycle the remaining $m-3$ vertices lie in $A$, giving $1+|A|\geq m-2$. At equality the highlighted path exhausts $A$.}
\label{fig:ridge-links}
\end{figure}

Assume equality and write $k=m-3$.  The same cycle shows that $A$
induces a path $a_1-\cdots-a_k$.  For $1\leq i<k$, set
$J_i=\operatorname{lk}_K\{a_i,a_{i+1}\}$; it is an induced
$(n-3)$-sphere contained in $S$.  If $\tau$ is a top simplex of $J_i$,
then $\operatorname{lk}_K\tau$ contains $v$, its two neighbors in
$S$, and $a_i,a_{i+1}$. It is therefore an $m$-cycle. Since $\tau$
is a ridge of $S$, only the two vertices of $\lk_S\tau$ lie in both
the cycle and $S$. The remaining $m-3$ vertices besides $v$ exhaust $A$.  Consequently $\tau$ belongs to every $J_j$, so all $J_i$
equal one sphere $J$.  For $1<i<k$, the link of $a_i$ contains the
full-dimensional sphere $\{a_{i-1},a_{i+1}\}*J$, and hence equals it.

The labels of adjacent top simplices of $S$ either coincide or are
$a_1,a_k$: a change of labels requires an $m$-cycle and therefore the
entire path $A$.  An internal label would consequently propagate
through all of $S$, again giving the impossible full-dimensional
sphere $\{v,a_i\}*S$.  Thus only the endpoint labels occur.  Let
$B_+,B_-$ consist of the top simplices with labels $a_1,a_k$ and
their faces.  They are the vertex deletions
\[
 B_+=\operatorname{lk}_K(a_1)\setminus a_2,
 \qquad
 B_-=\operatorname{lk}_K(a_k)\setminus a_{k-1}.
\]
Thus they are balls with boundary $J$, being antistars in the original
polytopal vertex links.  They cover $S$ and intersect exactly in $J$.
Indeed, any face contained in both is contained in a ridge across
which the label changes, by connectivity of the dual graph of its
link in $S$; those ridges are precisely the top simplices of $J$.
We obtain the explicit description
\[
 S=B_+\cup_J B_-,\qquad
 K=(v*S)\cup(a_1*B_+)\cup(a_k*B_-)\cup(A*J).
\]
Here $A*J$ denotes the join of the path with $J$.

If two disjoint $M$-facets exist, choose $v$ to represent one of them;
the preceding description applies to this choice.  The other corresponds to
an endpoint of $A$: the internal links are suspensions, whose dual
facets are nontrivial products.  By symmetry suppose the endpoint
is $a_k$.  Write $j=f_0(J)$ and let $p,q$ be the numbers of vertices
of $B_+,B_-$ outside $J$.  The two equivalent facets have respectively
$j+p+q$ and $j+q+1$ facets, so $p=1$.  Let $w$ be the sole vertex of
$B_+\setminus J$.  Since $J$ is induced in $S$, every top simplex of
$B_+$ contains $w$; hence $B_+=w*J$ and $J=\operatorname{lk}_S w$.
The displayed description of $K$ is now precisely the subdivision
of the edge $wa_k$ in the suspension $\{v,a_k\}*S$ by $k-1=m-4$
successive edge stellar subdivisions.  This is the required chain
of cuts from $M\times I$.  This identification starts with the
polytopal suspension and requires no inverse move to preserve
polytopality.  Conversely, such a chain adds $m-4$ facets to the
prism and preserves its two disjoint $M$-bases, proving both the
equality and the converse assertion.
\end{proof}

\begin{corollary}[Extremal prism tower]\label{cor:extremal-prism-tower}
Let $(X_n)$ be a strict family of simple flag polytopes with
$X_2=G_m$. Then $m\geq5$ and
\[
 f_{n-1}(X_n)\geq 2n+(m-4)(n-1)\geq3n-1
 \qquad(n\geq1).
\]
The families of Proposition~\ref{prop:prismatic-families} attain the
first bound for each $m$.
Suppose, in addition, that each $X_n$, $n\geq2$, has two disjoint
facets equivalent to $X_{n-1}$. Then equality in every dimension
holds if and only if, for each $n\geq2$, there is a facet
$Q_{n-1}$ of $X_{n-1}$ such that
\[
 X_n\cong T_{m-4}(X_{n-1},Q_{n-1}).
\]
\end{corollary}

\begin{proof}
Strictness makes every two-face a square or $G_m$; flagness and
indecomposability exclude $m=3,4$.  By Corollary~\ref{cor:facet-nesting}, the predecessor occurs as a facet.
Apply the local bound with $M=X_{n-1}$ and sum the resulting inequalities, starting from
$f_1(X_2)=m$.  If equality holds in every dimension, it holds at
each step, and the assumed disjoint predecessor facets give the
chain construction by Theorem~\ref{thm:local-prism}.  In dimension
two this is the familiar construction of an $m$-gon by $m-4$
successive corner cuts of a square.  Conversely, each chain adds
$m-2$ facets to the preceding generator's facet count.
\end{proof}

\subsection{Extremal 2-Truncated Cubes}
\label{sec:extremal-cubes}

A $2$-truncated cube is obtained from $I^n$ by successive truncations
of codimension-two faces~\cite[Definition~3.5]{BuchstaberVolodinCubes}.
Write $c(P)$ for the number of its positive-dimensional
Cartesian-indecomposable factors. A truncation adds one facet and
retains all old facets, as in the dual edge subdivision of
Section~\ref{sec:prismatic-catalogue}. Since $s(I^n)=2n$ by
\eqref{eq:poly-derivation}, every cubical realization of $P$ uses
$s(P)-2n=\gamma_1(P)$ truncations by \eqref{eq:gamma-first-coefficients}.

\begin{theorem}[Minimal truncation sequences]\label{thm:cube-factor-bound}
Every $n$-dimensional $2$-truncated cube $P$, $n\geq1$, satisfies
\[
 \gamma_1(P)\geq n-c(P),\qquad s(P)\geq3n-c(P).
\]
Equality holds precisely when every truncation in a cubical
realization cuts the intersection of facets from different
Cartesian factors at that step, merging those factors.
In the equality case this holds in every cubical realization.
For each $1\leq c\leq n$, the bound is attained with $c(P)=c$.
\end{theorem}

\begin{proof}
Every intermediate polytope is flag
\cite[Lemma~3.8]{BuchstaberVolodinCubes}. Write $K$ for the nerve of
such a polytope and $H$ for its graph of missing edges. By the
decomposition in the proof of Proposition~\ref{thm:criterion},
the components of $H$ give the indecomposable join factors of the
flag complex $K$. Each join factor is the link of the union of
maximal simplices chosen in the remaining factors, hence is itself
the nerve of a face of the polytope. By \eqref{eq:nerve-map},
these join factors give precisely the Cartesian factors.
Since $N(I)=\mathbb S^0$, the missing-edge
graph of $N(I^n)$ is a disjoint union of $n$ edges.

A truncation stellarly subdivides an edge $ab$ of $K$
(Section~\ref{sec:prismatic-catalogue}). Write $H'$ for the
new missing-edge graph, $w$ for the added vertex, $E(H)$ for
the edge set of $H$, and $N_H(v)$ for the neighbors of $v$ in $H$.
The adjacency rule in the
proof of Proposition~\ref{prop:prismatic-families} gives
\begin{equation}\label{eq:missing-edge-subdivision}
 E(H')=E(H)\cup\{\{a,b\}\}
 \cup\{\{w,v\}:v\in N_H(a)\cup N_H(b)\}.
\end{equation}
Every vertex of $K$ has a nonneighbor, since otherwise
flagness would make the sphere a cone. Thus $w$ belongs to the
component containing $a,b$ in the new graph. No old edge of $H$
is removed. The number of factors therefore drops by one if $a,b$
belong to distinct components and stays the same otherwise.
Bayer, Danner, Holleben, Kramer and Yang describe the same operation
for components in their graph family, using independence complexes
\cite[Lemma~28 and Section~6]{BayerDelannoy}.
Starting at $n$ components gives the bound and the equality
criterion. With $m=n-c+1$, the freehedron $F_m$ is an
indecomposable $2$-truncated cube with $3m-1$ facets by the
construction of Section~\ref{sec:prismatic-catalogue} at $r=1$
and Proposition~\ref{prop:prismatic-families}. Thus
$F_m\times I^{c-1}$ realizes equality with $c$ factors by
\eqref{eq:poly-derivation} and \eqref{eq:nerve-map}, performing the
freehedral cuts times the remaining interval factors.
\end{proof}

The numerical facet bound also follows for every simple flag polytope
from Pereyra's theorem. Indeed, let $P$ be an indecomposable factor
of dimension $d\geq2$. The missing-edge graph $H$ of its nerve is
connected by the join decomposition above, and its independent sets
are the simplices of the nerve. All maximal independent sets have $d$
vertices, even after deleting any one vertex $v$, since each facet containing
$v$ has a second facet across its ridge opposite $v$. Since $H$ has
no isolated vertices, this is the characterization of the class $W_2$
in \cite[Theorem~2.2(ii)--(iii) of the preprint]{LevitMandrescu}. Take a ridge $A$ of the nerve. Exactly two
vertices outside $A$ complete it to a facet. All other vertices
outside $A$ form its open neighborhood $N_H(A)$, so
\[
 s(P)=(d-1)+2+|N_H(A)|\geq (d-1)+2+2(d-1)=3d-1
\]
by \cite[Theorem~4.1]{Pereyra}, applied to the nonmaximum independent
set $A$. The interval attains the bound for $d=1$. Summing over the
Cartesian factors gives $s(P)\geq3n-c(P)$ in dimension $n$.

Write $\preceq$ for coefficientwise comparison. Applying
Proposition~\ref{prop:catalogue-gamma} at $r=1$ gives the
$\gamma$-polynomial of the ordinary pellytope $L_n$ for $n\geq1$,
\begin{equation}\label{eq:pellytope-path-polynomial}
 p_n(t)=\sum_{k=0}^{\lfloor n/2\rfloor}\binom{n-k}{k}t^k
       =\gamma_{L_n}(t).
\end{equation}
Here $p_0=p_1=1$ since $L_0=1$ and $L_1=I$
(Section~\ref{sec:prismatic-catalogue} and \eqref{eq:hgamma}).
The polynomial counts matchings of the path on $n$ vertices,
with $t$ marking a chosen edge.
Indeed, the left endpoints $i_1<\cdots<i_k$ of the edges of a
matching differ by at least two, so the integers $i_j-j+1$ form
a $k$-element subset of $\{1,\ldots,n-k\}$. Dividing a path into
blocks of $a,b\geq1$ vertices and distinguishing whether the edge
between them belongs to a matching gives
\begin{equation}\label{eq:path-matching-product}
 p_{a+b}=p_a p_b+t p_{a-1}p_{b-1}.
\end{equation}
In particular $p_a p_b\preceq p_{a+b}$, also when either block
is empty. Taking $b=1$ gives $p_n=p_{n-1}+t p_{n-2}$ for $n\geq2$.
The relabeling following \eqref{eq:L-complement} identifies the nerve of
$L_n$ with the independence complex of \cite[Definition~9]{BayerDelannoy}.
The Delannoy recurrence for its $h$-polynomial
\cite[Theorem~32]{BayerDelannoy} gives the same recurrence for $p_n$
by \eqref{eq:hgamma}.
With $p_0=p_1=1$, summing the recurrence gives the ordinary generating
function $\sum_{n\geq0}\gamma_{L_n}(t)x^n=(1-x-tx^2)^{-1}$.

\begin{theorem}[Sharp $\gamma$-bounds for minimally truncated
indecomposable cubes]\label{thm:minimal-gamma}
Let $P$ be a Cartesian-indecomposable $n$-dimensional
$2$-truncated cube with $s(P)=3n-1$. Then
\[
 \gamma_{F_n}(t)=1+(n-1)t
 \ \preceq\ \gamma_P(t)\ \preceq\
 p_n(t)=\gamma_{L_n}(t).
\]
Both bounds are attained in every positive dimension.
The equality types are determined in
Proposition~\ref{prop:cube-gamma-equality}.
\end{theorem}

\begin{proof}
The lower bound follows from \eqref{eq:gamma-first-coefficients} and the
nonnegativity of the $\gamma$-coefficients of $2$-truncated cubes
\cite[Proposition~3.10]{BuchstaberVolodinCubes}.
For the upper bound, use the equality condition in
Theorem~\ref{thm:cube-factor-bound}. At each step the truncated
face has the form $U\times V$ in the two factors being merged,
with $U$ a facet of $A$ and $V$ a facet of $B$. The other factors
are unaffected because the stellar subdivision formula in
Section~\ref{sec:prismatic-catalogue} commutes with joining the
remaining factors. Thus
the indecomposable factors are built recursively from intervals
by truncating $U\times V$ in $A\times B$. Each such factor is
itself a $2$-truncated cube with one fewer cut than its dimension,
since each merge combines two factors into one.

Every nonempty face of a $2$-truncated cube is itself a $2$-truncated
cube and has nonnegative $\gamma$-coefficients
\cite[Propositions~3.9--3.10]{BuchstaberVolodinCubes}. Hence multiplication
preserves the coefficientwise inequalities below. We prove by
induction on the merges that every nonempty face $R$ of each factor,
including the factor itself, satisfies $\gamma_R\preceq p_{\dim R}$.
This is immediate for an interval and its vertices by
Section~\ref{sec:numerical-invariants} and \eqref{eq:pellytope-path-polynomial}.
In a merge of $A$ and $B$, the new facet is $U\times V\times I$
\cite[Remark~1 of the extended version]{VolodinGamma}. Its faces
satisfy the bound by multiplicativity of $\gamma$ and
$p_a p_b\preceq p_{a+b}$ from \eqref{eq:path-matching-product}.
Every face not contained in the new facet is the surviving part of a
face $X\times Y$ of $A\times B$ not contained in $U\times V$.
If $X\times Y$ misses $U\times V$ or meets it in one of its own
facets, its combinatorial type is preserved
\cite[Remark~1 of the extended version]{VolodinGamma} and the
same product bound applies. Otherwise it is truncated along
$(X\cap U)\times(Y\cap V)$, where both intersections are facets
of the respective faces. For $a=\dim X$ and $b=\dim Y$, the cut
formula~\eqref{eq:gamma-cut} and the induction hypothesis give
\[
 \gamma_R
 =\gamma_X\gamma_Y+t\gamma_{X\cap U}\gamma_{Y\cap V}
 \ \preceq\ p_a p_b+t p_{a-1}p_{b-1}=p_{a+b}.
\]
This proves the claimed upper bound, including for the final
factor $P$. The endpoint formulas and attainments follow from
Propositions~\ref{prop:prismatic-families} and~\ref{prop:catalogue-gamma}
at $r=1$.
\end{proof}

The freehedral endpoint also follows from M\"uhle's face numbers
\cite[Corollary~6.16]{Muhle} by the change of basis in
Section~\ref{sec:numerical-invariants}.
The first dimension in which the endpoint polynomials differ is four.
Nevo and Petersen compute $1+3t+t^2$ for an edge subdivision across
the two pentagons in their join \cite[Section~5, after Proposition~5.6]{NevoPetersen}.
This is the dual boundary of $L_4$ by Proposition~\ref{prop:cube-gamma-equality}.
The product $G_5\times G_6$ has the same dimension and eleven facets,
but its polynomial $(1+t)(1+2t)$ exceeds $p_4$. Thus the hypothesis
of indecomposability is needed for the upper bound.

The matching interpretation also compares $L_n$ with the
associahedron. One has
$\gamma_k(\As_n)=C_k\binom{n}{2k}$, where
$C_k=\frac{1}{k+1}\binom{2k}{k}$ is the Catalan number
\cite[Proposition~11.14]{PostnikovReinerWilliams}.
Choose the $2k$ endpoints among $n$ linearly ordered vertices
and match them by $k$ noncrossing arcs in a half-plane. Splitting
at the partner of the first endpoint gives the Catalan recurrence
for the matchings of the chosen vertices. This counts
$C_k\binom{n}{2k}$ partial matchings, the associahedral interpretation
of Nevo and Petersen~\cite[Definition~4.9 and Corollary~4.11]{NevoPetersen}.
The matchings of the path form the subcollection whose edges join
consecutive vertices in the original order. Hence, using
Theorem~\ref{thm:minimal-gamma} for $\gamma_{F_n}\preceq\gamma_{L_n}$,
\[
 \gamma_{I^n}\preceq\gamma_{F_n}\preceq\gamma_{L_n}
 \preceq\gamma_{\As_n}\preceq\gamma_{\Pe_n},
\]
where the last comparison is the graph-associahedron bound of
Buchstaber and Volodin~\cite[Theorem~9.2]{BuchstaberVolodin}.

\begin{corollary}[Bounds at a fixed number of truncations]
Let $P$ be an $n$-dimensional $2$-truncated cube, $n\geq2$,
and set $m=\gamma_1(P)$, $q=\lfloor n/2\rfloor$. For $m=aq+b$,
$0\leq b<q$, one has the sharp bounds
\[
 1+mt\ \preceq\ \gamma_P(t)\ \preceq\
 (1+at)^{q-b}\bigl(1+(a+1)t\bigr)^b.
\]
\end{corollary}

\begin{proof}
Volodin realizes $\gamma_P$ as the face enumerator of a flag complex
on $m$ vertices~\cite[Theorem~2 and Corollary~3]{VolodinGamma}.
Adamaszek and Hladk\'y give the resulting comparison with a balanced
join of cycles, or its suspension, in
\cite[Section~5, equation~(5.1) and the discussion after Conjecture~18]{AdamaszekHladky}.
The graph of the realizing complex has clique number at most $q$ by \eqref{eq:hgamma}. By Zykov's
theorem~\cite[Theorem~15]{Zykov}, the balanced complete $q$-partite
graph on $m$ vertices maximizes every clique count. We allow empty
parts when $m<q$, in which case this graph is complete.
Its clique enumerator is the displayed upper polynomial.
For the lower bound take $G_{m+4}\times I^{n-2}$. For the upper
bound take $q-b$ copies of $G_{a+4}$ and $b$ copies of $G_{a+5}$,
with an additional interval if $n$ is odd. The polynomials follow
from the product and polygon formulas in
Section~\ref{sec:numerical-invariants}. These products are
$2$-truncated cubes, since in each polygon factor the successive
corner cuts of a square extend to codimension-two cuts of the product.
\end{proof}

For fixed $n\geq2$ and $1\leq k\leq\lfloor n/2\rfloor$,
Proposition~\ref{prop:catalogue-gamma} gives
$\gamma_k(L_n^{(r)})=r^k\binom{n-k}{k}$. Thus each of these
coefficients grows without bound as $r$ increases.

\FloatBarrier

\section{Minimal Flag Families}\label{sec:minimal}

The prism constructions of Section~\ref{sec:prismatic-catalogue}
cut the faces $I^{n-2}$ and $L_{n-2}$, respectively. In particular,
both families are strict and have $3n-1$ facets. Their facet formulas
are \eqref{eq:free-derivative} and \eqref{eq:generalized-L-diff} at $r=1$.
We use the following known form of the two-antipode lemma
\cite[Lemma~3.4]{LabbeNevo}.  Suppose that a flag simple $n$-polytope
$P$ has a facet $M$ and exactly two facets $A,B$ disjoint from $M$.
In the dual sphere $K=\partial(P^*)$, the vertices $a,b$ corresponding to $A,B$ form
a contractible edge.  Its contraction is the suspension of
$S=\partial(M^*)$, and the link
\begin{equation}\label{eq:two-antipode-equator}
 J=\lk_K(ab)=N(A\cap B)
\end{equation}
is an induced equator of $S$.

\begin{figure}[!htb]
\centering
\begin{tikzpicture}[x=1cm,y=1cm,line join=round,line cap=round,
  eq spoke/.style={draw=hpInk!72,line width=.65pt},
  eq upper/.style={draw=hpCutBlue,line width=1.1pt},
  eq lower/.style={draw=hpGreen!55!hpInk,line width=1.1pt},
  eq name/.style={font=\small,inner sep=1.7pt,text=hpInk}]
  \foreach \stage/\offset in {0/0,1/8.5}{
    \begin{scope}[xshift=\offset cm]
      \coordinate (p) at (-2.18,.20);
      \coordinate (w) at (0,1.55);
      \coordinate (q) at (2.18,.20);
      \coordinate (t) at (1.32,-1.42);
      \coordinate (s) at (-1.32,-1.42);
      \ifnum\stage=0
        \coordinate (c) at (0,.20);
        \fill[hpBlue!45] (p)--(w)--(q)--(c)--cycle;
        \fill[hpGreen!40] (p)--(c)--(q)--(t)--(s)--cycle;
        \foreach \u in {p,w,q,t,s} \draw[eq spoke] (c)--(\u);
        \fill[hpInk] (c) circle[radius=2pt];
        \node[eq name,above right] at (c) {$c$};
      \else
        \coordinate (a) at (0,.70); \coordinate (b) at (0,-.46);
        \fill[hpBlue!45] (p)--(w)--(q)--(a)--cycle;
        \fill[hpGreen!40] (p)--(b)--(q)--(t)--(s)--cycle;
        \fill[hpOchre!58] (p)--(a)--(q)--(b)--cycle;
        \foreach \u in {p,w,q} \draw[eq spoke] (a)--(\u);
        \foreach \u in {p,s,t,q} \draw[eq spoke] (b)--(\u);
        \draw[hpCutOchre,line width=1.5pt] (a)--(b);
        \foreach \u in {a,b} \fill[hpInk] (\u) circle[radius=2pt];
        \node[eq name,above right] at (a) {$a$};
        \node[eq name,below] at (b) {$b$};
      \fi
      \draw[eq upper] (p)--(w)--(q);
      \draw[eq lower] (p)--(s)--(t)--(q);
      \foreach \u in {w,s,t} \fill[hpInk] (\u) circle[radius=1.75pt];
      \foreach \u in {p,q}
        \filldraw[fill=hpOchre,draw=hpCutOchre,line width=.7pt] (\u) circle[radius=2.5pt];
      \foreach \u/\pos in {p/left,w/above,q/right,s/below left,t/below right}
        \node[eq name,\pos] at (\u) {$\u$};
    \end{scope}
  }
  \draw[hp arrow] (3.15,.14)--(5.35,.14)
    node[midway,above=3pt,font=\small] {split $c$};
\end{tikzpicture}
\caption{An equatorial split over the pentagon $S$ with equator
$J=\{p,q\}$. The two arcs from $p$ to $q$ are coned to $c$ on the left,
then to $a$ and $b$, respectively, on the right. The two ochre
triangles have the new edge $ab$ in common, so $\operatorname{lk}(ab)=J$.
Closing each disk with the same cone $v*S$ gives the suspension of $S$
on the left and the dual boundary of $F_3=L_3$ on the right.}
\label{fig:pentagonal-equatorial-split}
\end{figure}
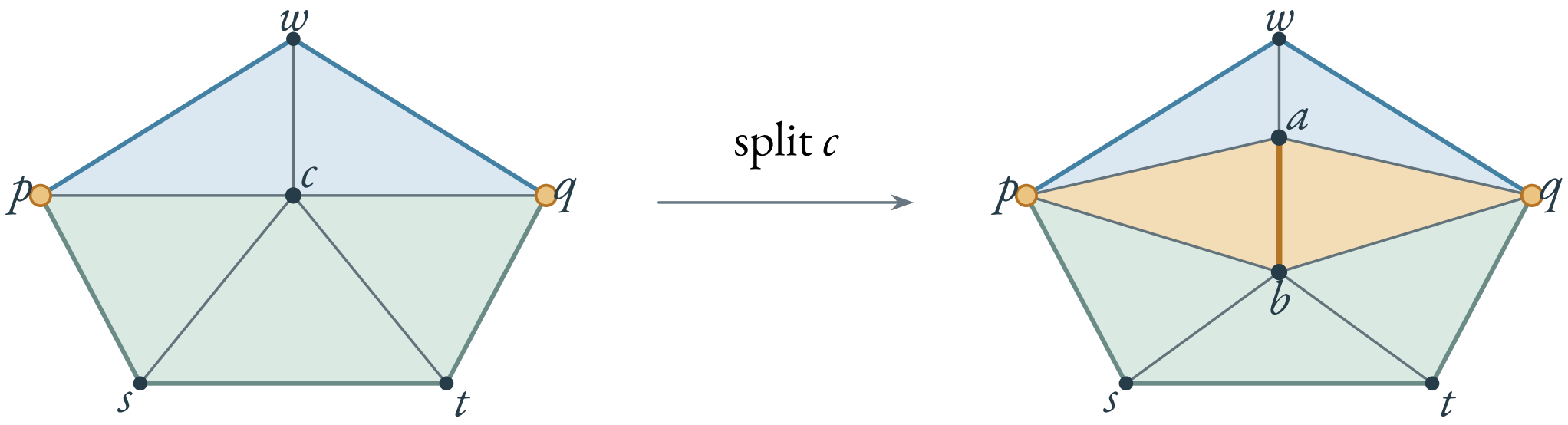

Figure~\ref{fig:pentagonal-equatorial-split} shows how splitting one pole changes the suspension of the dual pentagon.

\FloatBarrier

Write $U,W$ for the vertex sets in the interiors of the two sides
of $J$ in $S$. Both are nonempty since $J$ is induced, and no edge
of $S$ joins $U$ to $W$. If $U=\{w\}$, every facet on that side must
contain $w$. Each facet of $J$ lies in such a facet, so the side is
$w*J$ and $J=\lk_S(w)$. The same holds for $W$.
The data $S,J$ determine the extension. Add vertices $v,a,b$, join
$v$ to all of $S$, join $a$ to $J\cup U$, join $b$ to $J\cup W$,
and join $a$ to $b$.
We call this the \emph{equatorial split}.  If
$J=\lk_S(w)$, it is precisely the dual of $T_1(M,Q)$,
where $Q$ is the facet of $M$ corresponding to $w$.

\begin{theorem}[Minimal-facet classification]
\label{thm:minimal-classification}
A strict flag family satisfying $f_{n-1}(X_n)=3n-1$ in every
positive dimension is, up to combinatorial equivalence,
either $(F_n)$ or $(L_n)$.
\end{theorem}

We give an explicit equator calculation for the proof.
For a flag sphere, let $H$ denote the complement of its edge graph;
thus the sphere consists of the independent sets of $H$.
An induced equator is cubical precisely when the subgraph of $H$
on its vertices is a disjoint union of edges.
The complement graphs of $\partial(F_d^*)$ and $\partial(L_d^*)$
have the following vertices and edges; unlisted edges are absent:
\begin{align}
 H^F_d:\quad& L_i,R_i\ (1\leq i<d),\quad s_j\ (1\leq j\leq d+1),
 \nonumber\\[-2pt]
 &L_iR_j\ (j\leq i+1),\quad
 L_i s_{i+2},\quad R_i s_i,\quad s_1s_2,\quad s_ds_{d+1};
 \label{eq:F-complement}\\[2pt]
 H^L_d:\quad& a_i,b_i\ (1\leq i\leq d),\quad c_i\ (1\leq i<d),
 \nonumber\\[-2pt]
 &a_i b_i,\quad b_i a_{i+1},\quad
 c_i a_i,\quad c_i b_{i+1},\quad c_i c_{i+1}.
 \label{eq:L-complement}
\end{align}
Indices in \eqref{eq:L-complement} are restricted to their ranges.
The pellytope complement graph $H^L_d$ is the incompatible-pair graph of
\cite[Lemma~3.4]{BossingerTelekTillmann}, with $a_i,b_i,c_i$
corresponding to $-e_i,e_i,e_i-e_{i+1}$, respectively.
To obtain the graph of \cite[Definition~9]{BayerDelannoy}, keep
the labels $a_1,b_1$. Their $(a_i,b_i,c_i)$ correspond
to our $(c_{i-1},b_i,a_i)$ for $2\leq i\leq d$.
In dimension two both descriptions give a five-cycle. They also
follow recursively from the constructions by \eqref{eq:missing-edge-subdivision}.
For $L$, subdividing the edge from the mark $b_d$ to a new suspension
vertex $a_{d+1}$ adds the opposite vertex $b_{d+1}$ and subdivision
vertex $c_d$, exactly as in \eqref{eq:L-complement}.
For $F$, subdivide the edge from $L_{d-1}$ to a new apex $a$, with
opposite apex $b$ and subdivision vertex $c$; the relabeling
\[
 (L_{d-1},c,s_{d+1},b,a)
 \longmapsto (L_d,L_{d-1},R_d,s_{d+1},s_{d+2})
\]
gives \eqref{eq:F-complement} in dimension $d+1$.
Both graphs are connected, proving indecomposability.
Their vertex links give \eqref{eq:free-derivative} and \eqref{eq:generalized-L-diff} at $r=1$:
the $s_j$-facets are $F_{d-1}$, the $L_i$-facets are
$I^iF_{d-i-1}$, and the $R_i$-facets are obtained by reflection;
the $a_i,b_i$-facets are $L_{i-1}L_{d-i}$ and the $c_i$-facets are
$I L_{i-1}L_{d-i-1}$ \cite[Lemma~3.5]{BossingerTelekTillmann}.

\begin{lemma}[Freehedral extensions]
\label{lem:F-extensions}
For $d\geq3$, every equatorial split over $F_d$ is either $F_{d+1}$
or has an $L_4$ face.  The latter alternative can occur only when
the equator is a vertex link corresponding to a noncubical facet.
\end{lemma}

\begin{proof}
First suppose the equator $J$ is not a vertex link.
Each of its two complementary vertex sets has at least two vertices,
and all cross pairs are edges of $H^F_d$.
No $s_j$ belongs to a four-cycle of $H^F_d$: its two neighbors have
no other common neighbor.  Hence all $s_j$ lie in $J$.
The independent set consisting of $s_3,\ldots,s_{d-1}$ and one
vertex from each of $\{s_1,s_2\}$ and $\{s_d,s_{d+1}\}$ has
$d-1$ vertices. Since $J$ is flag of dimension $d-2$, this set is a
facet of $J$. On deleting an endpoint choice, both choices complete
the resulting ridge, leaving no third completion. Varying the choices
therefore excludes $R_1,R_2,L_{d-2},L_{d-1}$ from $J$.
On deleting an internal $s_j$, its ridge has exactly one other
completion, either $L_{j-2}$ or $R_j$. This accounts for every
possible vertex of $J$, giving $2d-2$ in all.

To see that $J$ is the cross-polytope boundary, recall that a flag
$(q-1)$-sphere has at least $2q$ vertices: the $q$ ridges of a facet
have distinct opposite vertices, since flagness precludes a vertex
adjacent to the whole facet. For $q=1$ the bound holds directly.
Apply the bound to the vertex links in $J$. Every vertex of $J$ has at
least $2(d-2)$ neighbors and therefore at most one nonneighbor other
than itself. It has at least one, since a universal vertex would make
the flag sphere a cone. Thus the missing edges form a perfect matching.

We next enumerate all cubical equators, that is, induced matchings
of size $d-1$.  Such a matching contains at most one edge $L_iR_j$.
If it contains one, its size is at most
\[
 1+\max(0,j-2)+\max(0,d-i-2)\leq d-2.
\]
Indeed, its other left spokes have indices at most $j-3$, its
right spokes have indices at least $i+3$, and the two end edges
are available only when $j\geq3$ and $i\leq d-3$, respectively.
Consequently there is no core edge.
Put $E_-=s_1s_2$ and $E_+=s_ds_{d+1}$.
A left spoke $L_i s_{i+2}$ and a right spoke $R_j s_j$ coexist
only if $j\geq i+3$; the last two left spokes, and the first two
right spokes, cannot coexist.  The complete list is therefore
\begin{align*}
 &\{E_-,E_+\}\cup\{L_i s_{i+2}:1\leq i\leq p\}
       \cup\{R_j s_j:p+3\leq j<d\},\quad 0\leq p\leq d-3;\\
 &\{E_+\}\cup\{R_j s_j:1\leq j<d,\ j\ne q\},\quad q=1,2;\\
 &\{E_-\}\cup\{L_i s_{i+2}:1\leq i<d,\ i\ne q\},
       \quad q=d-2,d-1.
\end{align*}
Every listed split is $F_{d+1}$.
For the first row, use the vertex $s_{p+3}$ of $H^F_{d+1}$:
deleting it and its neighbors $L_{p+1},R_{p+3}$ gives $H^F_d$
by order-preserving reindexing in each label family, with precisely
the displayed equator.
For the second row with $q=1$, use $s_1$ and delete
$s_1,s_2,R_1$; relabel
\[
 L_1\mapsto s_1,\quad
 s_j\mapsto s_{j-1}\ (j\geq3),\quad
 L_i\mapsto L_{i-1},\ R_i\mapsto R_{i-1}\ (i\geq2).
\]
The remaining cases follow from the automorphisms
$(s_1\ s_2)(R_1\ R_2)$,
$(s_d\ s_{d+1})(L_{d-2}\ L_{d-1})$, and the reflection
$s_j\leftrightarrow s_{d+2-j}$, $L_i\leftrightarrow R_{d-i}$.

It remains to split at the link of a noncubical facet.
Its label is $s_j$, or $L_i$ with $i\leq d-3$, or $R_i$ with
$i\geq3$.
Passing to the $s_1$-facet gives $F_{d-1}$ by the preceding
relabeling.  It preserves noncubical marks $L_i$ and $s_j$ with
$j\geq3$; reflection handles the other labels.
Iterating gives a three-face $F_3$ on which the marked facet is
a pentagon. The cut on this three-face gives $L_4$, since the four
pentagonal facets of $F_3=L_3$ are equivalent under the endpoint
symmetries in the proof of Lemma~\ref{lem:L-extensions}. This is a
four-face of the original extension.
\end{proof}

\begin{lemma}[Pellytope extensions]
\label{lem:L-extensions}
For $d\geq3$, every equatorial split over $L_d$ is either $L_{d+1}$
or has an $F_4$ face.
\end{lemma}

\begin{proof}
From \eqref{eq:L-complement}, the neighbor sets are
\[
 N_{H^L_d}(a_i)=\{b_{i-1},b_i,c_i\},\quad
 N_{H^L_d}(b_i)=\{a_i,a_{i+1},c_{i-1}\},\quad
 N_{H^L_d}(c_i)=\{a_i,b_{i+1},c_{i-1},c_{i+1}\},
\]
with out-of-range terms omitted.
The only pairs having two common neighbors are
$\{a_i,c_{i-1}\}$ and $\{b_i,c_i\}$, for $2\leq i<d$.
Thus the only four-cycles are
$Q_i=\{a_i,b_i,c_{i-1},c_i\}$, and there is no $K_{2,3}$.
If an equator is not a vertex link, its two complementary vertex
sets must therefore have size two, and their union is some $Q_i$.
Deleting $Q_i$ leaves $H^L_{i-1}\sqcup H^L_{d-i}$.

The four endpoint labels $a_1,b_1,a_d,b_d$ form one orbit under
$(a_1\ b_1)(a_2\ c_1)$ and the reflection
$a_i\leftrightarrow b_{d+1-i}$, $c_i\leftrightarrow c_{d-i}$.
Splitting at their links gives $L_{d+1}$.
For every other split we exhibit an $F_4$ face.
For a block of three successive coordinates $r,r+1,r+2$, take
the face
\[
 \sigma_r=\{a_1,\ldots,a_{r-1}\}
             \cup\{b_{r+3},\ldots,b_d\}.
\]
Its link has complement $H^L_3$ on the three coordinate pairs
and $c_r,c_{r+1}$.
For a mark $a_i$ or $b_i$, $2\leq i<d$, choose $r=i-1$;
for $c_i$, choose $r=i$ if $i\leq d-2$, and $r=d-2$ otherwise.
The mark becomes $a_2,b_2,c_1$, or $c_2$, respectively, each a
square facet of $L_3$.  Moreover $\sigma_r$ lies in its link.
Taking the link of $\sigma_r$ in the split therefore gives
$T_1(L_3,\square)=F_4$.

For a nonvertex equator with complement $Q_i$, choose $r=i-1$.
Every vertex of $\sigma_r$ belongs to the equator and is adjacent
in the sphere to all four vertices of $Q_i$.
Its link consequently retains the same split over $L_3$;
the restricted equator has complement two disjoint edges and
is cubical.  Lemma~\ref{lem:F-extensions}, with $F_3=L_3$,
identifies the resulting four-face as $F_4$.
\end{proof}

\begin{proposition}[The equality types in the $\gamma$-bounds]
\label{prop:cube-gamma-equality}
Under the hypotheses of Theorem~\ref{thm:minimal-gamma}, equality of
the entire $\gamma$-polynomial on the left characterizes $F_n$,
and equality on the right characterizes $L_n$.
\end{proposition}

\begin{proof}
By Theorem~\ref{thm:cube-factor-bound} and the merge description
in the proof of Theorem~\ref{thm:minimal-gamma}, the only possibilities
in dimensions one, two and three are an interval, a pentagon and
a pentagonal prism cut along an edge of a base. The pentagon symmetries
make all its edges equivalent for this cut. For $n\geq4$, write the
last cut of $A\times B$ as a merge of dimensions $a,b$ along $U\times V$.
If $a,b\geq2$, the product term of \eqref{eq:gamma-cut} contributes
at least $(a-1)(b-1)>0$ to $\gamma_2(P)$ by \eqref{eq:gamma-first-coefficients}
and the nonnegativity used in Theorem~\ref{thm:minimal-gamma}.
Thus at lower equality one factor is an interval. By \eqref{eq:gamma-cut}
the other factor attains its lower bound and its marked facet has
$\gamma$-polynomial $1$. By induction the other factor is $F_{n-1}$.
Its marked facet is a $2$-truncated cube
\cite[Proposition~3.9]{BuchstaberVolodinCubes}, and it has zero
truncations by \eqref{eq:gamma-first-coefficients}. The cut at this
cubical facet gives $F_n$ by Lemma~\ref{lem:F-extensions}.

At upper equality, the two factors and their marked facets attain
their respective path polynomials. Indeed, the two terms from
\eqref{eq:gamma-cut} in
$\gamma_P=\gamma_A\gamma_B+t\gamma_U\gamma_V$ are bounded
coefficientwise by the two terms of \eqref{eq:path-matching-product}
in the proof of Theorem~\ref{thm:minimal-gamma}, and each polynomial
in those products has constant term one by \eqref{eq:gamma-first-coefficients}.
By induction the factors are $L_a,L_b$. The facet types following
\eqref{eq:L-complement} show that for $d\geq3$ only the four
endpoint marks of $L_d$ have facet polynomial $p_{d-1}$.
For the other marks the facet type is a product of at least two
positive-dimensional factors of total dimension $d-1$. By
\eqref{eq:pellytope-path-polynomial} and multiplicativity of
$\gamma$ (Section~\ref{sec:numerical-invariants}), the linear
coefficient is at most $d-3$, whereas that of $p_{d-1}$ is $d-2$.
The endpoint marks form
one orbit by the symmetries in Lemma~\ref{lem:L-extensions}.
All marks in dimensions one and two are equivalent as well.
Place the factors in consecutive blocks of indices and choose
$b_a$ and $a_{a+1}$ as the marks. By \eqref{eq:missing-edge-subdivision},
the merge adds
$b_a a_{a+1}$ and the vertex $c_a$, with old missing neighbors
$a_a,c_{a-1},b_{a+1},c_{a+1}$ when these labels exist. This is
exactly~\eqref{eq:L-complement} for $L_{a+b}$. For $a,b\geq2$ this
operation on the endpoint-marked graphs also appears in
\cite[proof of Theorem~C, Figure~7]{BayerDelannoy}.
\end{proof}

\begin{proof}[Proof of Theorem~\ref{thm:minimal-classification}]
Corollary~\ref{cor:facet-nesting} and
\eqref{eq:two-antipode-equator} express every step as an equatorial
split.  We have $X_2=G_5$.
Every equator of its dual pentagon is the link of a vertex;
hence $X_3=F_3=L_3=:U$.
Lemma~\ref{lem:F-extensions} in dimension three gives
$X_4=F_4$ or $L_4$.
These are distinct indecomposable polytopes: $U$ has twelve
vertices, and cutting its prism at a square or pentagon gives
$28$ or $29$ vertices, respectively (Figure~\ref{fig:free-pell-fork}).

\begin{figure}[!htb]
\centering\small
\begin{tikzpicture}[x=1cm,y=1cm,line cap=round,line join=round]
  \coordinate (f0) at (1.3418,-0.5449);
  \coordinate (f1) at (1.3418,0.5003);
  \coordinate (f2) at (-0.3558,0.5574);
  \coordinate (f3) at (-0.3558,1.6026);
  \coordinate (f4) at (0.7906,0.6477);
  \coordinate (f5) at (-0.9071,1.7500);
  \coordinate (f6) at (-1.3418,-0.2079);
  \coordinate (f7) at (-1.3418,1.4126);
  \coordinate (f8) at (-0.2109,-1.7500);
  \coordinate (f9) at (-0.2109,-0.1296);
  \coordinate (f10) at (-1.2889,-1.0501);
  \coordinate (f11) at (-1.2889,0.5704);
  \fill[hpNeutral!75!white,fill opacity=.10] (f11) -- (f10) -- (f6) -- (f7) -- cycle; 
  \fill[hpNeutral!75!white,fill opacity=.10] (f4) -- (f1) -- (f0) -- (f8) -- (f9) -- cycle; 
  \fill[hpNeutral!75!white,fill opacity=.10] (f5) -- (f3) -- (f1) -- (f4) -- cycle; 
  \fill[hpNeutral!75!white,fill opacity=.10] (f7) -- (f5) -- (f4) -- (f9) -- (f11) -- cycle; 
  \fill[hpNeutral!75!white,fill opacity=.10] (f9) -- (f8) -- (f10) -- (f11) -- cycle; 
  \fill[hpCutBlue!77!white,fill opacity=.60] (f3) -- (f2) -- (f0) -- (f1) -- cycle; 
  \fill[hpCutOchre!77!white,fill opacity=.60] (f10) -- (f8) -- (f0) -- (f2) -- (f6) -- cycle; 
  \fill[hpNeutral!75!white,fill opacity=.46] (f7) -- (f6) -- (f2) -- (f3) -- (f5) -- cycle; 
  \draw[hp hidden] (f1) -- (f4)
    (f4) -- (f5)
    (f4) -- (f9)
    (f7) -- (f11)
    (f8) -- (f9)
    (f9) -- (f11)
    (f10) -- (f11);
  \draw[hp edge] (f0) -- (f2)
    (f2) -- (f3)
    (f2) -- (f6);
  \draw[hp silhouette] (f0) -- (f1)
    (f0) -- (f8)
    (f1) -- (f3)
    (f3) -- (f5)
    (f5) -- (f7)
    (f6) -- (f7)
    (f6) -- (f10)
    (f8) -- (f10);
  \node[font=\small\bfseries,inner sep=1.8pt,text=hpInk] (sf) at (.203,.619) {$S$};
  \node[font=\small\bfseries,inner sep=1.8pt,text=hpInk] (gf) at (-.481,-.589) {$G$};
  \draw[hp arrow,draw=hpCutBlue] (sf.east)--(2.65,.92)--(4.0,.92);
  \draw[hp arrow,draw=hpCutOchre] (gf.east)--(2.65,-1.07)--(4.0,-1.07);
  \node[anchor=west,text=hpInk] at (4.08,1.12) {$T_1(U,S)=F_4$};
  \node[anchor=west,text=hpInk] at (4.08,.62) {$24+4=28$ vertices};
  \node[anchor=west,text=hpInk] at (4.08,-.87) {$T_1(U,G)=L_4$};
  \node[anchor=west,text=hpInk] at (4.08,-1.37) {$24+5=29$ vertices};
  \node[hp label] at (0,-2.15) {$U=F_3=L_3$};
\end{tikzpicture}
\caption{The first distinct extensions of the common three-dimensional polytope $U$. Truncating the square $S$ or the pentagon $G$ in one base of $U\times I$ adds one facet. Each vertex of the chosen polygon is replaced by two, so the common count of $11$ facets yields different vertex counts.}
\label{fig:free-pell-fork}
\end{figure}
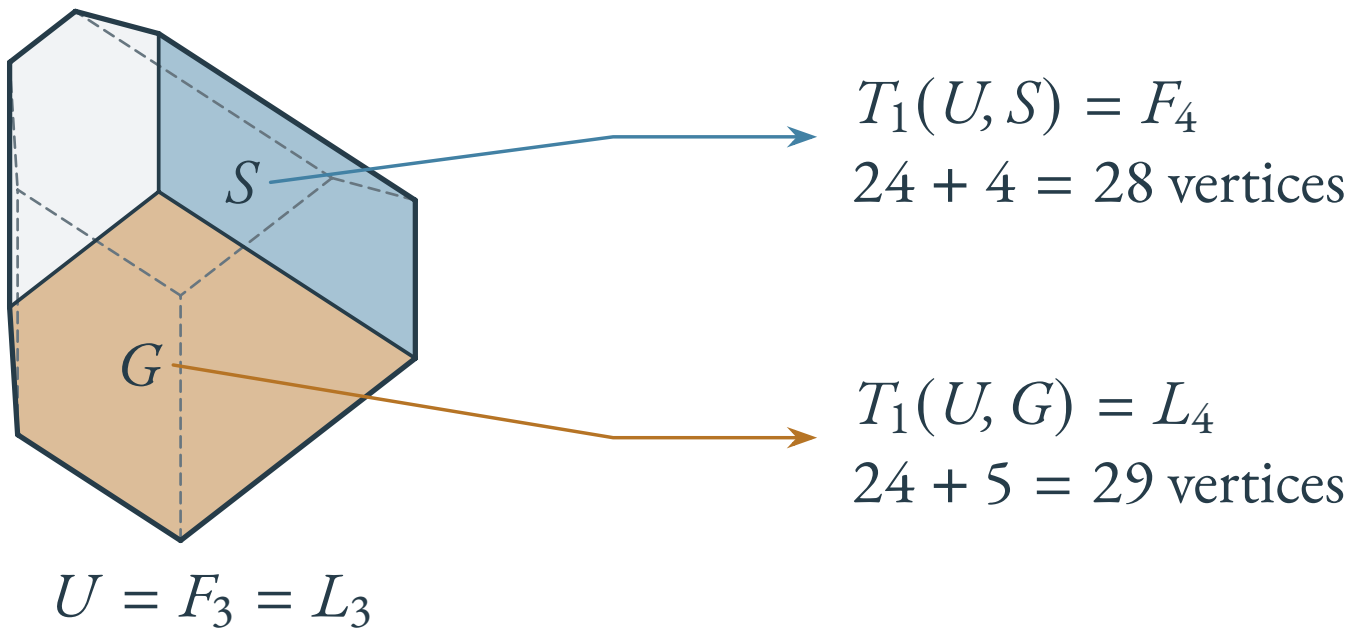

Strictness makes every indecomposable four-face equal to $X_4$.
Lemma~\ref{lem:F-extensions} therefore forces all later steps
to be freehedral if $X_4=F_4$, while
Lemma~\ref{lem:L-extensions} forces them to be pellytopal if
$X_4=L_4$.
\end{proof}

\FloatBarrier

\section{Triple Massey Products in the Prismatic Families}
\label{sec:catalogue-massey}

Let $V$ index the facets of a simple polytope $P$ and put
$K=N(P)=\partial(P^*)$ as in \eqref{eq:nerve-map}. Its moment-angle
manifold is $\mathcal Z_P=\mathcal Z_K=(D^2,\mathbb{S}^1)^K$, the
subspace of $(D^2)^V$ consisting of
points whose coordinates outside $\mathbb{S}^1$ are indexed by a face of $K$.
We use rational cohomology. For $J\subseteq V$,
let $K_J$ denote the induced subcomplex.  The squarefree cochain model
of $\mathcal Z_K$ gives the Hochster decomposition
\begin{equation}\label{eq:massey-hochster}
 H^p(\mathcal Z_K;\mathbb Q)
   =\bigoplus_{J\subseteq V}\widetilde H^{p-|J|-1}(K_J;\mathbb Q).
\end{equation}
On augmented simplicial cochains the differential preserves $J$.
Cochains with overlapping index sets have zero product. For disjoint
index sets, the product of simplex indicators is, up to the orientation
sign, the indicator of their union if the union is a simplex and is
zero otherwise.  We will use $\chi_v$ for the indicator of a vertex on
a specified induced subcomplex.  In particular, either vertex of a
missing edge represents, up to sign, its generator in $H^3(\mathcal Z_K)$.
The cochain decomposition and product are given in
\cite[Section~5.5, equations~(23)--(26)]{DenhamSuciu}. The squarefree
differential graded algebra is quasi-isomorphic to the singular cochain
algebra of $\mathcal Z_K$ by \cite[Theorem~1.1]{FranzDGA}, so it
computes ordinary triple Massey products.

For $a,b,c\in H^3(\mathcal Z_K)$ with $ab=bc=0$, the ordinary triple
Massey product is a coset in $H^8(\mathcal Z_K)$ with indeterminacy
\cite[Section~5.1]{DenhamSuciu}
\begin{equation}\label{eq:massey-indeterminacy}
 aH^5(\mathcal Z_K)+H^5(\mathcal Z_K)c .
\end{equation}
We call it \emph{nontrivial} when it excludes zero and \emph{uniquely
defined} when it is a singleton.  The indeterminacy in
\eqref{eq:massey-indeterminacy} uses the entire cohomology group.

Corollary~\ref{cor:strict-tower-topology} carries a nontrivial
product through any strict flag tower. For the lifted triple to have
a unique value, the indeterminacy \eqref{eq:massey-indeterminacy}
must vanish in the ambient manifold.

Baskakov constructed nontrivial triple products in moment-angle
cohomology \cite{Baskakov2003}.  We recall one of the six-vertex
obstructions of Denham and Suciu \cite[Theorem~6.1.1 and Figure~2]{DenhamSuciu} in a
form that locates the same classes in all four families.

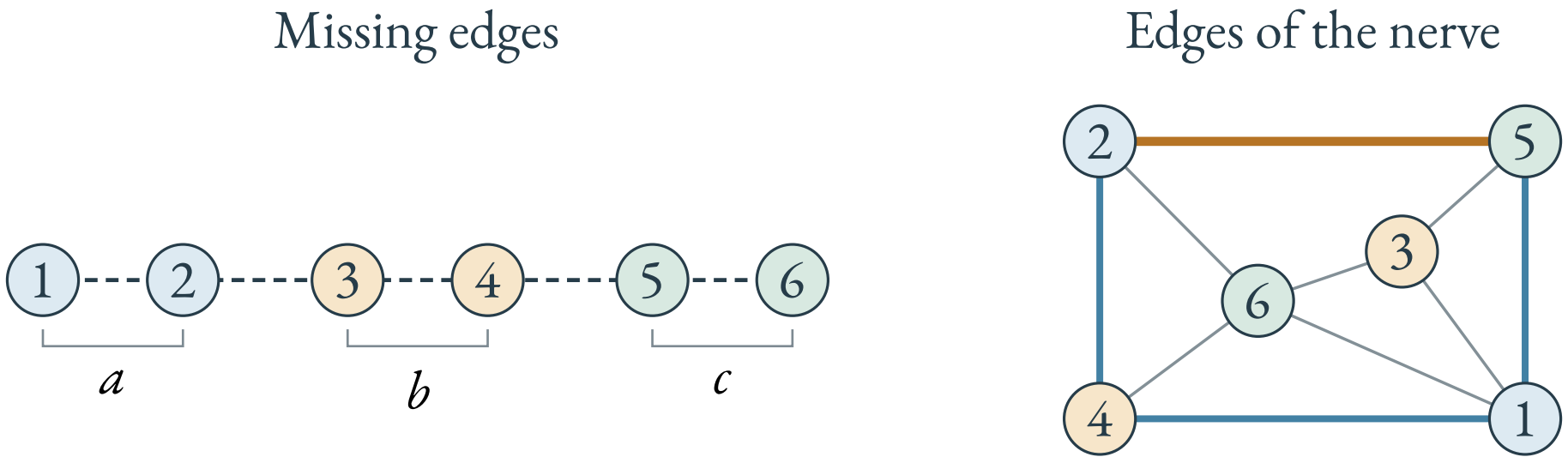
\begin{figure}[!htb]
\centering
\begin{tikzpicture}[
    mas vertex/.style={circle,draw=hpInk,line width=.6pt,
        inner sep=0pt,minimum size=5.5mm,font=\small,text=hpInk},
    mas miss/.style={draw=hpInk,dash pattern=on 2.8pt off 1.8pt,line width=.9pt},
    mas actual/.style={draw=hpInk!57,line width=.65pt},
    mas cycle/.style={draw=hpCutBlue,line width=1.5pt,line join=round},
    mas head/.style={font=\small,text=hpInk}]
  \begin{scope}
    \node[mas head] at (2.88,1.88) {Missing edges};
    \foreach \i/\xx in {1/0,2/1.08,3/2.35,4/3.43,5/4.70,6/5.78}
      \coordinate (m\i) at (\xx,0);
    \draw[mas miss] (m1)--(m2)--(m3)--(m4)--(m5)--(m6);
    \foreach \i/\shade in {1/hpBlue,2/hpBlue,3/hpOchre,
                             4/hpOchre,5/hpGreen,6/hpGreen}
      \node[mas vertex,fill=\shade!42!white] at (m\i) {$\i$};
    \foreach \xx/\yy/\letter in {0/1.08/a,2.35/3.43/b,4.70/5.78/c}{
      \draw[hpInk!60,line width=.5pt] (\xx,-.38)--(\xx,-.51)
                                           --(\yy,-.51)--(\yy,-.38);
      \node[below,font=\small] at ({.5*(\xx+\yy)},-.52) {$\letter$};
    }
  \end{scope}
  \begin{scope}[xshift=8.15cm]
    \node[mas head] at (1.64,1.88) {Edges of the nerve};
    \coordinate (g2) at (0,1.07);       \coordinate (g5) at (3.28,1.07);
    \coordinate (g4) at (0,-1.07);      \coordinate (g1) at (3.28,-1.07);
    \coordinate (g6) at (1.22,-.16);    \coordinate (g3) at (2.33,.22);
    \draw[mas actual] (g2)--(g6)--(g4)
                     (g1)--(g6)--(g3)--(g5) (g3)--(g1);
    \draw[mas cycle] (g5)--(g1)--(g4)--(g2);
    \draw[hpCutOchre,line width=2pt] (g2)--(g5);
    \foreach \i/\shade in {1/hpBlue,2/hpBlue,3/hpOchre,
                             4/hpOchre,5/hpGreen,6/hpGreen}
      \node[mas vertex,fill=\shade!42!white] at (g\i) {$\i$};
  \end{scope}
\end{tikzpicture}
\caption{The six-facet obstruction of Lemma~\ref{lem:massey-path}.
The pairs $12,34,56$ support $a,b,c$. In the nerve the outer cycle
$2,5,1,4,2$ traverses the ochre edge once. The cochain $\pm\chi_{25}$
therefore evaluates to $\pm1$ on this cycle.}
\label{fig:six-facet-product}
\end{figure}

\begin{lemma}\label{lem:massey-path}
Suppose that on six vertices of $K$ the missing edges are precisely
$12,23,34,45,56$.  There are classes $a,b,c\in H^3(\mathcal Z_K)$
supported on $12,34,56$, respectively, such that
$0\notin\langle a,b,c\rangle$.
\end{lemma}
\begin{proof}
Take the representatives $\chi_2,\chi_3,\chi_5$ on the indicated pairs.
The first two multiply to zero since $23$ is missing. The second
product is the edge cochain $\pm\chi_{35}$.  On $K_{\{3,4,5,6\}}$
the vertex $5$ has only the neighbor $3$, so $\pm\chi_5$ on this
four-vertex set supplies a primitive. These choices give the value
$\pm[\chi_{25}]$ on $J=\{1,2,3,4,5,6\}$. It evaluates to $\pm1$ on
the cycle $2,5,1,4,2$ shown in Figure~\ref{fig:six-facet-product}.
To compute the projection of \eqref{eq:massey-indeterminacy} to $J$,
only the summands indexed by $\{3,4,5,6\}$ and $\{1,2,3,4\}$,
respectively, can contribute. Both induced graphs are connected
paths, so both reduced $H^0$ groups vanish. Thus every value of the
ordinary triple has the same nonzero component in multidegree $J$.
\end{proof}

\begin{theorem}[Nontrivial triples in the four families]\label{thm:catalogue-massey}
Fix $n\geq3$. Let $P$ be any of the following polytopes:
$F_n^{(r)}$ or $L_n^{(r)}$ with $r\geq1$,
$B_n^{(r,j)}$ with $r\geq2$ and $1\leq j<r$, or $Q_n^{(r)}$ with
$r\geq2$. Then its moment-angle manifold admits a defined triple
Massey product
\[
 0\notin\langle a,b,c\rangle\subseteq H^8(\mathcal Z_P;\mathbb Q),
 \qquad a,b,c\in H^3(\mathcal Z_P;\mathbb Q).
\]
In particular, all these manifolds are rationally nonformal.
\end{theorem}
\begin{proof}
By Corollary~\ref{cor:strict-tower-topology} it suffices to treat $n=3$.
For the first three families the three-dimensional member is
$T_r(G_{r+4},M)$ for some edge $M$ of the root polygon.
Write $v_0,\ldots,v_{N-1}$ for the cyclic vertices of its dual,
where $N=r+4$ and $v_0$ corresponds to $M$.  Let $a,b$ be the
suspension vertices with $v_0a$ the subdivided edge.  The missing edges among the following six vertices are precisely
the five consecutive pairs in the displayed order.
\[
 b,\quad a,\quad v_0,\quad v_2,\quad v_{N-1},\quad v_1 .
\]
Indeed the subdivision deletes $av_0$ among the old edges, and $N\geq5$.

For $Q_3^{(r)}$, in the indexing of
Proposition~\ref{prop:complete-edge-families}, take instead
\[
 b_2,\quad a_2,\quad a_0,\quad b_0,\quad x_{01}^{0},\quad b_1 .
\]
The opposite pairs $a_2b_2$ and $a_0b_0$ are missing, and the
subdivision of $a_0a_2$ removes that edge.  The vertex $x_{01}^{0}$
is adjacent to $a_0,a_2,b_2$ and misses $b_0,b_1$. It is created on
$a_0a_1$, and each later cut of that path occurs on the side of $a_1$.
All other pairs in the display are edges after the remaining
subdivisions in dimension three.
Lemma~\ref{lem:massey-path} applies in both cases. A nontrivial
ordinary Massey product obstructs rational formality
\cite[Proposition~5.6.1]{DenhamSuciu}.
\end{proof}

\begin{corollary}[A prescribed polygonal root]\label{cor:root-massey}
Fix $d\geq3$ and $m\geq5$. Among degree-$d$ generators of strict flag
families with $X_2=G_m$ admitting a nontrivial triple product of
degree-three rational classes, the minimum number of facets is
$(m-2)d-(m-4)$.
\end{corollary}
\begin{proof}
Corollary~\ref{cor:extremal-prism-tower} gives the lower bound.
Set $r=m-4$. Proposition~\ref{prop:prismatic-families} gives
$s(F_d^{(r)})=2d+r(d-1)=(m-2)d-(m-4)$, and
Theorem~\ref{thm:catalogue-massey} supplies the product.
\end{proof}

\FloatBarrier

\section{Triple Massey Products Extremality}
\label{sec:massey-extremal}

We use ordinary indeterminacy~\eqref{eq:massey-indeterminacy}
to characterize the freehedron among the minimal
$2$-truncated cubes of Theorem~\ref{thm:minimal-gamma}.
All cohomology groups in this section have rational coefficients.
We use $K_W$ for the full subcomplex on $W$ as in
Section~\ref{sec:catalogue-massey}.
If $e=\{u,v\}$ is a missing edge of $K$, let
$\xi_e\in H^3(\mathcal Z_K)$ denote the class of the indicator of
one vertex of $K_e$. Either choice gives a generator, up to sign.

\begin{lemma}\label{lem:massey-bridge}
Suppose $K$ is flag and $e=\{u,v\}$ is a missing edge.
Then $\xi_e H^5(\mathcal Z_K)\ne0$ if and only if some four-element
set $W$ disjoint from $e$ has at least two components of $K_W$ each
containing a neighbor of $u$ and a neighbor of $v$. Moreover,
the annihilator of $H^5(\mathcal Z_K)$ in $H^3(\mathcal Z_K)$
is spanned by the missing-edge classes for which no such $W$ exists.
\end{lemma}

\begin{proof}
By \eqref{eq:massey-hochster}, $H^3$ is the direct sum of the
missing-edge lines, and $H^5$ is the direct sum of
$\widetilde H^0(K_W)$ for $|W|=4$. The other potentially contributing
term in degree five is $\widetilde H^1$ on three vertices, which
vanishes for a flag complex. Products on intersecting supports vanish.
For $W$ disjoint from $e$, represent a class of
$\widetilde H^0(K_W)$ by constants $h_C$ on its components $C$.
Order $e$ before $W$. The product with the indicator of $u$ is,
up to an overall sign, the edge cochain taking value $h_C$ on
edges from $u$ to $C$ and zero on all other edges.
A primitive must be constant on each $C$. For a component adjacent
to both $u$ and $v$, its value must simultaneously equal the value at
$v$ and the value at $u$ plus $h_C$. Thus a primitive exists exactly
when $h_C$ is the same on all such components. This proves the first
assertion. For fixed $W$, distinct missing edges disjoint from $W$
give distinct output supports $e\cup W$. Consequently their
nonzero products cannot cancel, even for arbitrary linear combinations
in $H^3$.
\end{proof}

\begin{theorem}[Uniquely defined triples in minimal 2-truncated cubes]\label{thm:strict-triples}
For every $n\ge3$ there are classes $\alpha,\beta,\gamma\in
H^3(\mathcal Z_{F_n})$ such that
\[
             \langle\alpha,\beta,\gamma\rangle=\{\mu\},
             \qquad 0\ne\mu\in H^8(\mathcal Z_{F_n}).
\]
For every other Cartesian-indecomposable $n$-dimensional
$2$-truncated cube $P$ with $s(P)=3n-1$, the annihilator of
$H^5(\mathcal Z_P)$ in $H^3(\mathcal Z_P)$ is zero. In particular,
no triple of degree-three classes on $\mathcal Z_P$ has a uniquely
defined nonzero Massey product.
\end{theorem}

\begin{figure}[!htb]
\centering
\begin{tikzpicture}[
    ind edge/.style={draw=hpInk!72,line width=.75pt,line cap=round},
    ind dot/.style={circle,fill=hpInk,inner sep=0pt,minimum size=3.8pt},
    ind label/.style={font=\small,text=hpInk,inner sep=2pt},
    ind head/.style={font=\small,text=hpInk}]
  \begin{scope}
    \node[ind head] at (0,2) {A detecting cycle in $F_n$};
    \coordinate (fnB)  at (-1.48,.36); \coordinate (fnBB) at (0,1.20);
    \coordinate (fnE)  at ( 1.48,.36); \coordinate (fnA)  at (.91,-1.02);
    \coordinate (fnAA) at (-.91,-1.02);
    \draw[hpCutBlue,line width=1.45pt,line join=round]
         (fnB)--(fnBB)--(fnE)--(fnA)--(fnAA);
    \draw[hpCutOchre,line width=2pt] (fnAA)--(fnB);
    \foreach \v in {fnB,fnBB,fnE,fnA,fnAA} \node[ind dot] at (\v) {};
    \node[ind label,left]  at (fnB)  {$B_{n-1}$};
    \node[ind label,above] at (fnBB) {$B_n$};
    \node[ind label,right] at (fnE)  {$E_{n-1}$};
    \node[ind label,below] at (fnA)  {$A_1$};
    \node[ind label,below] at (fnAA) {$A_{n-1}$};
  \end{scope}
  \begin{scope}[xshift=7.4cm]
    \node[ind head] at (0,2) {A four-vertex witness in $L_4$};
    \coordinate (lpU) at (-2.02,.26);  \coordinate (lpV) at (2.02,.26);
    \coordinate (lpI) at (0,1.22);     \coordinate (lpB) at (0,-.45);
    \coordinate (lpC) at (-.86,-1.10); \coordinate (lpBB) at (.86,-1.10);
    \fill[hpGreen!48!white] (lpI) circle[radius=.17cm];
    \fill[hpGreen!48!white] (lpB)--(lpC)--(lpBB)--cycle;
    \draw[ind edge] (lpU)--(lpI)--(lpV)
                   (lpU)--(lpB)--(lpV)
                   (lpU)--(lpC) (lpV)--(lpBB)
                   (lpC)--(lpB)--(lpBB)--cycle;
    \draw[hpInk!70,dash pattern=on 2.6pt off 2pt,line width=.7pt]
                   (lpU)--(lpV) node[midway,above,ind label] {$e$};
    \foreach \v in {lpU,lpV,lpI,lpB,lpC,lpBB} \node[ind dot] at (\v) {};
    \node[ind label,left]  at (lpU) {$a_3$};
    \node[ind label,right] at (lpV) {$b_3$};
    \node[ind label,above] at (lpI) {$a_2$};
    \node[ind label,above] at (lpB) {$b_1$};
    \node[ind label,below] at (lpC) {$c_2$};
    \node[ind label,below] at (lpBB) {$b_2$};
  \end{scope}
\end{tikzpicture}
\caption{The two calculations in Theorem~\ref{thm:strict-triples}.
For $F_n$ the cochain on the ochre edge evaluates to $\pm1$ on the
pentagon. The two outer classes annihilate $H^5$. For $L_4$ each
green component of $K_W$ meets the neighborhoods of both ends of
the missing edge $e=\{a_3,b_3\}$, so $\xi_e H^5\ne0$ by
Lemma~\ref{lem:massey-bridge}.}
\label{fig:ordinary-indeterminacy}
\end{figure}
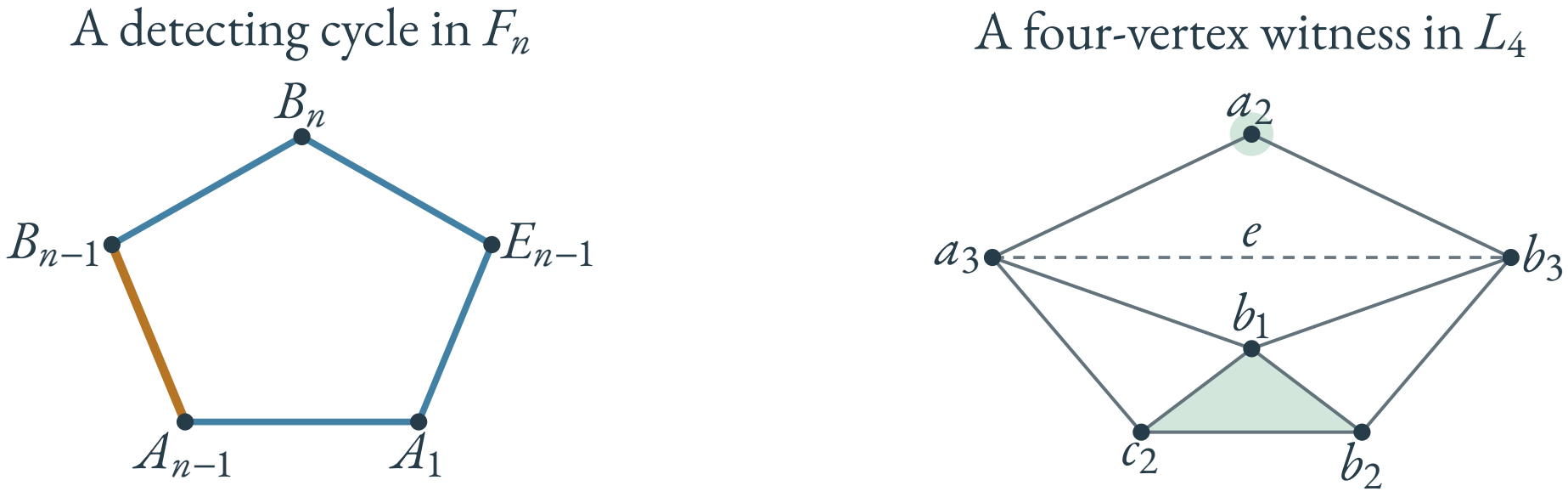

\begin{proof}
Identify $F_n$ with the one-light Hochschild polytope by
Proposition~\ref{prop:hoch-known} and use the building set
\eqref{eq:hoch-building}. Let $C_i$ be the final interval of length
$i$ in the tail, with $C_0=\varnothing$, and let $x$ be the light.
The vertices of the nerve have labels
\[
 A_i=\{x\}\cup C_i\ (0\le i<n),\qquad
 B_j=C_j\ (1\le j\le n),\qquad
 E_i=C_{i+1}\setminus C_i\ (1\le i<n).
\]
The nested-set rule
\cite[Definition~6.4 and Theorem~6.5]{PostnikovReinerWilliams}
gives precisely the missing edges
\begin{equation}\label{eq:freehedral-missing-edges}
 A_iB_j\ (i<j),\qquad E_iA_i,\qquad E_iB_i.
\end{equation}
In the labels of \eqref{eq:F-complement}, these vertices are
$L_i=B_{i+1}$, $R_i=A_{i-1}$, $s_1=B_1$, $s_{n+1}=A_{n-1}$,
and $s_j=E_{j-1}$ for $2\leq j\leq n$.
We first verify that $e=\{A_0,B_{n-1}\}$ satisfies
$\xi_e H^5=0$. Let $W$ be any four vertices outside $e$.
If $W$ contains no $E_i$, every neighbor of $A_0$ in $W$ is an
$A$-vertex, and these span a simplex. If $E_i\in W$, any component
outside the component of $E_i$ is contained in $\{A_i,B_i\}$.
To meet a neighbor of $A_0$ it must contain $A_i$. If it contains
both $A_i$ and $B_i$, the other two vertices of $W$ would both be
common nonneighbors of $A_i,B_i$, although $E_i$ is their only
common nonneighbor. If it is the singleton $A_i$, adjacency to
$B_{n-1}$ forces $i=n-1$. But $A_{n-1}$ has only two nonneighbors,
$E_{n-1}$ and $B_n$, whereas three would be needed to isolate it in
$W$. Lemma~\ref{lem:massey-bridge} applies. The involution
$A_i\leftrightarrow B_{n-i}$, $E_i\mapsto E_{n-i}$ gives the same
conclusion for $\{A_1,B_n\}$.

Choose, in order, the three supporting missing edges
\[
 J_1=\{A_0,B_{n-1}\},\qquad
 J_2=\{A_{n-1},E_{n-1}\},\qquad
 J_3=\{A_1,B_n\}.
\]
On them take the indicators of $B_{n-1},E_{n-1},A_1$, respectively,
in the squarefree cochain model of Section~\ref{sec:catalogue-massey}.
The first cup product is zero as a cochain. On $J_2\cup J_3$ the
induced graph is the path
$A_{n-1},A_1,E_{n-1},B_n$. The second cup product is supported on
its middle edge, so a primitive is the $0$-cochain equal to one
at $A_{n-1},A_1$ and zero elsewhere, up to an overall sign.
With the vertices ordered by the three supports,
the resulting Massey cochain is the indicator, up to sign, of the
single edge $B_{n-1}A_{n-1}$. Its evaluation on the cycle
\[
     B_{n-1},\ B_n,\ E_{n-1},\ A_1,\ A_{n-1},\ B_{n-1}
\]
is $\pm1$. The two outer classes annihilate $H^5$, so by
\eqref{eq:massey-indeterminacy} this nonzero value is unique.

Call a missing edge detected if it has a four-vertex witness as in
Lemma~\ref{lem:massey-bridge}. Detection persists in any larger
full subcomplex containing the edge and its witness. In $L_4$,
with the labels of \eqref{eq:L-complement}, the table lists the
two components of each witness. Both endpoints of every listed
missing edge have a neighbor in each component.
\[
\begin{array}{c|c|l}
 \multicolumn{2}{c|}{\text{components of }K_W}&
       \text{missing edges detected} \\ \hline
 \{a_2\}&\{b_1,b_2,c_2\}
     & a_3b_3,\ a_3c_3 \\
 \{a_3\}&\{b_2,b_3,c_3\}
     & a_1b_1,\ a_1c_1,\ a_2b_1,\ a_2c_2,\ c_1c_2 \\
 \{c_2\}&\{a_2,b_3,c_1\}
     & a_3b_2
\end{array}
\]
Together with their images under $a_i\leftrightarrow b_{5-i}$,
$c_i\mapsto c_{4-i}$, these are all fifteen missing edges of $L_4$. Figure~\ref{fig:ordinary-indeterminacy} draws the witness for $a_3b_3$ from the first row alongside the detecting cycle for $F_n$.

For a general minimal $P$, Theorem~\ref{thm:cube-factor-bound}
and the merge description in the proof of Theorem~\ref{thm:minimal-gamma}
build $N(P)$ by successive merges starting from interval nerves.
In the missing-edge graph $H$, a merge at $x,y$ adds $xy$ and a
vertex $w$ with neighbors $N_H(x)\cup N_H(y)$ by
\eqref{eq:missing-edge-subdivision}. The old graphs are induced
subgraphs of the new graph. Restricting to induced subgraphs
containing the marks commutes with the merge, with $w$ retained.

Every missing edge in a minimal indecomposable factor of dimension
at least two belongs to an induced five-cycle. Indeed, for old
missing-edge neighbors $x',y'$ of $x,y$, the cycle
$x,y,y',w,x',x$ is induced. Varying $x',y'$ covers all the added
missing edges and any old interval edge. Old edges in larger
factors retain their cycles by induction.

Suppose both factors have dimension at least two. Choose an
induced missing-edge five-cycle in each factor through its mark.
The resulting full subcomplex is the nerve of $L_4$.
Indeed, each pentagon has equivalent marks, and in
\eqref{eq:L-complement} for $L_4$ the cycles on
\[
 \{a_1,b_1,a_2,b_2,c_1\},\qquad
 \{a_3,b_3,a_4,b_4,c_3\}
\]
are merged at $b_2,a_3$ with new vertex $c_2$ by
\eqref{eq:missing-edge-subdivision}.
Choosing the cycles to contain any specified missing edge incident
to a mark thus detects all such old edges and all the added ones.
For an old missing edge in the first factor avoiding $x$, take
$W=\{x,y,y',y''\}$ with two old missing-edge neighbors $y',y''$
of $y$. In the nerve on $W$, $y$ is isolated and $x$ joins
$y',y''$. Both endpoints of the old edge are adjacent to $y$ and
to $y'$ in the nerve, so $W$ detects the edge. Interchanging the
factors covers the other old edges.

Now merge a factor with an interval. Write $b,c$ for the interval
vertices, with $b$ marked, and $x$ for the mark in the other factor.
Old witnesses in that factor persist. On its old vertices other than
$x$, the new vertex $w$ has the same adjacencies in the nerve as
$x$ by \eqref{eq:missing-edge-subdivision}. Thus a witness for an
old missing edge $xq$ detects $wq$. It also detects $xb,wc,bc$,
since $b,c$ are adjacent in the nerve to every vertex of the
witness. The mark $x$ has at least one missing neighbor $q$, since
a flag sphere has no cone vertex. Consequently, if every missing
edge of the other factor is detected, so is every missing edge of the merge.

For an interval merge over $F_m$, $m\geq3$, use
\eqref{eq:freehedral-missing-edges}. The cubical marks are
$A_0,A_1,B_{m-1},B_m$. These are precisely the vertices of degree
$m$ in $H^F_m$. Since $F_m$ is flag and has $3m-1$ facets
(Proposition~\ref{prop:prismatic-families}), these and only these
vertices have $2(m-1)$ vertices in their links. The corresponding
facet is a $2$-truncated cube
\cite[Proposition~3.9]{BuchstaberVolodinCubes} with $2(m-1)$ facets
by \eqref{eq:nerve-map}, hence a cube by the truncation count in
Section~\ref{sec:extremal-cubes}. A cut at a cubical mark gives
$F_{m+1}$ by Lemma~\ref{lem:F-extensions}.

Using \eqref{eq:freehedral-missing-edges}, all old missing edges
of $F_m$ are detected except possibly
$A_\ell B_r$ with $\ell\in\{0,1\}$ and $r\in\{m-1,m\}$.
For $A_iB_j$ with $i\geq2$, use $W=\{B_2,A_0,A_1,E_2\}$,
with $B_2$ isolated in the nerve. For $E_iA_i$, use
$W=\{A_0,B_1,B_2,B_3\}$, with $A_0$ isolated.
The freehedral reflection supplies the other cases. In particular,
every missing edge incident to a noncubical mark is detected, so
all interval and added edges are detected in a cut at such a mark.

To detect a remaining edge $A_\ell B_r$ after a cut at a noncubical
mark, select four indices $i_0<i_1<i_2<i_3$ and retain
\[
 A_{i_0},A_{i_1},A_{i_2},\quad B_{i_1},B_{i_2},B_{i_3},
 \quad E_{i_1},E_{i_2}.
\]
These vertices induce the nerve of $F_3$ by
\eqref{eq:freehedral-missing-edges}. Choose the indices to retain the two endpoints
and the mark. For a mark $E_i$, include $\ell,r,i$ and place $i$
in the interior by including an index below or above it if needed,
then complete the choice to four indices.
For a mark $A_i$ with $i\geq2$, choose $\ell$ and one other index
below $i$, then $i$ and an index above it. Use $r$ as that last index
when $r>i$, and use any index above $i$ when $r=i$. Reflection
covers marks $B_i$. The restricted mark has missing-edge degree
two in $F_3$. Its link therefore has $8-1-2=5$ vertices, so the
corresponding facet is a pentagon. By \eqref{eq:gamma-cut}
and the polygon formula of Section~\ref{sec:numerical-invariants},
the interval merge has $\gamma$-polynomial
$p_3+t(1+t)=p_4$ by \eqref{eq:path-matching-product} with $a=3,b=1$.
It is therefore $L_4$ by Proposition~\ref{prop:cube-gamma-equality}. This induced
nerve detects $A_\ell B_r$.

With the first three dimensions as in
Proposition~\ref{prop:cube-gamma-equality}, the merge arguments
show inductively that every missing
edge is detected in each minimal indecomposable $2$-truncated cube
other than $F_n$. By Lemma~\ref{lem:massey-bridge} the annihilator
is zero. By \eqref{eq:massey-indeterminacy}, a uniquely defined
triple then has zero outer classes. A defining system with zero
outer cochains and zero primitives gives the value zero
\cite[Section~5.1]{DenhamSuciu}.
\end{proof}

\begin{theorem}[Minimum for a uniquely defined triple]\label{thm:massey-minimum}
Fix $d\geq3$. Consider $d$-polytopes $P$ for which
$\mathcal Z_P$ admits a uniquely defined nonzero triple Massey
product of rational degree-three classes. The minimum of $s(P)$
is $3d-1$ in each of the following classes:
\begin{enumerate}[label=\arabic*)]
 \item the degree-$d$ generators of strict flag families,
 \item the Cartesian-indecomposable $2$-truncated cubes.
\end{enumerate}
The freehedron $F_d$ is the unique minimizing combinatorial type
in each class.
\end{theorem}

\begin{proof}
Corollary~\ref{cor:extremal-prism-tower} gives the lower bound in the
first class, and Theorem~\ref{thm:cube-factor-bound} gives it in the
second. The freehedron belongs to both classes and has $3d-1$ facets
by the construction of Section~\ref{sec:prismatic-catalogue} and
Proposition~\ref{prop:prismatic-families} at $r=1$,
and Theorem~\ref{thm:strict-triples} provides the required triple.
The same theorem gives uniqueness in the second class.

For uniqueness in the first class, suppose $s(X_d)=3d-1$. Each
increase $s(X_j)-s(X_{j-1})$ for $2\leq j\leq d$ is at least
three, by the paragraph following Definition~\ref{def:strict}
and Theorem~\ref{thm:local-prism}.
Equality therefore holds at every stage through $d$.
The proof of Theorem~\ref{thm:minimal-classification} applies to
this finite prefix: $X_3=F_3=L_3$, and for $d\geq4$ strictness
forces all later steps through $d$ into the family selected by
$X_4=F_4$ or $L_4$. In the pellytopal case, $L_d$ is distinct from
$F_d$ for $d\geq4$ by Theorem~\ref{thm:minimal-gamma} and is excluded
by Theorem~\ref{thm:strict-triples}.
\end{proof}

\FloatBarrier

\section{Connected Sums of Cubes}\label{sec:balanced}

We now turn to the non-flag case of vertex connected sums of cubes.
For $n\geq3$, every sum of at least two $n$-cubes is non-flag
by Lemma~\ref{lem:cube-count}. The two-dimensional roots are
flag polygons.

Let $P$ and $Q$ be simple $n$-polytopes. Choose a vertex in each
and a bijection between the $n$ facets incident to the two vertices.
In the dual boundaries the chosen vertices correspond to simplicial
facets. Identify these simplices by the prescribed bijection and
remove their common relative interior, retaining their boundaries.
The resulting sphere is the dual boundary of the \emph{vertex
connected sum} $P\mathbin{\#}Q$. The existence of a convex realization
is part of the construction of Buchstaber and Ray. They give
supporting hyperplanes for a simple convex $n$-polytope with
precisely this face lattice \cite[Section~6, pp.~213--214]{BuchstaberRay}.
In particular, the construction can be iterated at specified vertices.

In dimension two each gluing replaces a chosen vertex of a polygon by
the three surviving vertices of a square. Thus a vertex connected sum
of $N$ squares is a $(2N+2)$-gon. The upper panel of
Figure~\ref{fig:low-cube-sums} shows the first gluing, $I^2\mathbin{\#}I^2$.

For $n\geq3$ the vertex connected sum $I^n\mathbin{\#}I^n$ has a
particularly simple obstruction to flagness. The $n$ facets through
the gluing site meet pairwise, while the gluing removes their common
vertex. Every two-face is a square or a hexagon. Buchstaber and
Volodin used this example to examine the flag hypothesis in Gal's
conjecture \cite[Proposition~10.3]{BuchstaberVolodin}. We ask how
the number and the placement of such gluings are constrained by
differential closure.

A simple $n$-polytope is \emph{balanced} when the vertices of its
dual boundary admit a proper coloring with $n$ colors. This condition
relates cube sums to a second extremal question in face enumeration.

\begin{theorem}[{Joswig \cite[Theorem~16]{Joswig}}]\label{thm:even-balanced}
A simple polytope is balanced if and only if all of its two-faces
have an even number of edges.
\end{theorem}

Hence a strict family with an even polygonal root is balanced: its
two-faces are squares or copies of that root. For a simple
$n$-polytope put
\[
 \overline g_2(P)=2h_2(P)-(n-1)h_1(P)
 =2f_{n-2}(P)-3(n-1)f_{n-1}(P)+2n(n-1).
\]
Here the $h$-vector is that of the dual simplicial boundary.

\begin{theorem}[Klee--Novik {\cite[Theorems~3.4 and~4.1]{KleeNovik}}]
\label{thm:balanced-lbt}
A balanced simple $n$-polytope satisfies $\overline g_2(P)\geq0$
for $n\geq3$. For $n\geq4$,
\[
 \overline g_2(P)=0
 \quad\Longleftrightarrow\quad
 P\text{ is a vertex connected sum of }n\text{-cubes}.
\]
\end{theorem}

Thus these connected sums are exactly the balanced polytopes attaining
the ridge bound
\[
 f_{n-2}(P)\geq\frac32(n-1)f_{n-1}(P)-n(n-1)
 \qquad(n\geq4).
\]
The duals of these cube sums are the stacked cross-polytopal spheres of
Klee and Novik. For a single cube this is the boundary of a
cross-polytope, and each gluing adds one more cross-polytope block.

Let $P$ be a connected sum of $N\geq1$ $n$-cubes, $n\geq2$.
The interior entries of the dual $h$-vector add under a connected
sum, while the two endpoint entries stay equal to one
\cite[proof of Theorem~4.1]{KleeNovik}. Since $h_I(z)=1+z$ by
\eqref{eq:hgamma}, multiplicativity in
Section~\ref{sec:numerical-invariants} gives $h_{I^n}(z)=(1+z)^n$.
We obtain
\begin{align*}
 h_P(z)&=N(1+z)^n-(N-1)(1+z^n),\\
 f_{n-1}(P)&=n(N+1),&
 f_0(P)&=N(2^n-2)+2.
\end{align*}
For $n\geq3$, also $f_{n-2}(P)=(3N+1)\binom n2$.
In particular, all gluings of the same number of cubes have the same
$h$-polynomial. For $n\geq4$ its first two $\gamma$-coefficients
after the constant term are
\[
 \gamma_1(P)=(N-1)n,\qquad
 \gamma_2(P)=-(N-1)\frac{n(n-3)}2.
\]
These follow by comparing the coefficients of $z$ and $z^2$ in
\eqref{eq:hgamma}. Thus the sign in the Buchstaber--Volodin example
persists for every $N\geq2$ in every dimension $n\geq4$.

\begin{lemma}\label{lem:cube-count}
Every facet is a connected sum of $(n-1)$-cubes. If $N\geq2$,
then $P$ is Cartesian-indecomposable. For $N\geq2$ and $n\geq3$ it
is non-flag.
\end{lemma}

\begin{proof}
Fill the dual sphere by its cross-polytope blocks. Their adjacency
graph is a tree, and the blocks containing a given vertex form a
subtree. Its boundary link is the connected sum of the corresponding
lower-dimensional cross-polytope boundaries. This proves the facet
assertion.

For primeness, consider the last gluing facet $F$. In the complement
of the one-skeleton of the dual boundary, every old vertex outside $F$
is joined to every new vertex outside $F$; each vertex of $F$ is joined to its opposite
vertex in the new cross-polytope. The complement is therefore
connected, whereas a nontrivial join has disconnected complement.
Finally, when $n\geq3$, a gluing facet becomes a missing face of
cardinality $n$, so the dual boundary is not flag.
\end{proof}

\subsection{Strict Growth and Its Equality Families}

In this section a \emph{cube-sum family} is a strict family for which
every $X_n$, $n\geq2$, is a nontrivial connected sum of $n$-cubes.
Write $N_n$ for its number of cube summands and $b_n=N_n-1$.

\begin{proposition}\label{prop:cube-growth}
For every cube-sum family and $n\geq3$ there is an integer $k_n\geq1$
such that
\begin{align}
 b_n&=k_n b_{n-1},\label{eq:cube-growth}\\
 DX_n&=nk_nX_{n-1}+n(N_n+1-k_n)I^{n-1}.
 \label{eq:cube-differential}
\end{align}
If $k_n=1$, then $N_n=N_{n-1}=2$. If $k_n=2$, the cube summands
can be arranged as a central cube with one additional cube attached
at each vertex in a selected set of its original vertices.
\end{proposition}

\begin{proof}
Put $N=N_n$ and $Q=N_{n-1}$. By Lemma~\ref{lem:cube-count} and
strictness, each facet is either a cube or $X_{n-1}$.
In the dual cross-polytope filling, each color has $N+1$ vertices
and $2N$ vertex--block incidences. A vertex belongs to either one
or $Q$ blocks. If $k$ vertices of a given color belong to $Q$
blocks, then
\[
 kQ+(N+1-k)=2N,\qquad k(Q-1)=N-1.
\]
This proves both formulas, including the independence of $k$
from the color. If $k=1$, every gluing uses the same vertex of
each color and hence the same facet. A block cannot use that facet
twice, so the block tree has just two vertices.

For a concrete instance of $k=2$, consider the five blocks of $Y_3$. The two opposite octagonal facets perpendicular to the first coordinate determine subtrees of three blocks each (Figure~\ref{fig:cube-support-subtrees}).

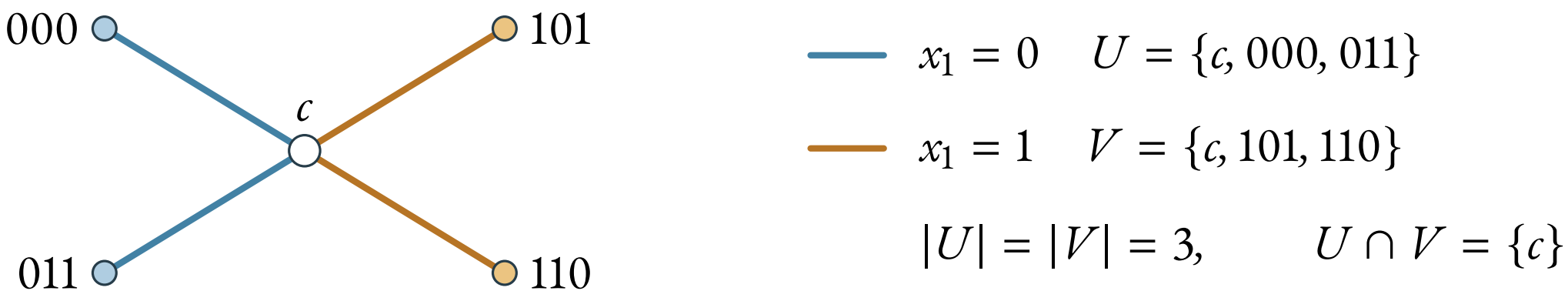
\begin{figure}[!htb]
\centering\small
\begin{tikzpicture}[font=\small,line cap=round,line join=round,
    bt dot/.style={circle,inner sep=0pt,minimum size=5.8pt,draw=hpInk,line width=.6pt}]
  \coordinate (O) at (0,0);
  \coordinate (A) at (-1.72,1.05); \coordinate (B) at (-1.72,-1.05);
  \coordinate (C) at (1.72,1.05);  \coordinate (D) at (1.72,-1.05);
  \draw[hpCutBlue,line width=1.6pt] (A)--(O)--(B);
  \draw[hpCutOchre,line width=1.6pt] (C)--(O)--(D);
  \foreach \k/\lab/\side in {A/000/left,B/011/left}
    {\node[bt dot,fill=hpBlue] at (\k) {};\node[\side=2pt] at (\k) {$\lab$};}
  \foreach \k/\lab/\side in {C/101/right,D/110/right}
    {\node[bt dot,fill=hpOchre] at (\k) {};\node[\side=2pt] at (\k) {$\lab$};}
  \node[bt dot,fill=white,minimum size=7.6pt] at (O) {};
  \node[above=3pt] at (O) {$c$};
  \begin{scope}[shift={(4.35,.82)}]
    \draw[hpCutBlue,line width=1.55pt] (0,0)--(.63,0);
    \node[anchor=west] at (.79,0) {$x_1=0\quad U=\{c,000,011\}$};
    \draw[hpCutOchre,line width=1.55pt] (0,-.8)--(.63,-.8);
    \node[anchor=west] at (.79,-.8) {$x_1=1\quad V=\{c,101,110\}$};
    \node[anchor=west] at (.79,-1.64) {$|U|=|V|=3,\qquad U\cap V=\{c\}$};
  \end{scope}
\end{tikzpicture}
\caption{The five dual cross-polytope blocks of $Y_3$. Each leaf is labeled
by the vertex at which its cube attaches to the central cube $c$.
Blue traces the blocks containing the dual vertex of the enlarged $x_1=0$
facet. Ochre traces those containing the dual vertex of the $x_1=1$ facet. Each facet is a sum of three
squares, and the two subtrees share just the central block.}
\label{fig:cube-support-subtrees}
\end{figure}

Suppose $k=2$, so $N=2Q-1$. For each color the two shared vertices
have support subtrees $U,V$ of size $Q$. They cover the block tree:
every block has an incident gluing and thus a shared vertex of that
color. Consequently $U\cap V$ is one vertex $c$. Every component
after deleting $c$ has at most $Q-1$ vertices, so $c$ is a centroid
of the tree. A tree of odd order has a unique centroid; thus every
color gives the same $c$. Any other block contains exactly one
shared vertex of each color. All its gluing facets would therefore
coincide, so it has degree one. The block tree is a star centered
at $c$, as claimed.
\end{proof}

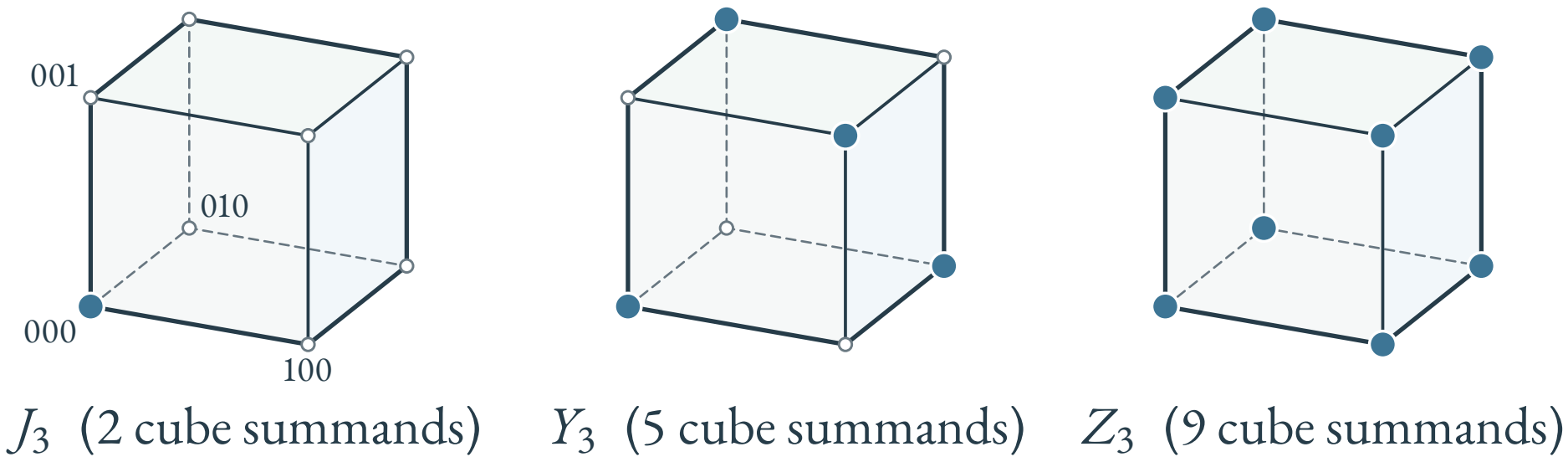
\begin{figure}[!htb]
\centering\small
\begin{tikzpicture}[x=1cm,y=1cm,line cap=round,line join=round,
    cube corner/.style={draw=hpInk!68,fill=white,line width=.55pt},
    gluing site/.style={draw=white,fill=hpCutBlue!83!hpInk,line width=.65pt},
    coordinate label/.style={font=\scriptsize,inner sep=.8pt,text=hpInk}]
  \foreach \panel/\shift/\family/\total in {1/0/J/2,2/4.25/Y/5,3/8.5/Z/9} {
    \begin{scope}[xshift=\shift cm]
      \coordinate (v000) at (0,0);       \coordinate (v001) at (0,1.65);
      \coordinate (v010) at (.78,.62);   \coordinate (v011) at (.78,2.27);
      \coordinate (v100) at (1.72,-.30); \coordinate (v101) at (1.72,1.35);
      \coordinate (v110) at (2.50,.32);  \coordinate (v111) at (2.50,1.97);
      \fill[hpNeutral!26] (v000)--(v100)--(v101)--(v001)--cycle;
      \fill[hpBlue!16] (v100)--(v110)--(v111)--(v101)--cycle;
      \fill[hpGreen!13] (v001)--(v011)--(v111)--(v101)--cycle;
      \draw[hp hidden] (v000)--(v010)--(v110) (v010)--(v011);
      \draw[hp silhouette] (v000)--(v100)--(v110)--(v111)--(v011)--(v001)--cycle;
      \draw[hp edge] (v001)--(v101)--(v100) (v101)--(v111);
      \foreach \v in {000,001,010,011,100,101,110,111}
        \draw[cube corner] (v\v) circle[radius=1.45pt];
      \ifcase\panel\or
        \def\marked{000}
        \node[coordinate label,below left=2pt] at (v000) {$000$};
        \node[coordinate label,above left=1.5pt] at (v001) {$001$};
        \node[coordinate label,above right=1.4pt] at (v010) {$010$};
        \node[coordinate label,below=2pt] at (v100) {$100$};
      \or
        \def\marked{000,011,101,110}
      \or
        \def\marked{000,001,010,011,100,101,110,111}
      \fi
      \foreach \v in \marked
        \draw[gluing site] (v\v) circle[radius=3pt];
      \node[hp label] at (1.25,-.98) {$\family_3$\enspace($\total$ cube summands)};
    \end{scope}
  }
\end{tikzpicture}
\caption{Sites of the connected sums on the central cube. At each filled vertex one further cube is attached. The four sites $000,011,101,110$ for $Y_3$ are the vertices with even coordinate sum. Each square face of the central cube contains zero or one site for $J_3$, two opposite sites for $Y_3$, and all four sites for $Z_3$.}
\label{fig:cube-gluing-sites}
\end{figure}

For $n\geq2$, define $J_n$ to be the sum of two $n$-cubes.
This is the Buchstaber--Volodin example above in each dimension.
Define $Y_n$ by attaching a cube to a central $n$-cube at each
vertex $(\varepsilon_1,\ldots,\varepsilon_n)\in\{0,1\}^n$ with
$\sum_i\varepsilon_i$ even. Define $Z_n$ by attaching at every
vertex. In all three families put $X_0=1$ and $X_1=I$.
Figure~\ref{fig:cube-gluing-sites} marks the attachment vertices of the three solids drawn in Figure~\ref{fig:low-cube-sums}.

These constructions give the following strict families:
\[
\begin{array}{c|c|c|c|c}
 \text{family}&f_0(X_2)&N_n&f_{n-1}(X_n)&f_0(X_n)\\ \hline
 J&6&2&3n&2^{n+1}-2\\
 Y&8&1+2^{n-1}&n(2+2^{n-1})&2^{2n-1}\\
 Z&12&1+2^n&n(2+2^n)&2^{2n}-2^n
\end{array}
\qquad(n\geq2).
\]
Their facet formulas, valid for $n\geq2$, are
\begin{equation}\begin{aligned}
 DJ_n&=nJ_{n-1}+2nI^{n-1},\\
 DY_n&=2nY_{n-1}+n2^{n-1}I^{n-1},\label{eq:JYZ-differential}\\
 DZ_n&=2nZ_{n-1}+n2^nI^{n-1}.
\end{aligned}\end{equation}
Indeed, an original central facet restricts the selected set to
one coordinate face, while the remaining facets of an attached
cube are cubes. This proves the formulas and strictness; primeness
is supplied by Lemma~\ref{lem:cube-count}.

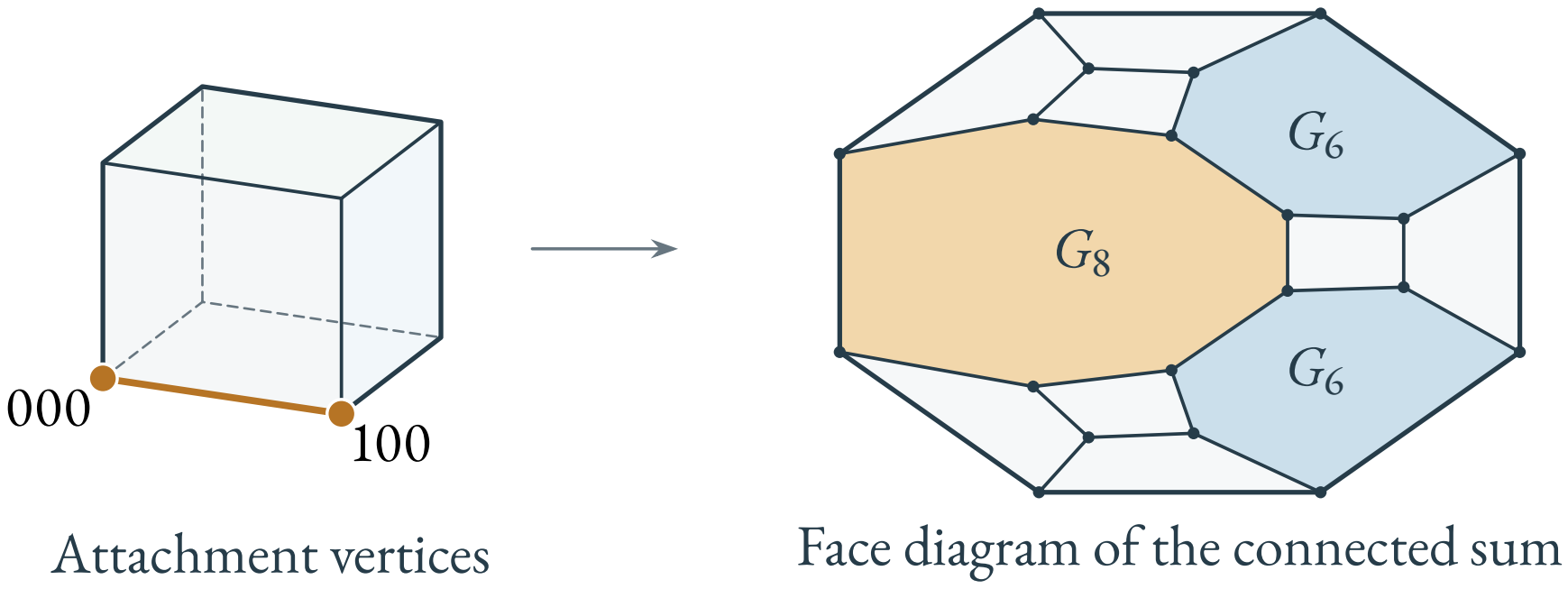
\begin{figure}[!htb]
\centering\small
\begin{tikzpicture}[x=1cm,y=1cm,line cap=round,line join=round]
  \begin{scope}[shift={(-.5,-.92)}]
    \coordinate (lo) at (0,0);
    \coordinate (li) at (1.75,-.26);
    \coordinate (lb) at (.73,.56);
    \coordinate (lr) at (2.48,.30);
    \coordinate (to) at (0,1.58);
    \coordinate (ti) at (1.75,1.32);
    \coordinate (tb) at (.73,2.14);
    \coordinate (tr) at (2.48,1.88);
    \fill[hpNeutral!28] (lo)--(li)--(ti)--(to)--cycle;
    \fill[hpBlue!16] (li)--(lr)--(tr)--(ti)--cycle;
    \fill[hpGreen!13] (to)--(tb)--(tr)--(ti)--cycle;
    \draw[hp hidden] (lo)--(lb)--(lr) (lb)--(tb);
    \draw[hp silhouette] (lo)--(li)--(lr)--(tr)--(tb)--(to)--cycle;
    \draw[hp edge] (to)--(ti)--(li) (ti)--(tr);
    \draw[hpCutOchre,line width=1.45pt] (lo)--(li);
    \foreach \v in {lo,li} \filldraw[fill=hpCutOchre,draw=white,line width=.65pt] (\v) circle[radius=3.0pt];
    \node[below left,inner sep=2pt] at (lo) {$000$};
    \node[below right,inner sep=2pt] at (li) {$100$};
  \end{scope}
  \draw[hp arrow] (2.65,.03)--(3.72,.03);
  \begin{scope}[xshift=7.40cm]
    \coordinate (s0) at (2.4945,0.7271);
    \coordinate (s1) at (1.0332,1.7554);
    \coordinate (s2) at (0.7909,0.2779);
    \coordinate (s3) at (1.6427,0.2512);
    \coordinate (s4) at (-0.0609,0.8602);
    \coordinate (s5) at (0.1011,1.3228);
    \coordinate (s6) at (2.4945,-0.7271);
    \coordinate (s7) at (1.0332,-1.7554);
    \coordinate (s8) at (0.7909,-0.2779);
    \coordinate (s9) at (1.6427,-0.2512);
    \coordinate (s10) at (-0.0609,-0.8602);
    \coordinate (s11) at (0.1011,-1.3228);
    \coordinate (s12) at (-2.4945,0.7271);
    \coordinate (s13) at (-2.4945,-0.7271);
    \coordinate (s14) at (-1.0332,1.7554);
    \coordinate (s15) at (-1.0332,-1.7554);
    \coordinate (s16) at (-1.0748,0.9800);
    \coordinate (s17) at (-1.0748,-0.9800);
    \coordinate (s18) at (-0.6690,1.3527);
    \coordinate (s19) at (-0.6690,-1.3527);
    \fill[hpBlue!65] (s0)--(s1)--(s5)--(s4)--(s2)--(s3)--cycle;
    \fill[hpBlue!65] (s6)--(s9)--(s8)--(s10)--(s11)--(s7)--cycle;
    \fill[hpNeutral!25] (s2)--(s8)--(s9)--(s3)--cycle;
    \fill[hpOchre!67] (s2)--(s8)--(s10)--(s17)--(s13)--(s12)--(s16)--(s4)--cycle;
    \fill[hpNeutral!25] (s0)--(s3)--(s9)--(s6)--cycle;
    \fill[hpNeutral!25] (s12)--(s16)--(s18)--(s14)--cycle;
    \fill[hpNeutral!25] (s4)--(s16)--(s18)--(s5)--cycle;
    \fill[hpNeutral!25] (s1)--(s5)--(s18)--(s14)--cycle;
    \fill[hpNeutral!25] (s13)--(s17)--(s19)--(s15)--cycle;
    \fill[hpNeutral!25] (s10)--(s17)--(s19)--(s11)--cycle;
    \fill[hpNeutral!25] (s7)--(s11)--(s19)--(s15)--cycle;
    \draw[hp edge] (s0)--(s3)
      (s1)--(s5)
      (s2)--(s3)
      (s2)--(s4)
      (s2)--(s8)
      (s3)--(s9)
      (s4)--(s5)
      (s4)--(s16)
      (s5)--(s18)
      (s6)--(s9)
      (s7)--(s11)
      (s8)--(s9)
      (s8)--(s10)
      (s10)--(s11)
      (s10)--(s17)
      (s11)--(s19)
      (s12)--(s16)
      (s13)--(s17)
      (s14)--(s18)
      (s15)--(s19)
      (s16)--(s18)
      (s17)--(s19);
    \draw[hp silhouette] (s0)--(s1)--(s14)--(s12)--(s13)--(s15)--(s7)--(s6)--cycle;
    \foreach \v in {0,...,19} \fill[hpInk] (s\v) circle[radius=1.25pt];
    \node[text=hpInk] at (1.000,0.866) {$G_6$};
    \node[text=hpInk] at (1.000,-0.866) {$G_6$};
    \node[text=hpInk] at (-0.710,0.000) {$G_8$};
  \end{scope}
  \node[hp label] at (.73,-2.20) {Attachment vertices};
  \node[hp label] at (7.40,-2.20) {Face diagram of the connected sum};
\end{tikzpicture}
\caption{Attaching cubes at adjacent vertices of a third cube. The two blue hexagons each come from a face through one attachment vertex. The ochre octagon and the outer octagonal face each come from a face through both vertices. The eight remaining faces are squares.}
\label{fig:adjacent-cube-sum}
\end{figure}

The placement of the attachment sites already matters for a sum of
three cubes. Attach one $3$-cube at each endpoint of the same edge
of a central cube, and call the result $P$ (Figure~\ref{fig:adjacent-cube-sum}).
Of the six central square facets, two contain both sites, two contain
one site, and two miss both. Each attached cube also contributes three
square facets. Hence
\[
 DP=8I^2+2G_6+2G_8.
\]
The hexagon and octagon are distinct Cartesian-indecomposable polygons.
Both would have to be the unique generator $X_2$ if $P$ were $X_3$
in a strict differential family.

\begin{theorem}\label{thm:cube-extremal}
Let $(X_n)$ be an infinite cube-sum family with $X_2=G_m$.
If $m=6$, then
\[
 f_{n-1}(X_n)\geq3n,\qquad n\geq2,
\]
with equality in every dimension $n\geq2$ if and only if $(X_n)=(J_n)$.
For even $m\geq8$,
\[
 f_{n-1}(X_n)\geq n\bigl(2+(m-4)2^{n-3}\bigr),
 \qquad n\geq2.
\]
Equality in every dimension $n\geq2$ holds if and only if $m=8$ and
$(X_n)=(Y_n)$, or $m=12$ and $(X_n)=(Z_n)$.
\end{theorem}

\begin{proof}
For a hexagonal root the bound follows from $N_n\geq2$. Equality in
every dimension means that each $X_n$ is a sum of two cubes. All such
gluings are equivalent by cube symmetry, giving $J_n$. Otherwise
$b_2=(m-4)/2\geq2$, and Proposition~\ref{prop:cube-growth} gives
$k_n\geq2$, proving the bound. Equality in every dimension gives
$k_n=2$ for each $n\geq3$. By Proposition~\ref{prop:cube-growth},
each such $X_n$ has a central cube with attachment set
$A_n\subset\{0,1\}^n$, with $|A_n|=b_n$. An original square $Q$
becomes a $(4+2|A_n\cap Q|)$-gon. Thus every square contains either
zero or $(m-4)/2$ selected vertices. In dimension three,
$|A_3|=m-4\leq8$, leaving $m=8,10,12$.

For $m=12$, equality gives $|A_n|=b_n=2^{n-2}b_2=2^n$ in
every dimension, so all vertices are selected, giving $Z$. For $m=10$,
$A_3$ has six vertices; its complement consists of an antipodal
pair because each coordinate face contains three selected
vertices. A putative $A_4$ would have a four-vertex complement
$B$. Each coordinate facet must contain six selected vertices: it
contains at most six by strictness, and the two opposite facets
together contain twelve. Its two vertices of $B$ must be antipodal,
since otherwise some square in it would contain both and hence
exactly two selected vertices. Every pair in $B$ would consequently have
Hamming distance at least three. The sum of the six distances is
therefore at least eighteen. But each coordinate splits $B$ into
two pairs, making that sum exactly $4\cdot4=16$, a contradiction.

For $m=8$, the indicator of $A_n$ has zero second differences
over $\mathbb F_2$, since every square contains zero or two
selected vertices. It is affine linear. At most one coordinate
can be absent from its linear part: two absent coordinates would
give an entirely selected square. Up to cube symmetry there
are therefore two possibilities: parity on all coordinates
($Y_n$), or parity on all but one coordinate (call this $W_n$).
The latter has central facets of both types $Y_{n-1}$ and
$W_{n-1}$. For $n-1\geq3$ these are distinct indecomposable
polytopes, violating strictness. To distinguish $Y_j$ and $W_j$ intrinsically for $j\geq3$, consider
the minimal nonfaces of size $j$ in the dual sphere. They are precisely
the deleted gluing facets. Indeed the original cross-polytope boundaries
are flag, and at each gluing any set meeting both sides away from the
gluing face contains a missing edge. Within either side the gluing
facet is the only new minimal nonface. Two gluing facets meet in $j-1$
vertices exactly when their attachment vertices on the central cube are
adjacent. Such a pair occurs in $W_j$ and none occurs in $Y_j$.
Thus $X_n\cong Y_n$ for every $n\geq4$. The noncubical facets of
$Y_4$ then force $X_3\cong Y_3$ as well. The displayed constructions attain the bounds.
\end{proof}

\Needspace{6\baselineskip}
\subsection{Classification by the Polygonal Root}

\begin{lemma}\label{lem:cube-star-facet}
Every nontrivial vertex connected sum of $(n+1)$-cubes, $n\geq2$, has
a facet obtained by attaching an $n$-cube at each of a nonempty
set of distinct vertices of a central $n$-cube.
\end{lemma}

\begin{proof}
Consider the tree of cube summands, with one edge for each gluing.
For two summands, a facet through the gluing site is a sum of two
$n$-cubes. Suppose the tree has at least three vertices. Its nonleaf
vertices induce a tree. Choose an endpoint $C$ of this smaller tree,
or its sole vertex if there is just one. At most one neighbor of $C$
in the original tree is a nonleaf. Designate that neighbor if it exists,
and otherwise designate any leaf neighbor. Let $v$ be the gluing site
in $C$ toward the designated neighbor.

The cube $C$ has another neighbor, necessarily a leaf, attached at a
vertex $u\ne v$. Choose a coordinate facet of $C$ that contains $u$
and misses $v$. The corresponding facet of the connected sum extends
across the gluing at $u$. Every gluing it crosses leads to a leaf,
since it misses $v$. It therefore consists of the chosen $n$-cube
and one $n$-cube from each leaf attached at a vertex of that facet.
\end{proof}

\begin{theorem}[Classification of infinite strict cube-sum families]
\label{thm:cube-root-classification}
An $m$-gon is the root of an infinite strict family of vertex connected
sums of cubes if and only if $m\in\{6,8,12\}$. For each root the family
is unique up to combinatorial equivalence in every dimension. The
families with roots $G_6,G_8,G_{12}$ are $J,Y,Z$, respectively.
\end{theorem}

\begin{proof}
Let $(X_n)$ be such a family. Apply Lemma~\ref{lem:cube-star-facet}
to $X_{n+1}$ for each $n\geq2$. The facet it supplies is a nontrivial
sum of $n$-cubes, hence is Cartesian-indecomposable by
Lemma~\ref{lem:cube-count}. By strictness it is combinatorially
equivalent to $X_n$. Thus $X_n$ has a presentation by a central
$n$-cube and a nonempty set $A_n\subseteq\{0,1\}^n$ of attachment
vertices. Its cardinality is $b_n=N_n-1$, since the number $N_n$
of cube summands is determined by the facet count $n(N_n+1)$.

For $n\geq3$, an original coordinate facet $S$ of the central cube
becomes a sum of $1+|A_n\cap S|$ cubes. Whenever $A_n\cap S$ is
nonempty, this facet must be $X_{n-1}$, so $|A_n\cap S|=b_{n-1}$.
If $b_n>1$, choose two distinct sites. They differ in some coordinate,
so each of the two opposite facets for that coordinate contains a site.
Together they partition $A_n$, giving
\[
 b_n=2b_{n-1}\qquad(n\geq3,\ b_n>1).
\]
Now $m=2N_2+2=4+2b_2$, so $m$ is even and at least six.
If $m\geq8$, then $b_2\geq2$. Proposition~\ref{prop:cube-growth}
gives $b_n\geq b_{n-1}$, so doubling holds at every step.
It follows that $b_n=(m-4)2^{n-3}$. Thus $X_n$ attains the
bound of Theorem~\ref{thm:cube-extremal} in every dimension.
Its equality classification gives precisely $Y$ and $Z$ in this case.

It remains to rule out growth after a hexagonal root. Here $b_2=1$.
If $s$ is the first dimension with $b_s>1$, doubling gives $b_s=2$
and then $b_n=2^{n-s+1}$ for every $n\geq s$. For each square
face $Q$ of the central $n$-cube, its image in $X_n$ has
$4+2|A_n\cap Q|$ sides. Every two-face of a strict family with
hexagonal root is a square or a hexagon, so $Q$ contains at most one
site. Two vertices at Hamming distance one or two lie on a common
square. Thus the sites in $A_n$ have pairwise Hamming distance at
least three. The sets consisting of a site and its $n$ neighbors
are therefore disjoint, whence
\[
 (n+1)2^{n-s+1}=(n+1)|A_n|\leq 2^n\qquad(n\geq s).
\]
This would give $n+1\leq 2^{s-1}$ in arbitrarily large dimensions.
Consequently $b_n=1$ for all $n$, and $X_n\cong J_n$.

Conversely, the constructions of $J,Y,Z$ and their facet formulas
\eqref{eq:JYZ-differential} give infinite strict families with the
three asserted roots.
\end{proof}

\begin{remark}
The equality characterization in Theorem~\ref{thm:balanced-lbt}
requires $n\geq4$. In dimension three every balanced simple
polytope has $\overline g_2=0$, so this equality alone does not
characterize sums of cubes. The growth theorem is stated for
cube-sum families to keep this dimensional distinction explicit.
\end{remark}

\begin{proposition}\label{prop:balanced-strict-bridge}
Let $(X_n)$ be an infinite strict family with an even polygonal root.
If $\overline g_2(X_n)=0$ for every $n\geq4$, then $(X_n)$ is a
cube-sum family in all dimensions $n\geq2$. Hence it is one of
$J$, $Y$, or $Z$, as determined by its polygonal root.
\end{proposition}

\begin{proof}
Theorem~\ref{thm:even-balanced} gives balancedness, and
Theorem~\ref{thm:balanced-lbt} gives cube sums for $n\geq4$.
Indecomposability excludes a single cube. A nontrivial cube sum
has a nontrivial cube-sum facet, since any vertex in a dual gluing facet
belongs to at least two cross-polytope blocks. By
Lemma~\ref{lem:cube-count} this facet is indecomposable, so strictness
identifies it with the preceding generator. Applying this first to
$X_4$ and then to $X_3$ supplies $X_3$ and $X_2$.
Theorem~\ref{thm:cube-root-classification} now applies.
\end{proof}

\subsection{Cube-Sum Equations}
Use exponential generating series
$\mathcal X(t,z)=\sum_{n\geq0}\rho_tX_n z^n/n!$ for
$X=J,Y,Z$. The facet identities \eqref{eq:JYZ-differential}, together
with $DX_1=2$, give
\begin{align}
 \mathcal J_t&=z\mathcal J+2ze^{\iota z}-z,
 \label{eq:cube-J-pde}\\
 \mathcal Y_t&=2z\mathcal Y+z(e^{2\iota z}-1),
 \label{eq:cube-Y-pde}\\
 \mathcal Z_t&=2z\mathcal Z+2z(e^{2\iota z}-1).
 \label{eq:cube-Z-pde}
\end{align}
The correction terms at degree one are necessary because the
connected-sum construction begins in dimension two.

\section{Comparison of the Polyhedral Families}\label{sec:comparisons}
Table~\ref{tab:strict-comparison} collects the strict families.
Parameters are fixed along a family, and all facet counts are for
$n\geq2$. The classical rows are known
\cite{Buchstaber,BuchstaberVeselov}; the other rows follow from the
constructions and facet formulas above.

\begin{table}[!htb]
\centering\small
\setlength{\tabcolsep}{5pt}
\renewcommand{\arraystretch}{1.18}
\begin{tabular}{@{}lllll@{}}
\toprule
Family & $f_0(X_2)$ & $f_{n-1}(X_n)$ & $f_0(X_3)$ & $f_0(X_4)$\\
\midrule
$\Delta$ & $3$ & $n+1$ & $4$ & $5$\\
$\As$ & $5$ & $n(n+3)/2$ & $14$ & $42$\\
$\Pe$ & $6$ & $2^{n+1}-2$ & $24$ & $120$\\
$F^{(1)}$ & $5$ & $3n-1$ & $12$ & $28$\\
$L^{(1)}$ & $5$ & $3n-1$ & $12$ & $29$\\
$F^{(r)}$, $r\geq2$ & $r+4$ & $2n+r(n-1)$ & $8+4r$ & $16+12r$\\
$L^{(r)}$, $r\geq2$ & $r+4$ & $2n+r(n-1)$ & $8+4r$ & $16+12r+r^2$\\
$B^{(r,j)}$ & $r+4$ & $2n+r(n-1)$ & $8+4r$ & $16+12r$\\
$Q^{(r)}$ & $r+4$ & $2n+r\binom n2$ & $8+6r$ & $16+24r+r^2$\\
$J$ & $6$ & $3n$ & $14$ & $30$\\
$Y$ & $8$ & $n(2+2^{n-1})$ & $32$ & $128$\\
$Z$ & $12$ & $n(2+2^n)$ & $56$ & $240$\\
\bottomrule
\end{tabular}
\caption{Facet and vertex counts for the strict families.}
\label{tab:strict-comparison}
\end{table}

For the hexagonal root, the three-dimensional members of
$F^{(2)},L^{(2)},B^{(2,1)}$ coincide; call this polytope $U$.
Their first distinctions, together with the other continuations,
are shown in Table~\ref{tab:hexagon}. Equal vertex counts need not
imply equal facet types.

\begin{table}[!htb]
\centering\small
\renewcommand{\arraystretch}{1.18}
\begin{tabular}{@{}llll@{}}
\toprule
Family & $DX_3$ & $DX_4$ & $f_0(X_4)$\\
\midrule
$J$ & $3G_6+6I^2$ & $4J_3+8I^3$ & $30$\\
$L^{(2)}$ & $4G_6+6I^2$ & $4U+8IG_6+2I^3$ & $44$\\
$F^{(2)}$ & $4G_6+6I^2$ & $5U+2IG_6+7I^3$ & $40$\\
$B^{(2,1)}$ & $4G_6+6I^2$ & $4U+4IG_6+6I^3$ & $40$\\
$Q^{(2)}$ & $6G_6+6I^2$ & $7Q_3^{(2)}+7IG_6+6I^3$ & $68$\\
$\Pe$ & $8G_6+6I^2$ & $10\Pe_3+20IG_6$ & $120$\\
\bottomrule
\end{tabular}
\caption{Six complete strict continuations of the hexagon.}
\label{tab:hexagon}
\end{table}

For comparison, familiar differential families need not be strict.
Cubes generate $\mathbb Z[I]$, whereas cyclohedra and stellohedra
require associahedral and permutohedral factors, respectively.
Their known equations \cite{Buchstaber,BuchstaberVeselov} are recorded
in Table~\ref{tab:related-equations}, with $\mathcal A$ and
$\mathcal P$ normalized as in Section~\ref{sec:basics}. The Hochschild
equation uses both parameters; it cannot be obtained by identifying
all polytopes of equal dimension.

\begin{table}[!htb]
\centering\small
\setlength{\tabcolsep}{4pt}
\renewcommand{\arraystretch}{1.3}
\begin{tabular}{@{}lll@{}}
\toprule
Family & Series & Equation\\
\midrule
Cubes & $\mathcal C=\sum_{n\geq0}\rho_t(I^n)z^n/n!$
 & $\mathcal C_t=2z\mathcal C$\\
Cubes & $\widehat{\mathcal C}=\sum_{n\geq0}\rho_t(I^n)z^n$
 & $\widehat{\mathcal C}_t=2z\widehat{\mathcal C}^{2}$\\
Cyclohedra & $\mathcal{Cy}=\sum_{n\geq0}\rho_t\mathrm{Cy}_n z^n$
 & $\mathcal{Cy}_t=\partial_z(\mathcal A\mathcal{Cy})$\\
Stellohedra & $\mathcal S=\sum_{n\geq0}\rho_t\mathrm{St}_n z^n/n!$
 & $\mathcal S_t=(z+\mathcal P)\mathcal S$\\
Hochschild & $\mathcal H=\sum_{m,n}\rho_tH_{m,n}u^m x^n/m!$
 & $\mathcal H_t=x^2\mathcal H_x+\mathcal H^2$\\
\bottomrule
\end{tabular}
\caption{Other normalizations and differential families. The cube rows
describe the same ring with two different generating series.}
\label{tab:related-equations}
\end{table}

The facet counts for cubes, cyclohedra, and stellohedra are
$2n$, $n(n+1)$, and $2^n+n-1$; their vertex counts in dimensions
three and four are $(8,16)$, $(20,70)$, and $(16,65)$, respectively.

\FloatBarrier

\printbibliography[heading=bibintoc]

@article{BuchstaberVeselov,
 author={Buchstaber, Victor and Veselov, Alexander},
 title={Differential algebra of polytopes and inversion formulas},
 journaltitle={Arnold Mathematical Journal}, volume={12}, number={3},
 date={2026}, pages={1--30}, doi={10.56994/ARMJ.012.003.001},
 eprint={2402.07168}, eprinttype={arxiv}
}

@article{BuchstaberVolodin,
  author={Buchstaber, Victor M. and Volodin, Vadim D.},
  title={Sharp upper and lower bounds for nestohedra},
  journaltitle={Izvestiya: Mathematics}, volume={75}, number={6},
  date={2011}, pages={1107--1133},
  doi={10.1070/IM2011v075n06ABEH002566}
}

@incollection{BuchstaberVolodinCubes,
 author={Buchstaber, Victor M. and Volodin, Vadim D.},
 title={Combinatorial 2-truncated cubes and applications},
 booktitle={Associahedra, Tamari Lattices and Related Structures},
 editor={M{\"u}ller-Hoissen, Folkert and Pallo, Jean Marcel and Stasheff, Jim},
 series={Progress in Mathematics}, volume={299}, publisher={Birkh{\"a}user},
 location={Basel}, date={2012}, pages={161--186},
 doi={10.1007/978-3-0348-0405-9_9}
}

@article{Gal,
 author={Gal, {\'S}wiatos{\l}aw R.},
 title={Real root conjecture fails for five- and higher-dimensional spheres},
 journaltitle={Discrete \& Computational Geometry}, volume={34}, number={2},
 date={2005}, pages={269--284}, doi={10.1007/s00454-005-1171-5},
 eprint={math/0501046}, eprinttype={arxiv}
}

@article{HeLiRamanZhang,
  author={He, Song and Li, Zhenjie and Raman, Prashanth and Zhang, Chi},
  title={Stringy canonical forms and binary geometries from associahedra, cyclohedra and generalized permutohedra},
  journaltitle={Journal of High Energy Physics}, date={2020}, number={10},
  eid={054}, doi={10.1007/JHEP10(2020)054},
  eprint={2005.07395}, eprinttype={arxiv}
}

@article{BossingerTelekTillmann,
  author={Bossinger, Lara and Telek, M{\'a}t{\'e} L. and Tillmann-Morris, Hannah},
  title={Binary geometries from pellytopes},
  journaltitle={Le Matematiche}, volume={80}, number={1},
  date={2025}, pages={189--209}, doi={10.4418/2025.80.1.7}
}

@book{PetersenEulerian,
  author={Petersen, T. Kyle},
  title={Eulerian Numbers},
  series={Birkh{\"a}user Advanced Texts}, publisher={Birkh{\"a}user},
  date={2015}, doi={10.1007/978-1-4939-3091-3}
}

@article{Simion,
  author={Simion, Rodica},
  title={A multiindexed {Sturm} sequence of polynomials and unimodality of certain combinatorial sequences},
  journaltitle={Journal of Combinatorial Theory, Series A}, volume={36}, number={1},
  date={1984}, pages={15--22}, doi={10.1016/0097-3165(84)90075-X}
}

@article{MaWang,
  author={Ma, Shi-Mei and Wang, Yi},
  title={{$q$}-{Eulerian} polynomials and polynomials with only real zeros},
  journaltitle={Electronic Journal of Combinatorics}, volume={15}, number={1},
  date={2008}, eid={R17}, doi={10.37236/741}
}

@article{PilaudPoliakova,
  author={Pilaud, Vincent and Poliakova, Daria},
  title={Hochschild polytopes}, journaltitle={Mathematische Annalen},
  volume={392}, number={2}, date={2025}, pages={2395--2441},
  doi={10.1007/s00208-025-03120-x},
  eprint={2307.05940}, eprinttype={arxiv}
}

@article{LabbeNevo,
  author={Labb{\'e}, Jean-Philippe and Nevo, Eran},
  title={Bounds for entries of {$\gamma$}-vectors of flag homology spheres},
  journaltitle={SIAM Journal on Discrete Mathematics},
  volume={31}, number={3}, date={2017}, pages={2064--2078},
  doi={10.1137/17M1110298}, eprint={1612.01169}, eprinttype={arxiv}
}

@article{Volodin,
  author={Volodin, Vadim D.},
  title={Cubical realizations of flag nestohedra and proof of {Gal}'s conjecture for them},
  journaltitle={Russian Mathematical Surveys}, volume={65}, number={1},
  date={2010}, pages={188--190}, doi={10.1070/RM2010v065n01ABEH004667},
  eprint={0912.5478}, eprinttype={arxiv}, eprintclass={math.CO}
}

@article{VolodinGamma,
  author={Volodin, Vadim D.},
  title={Geometric realization of the {$\gamma$}-vectors of 2-truncated cubes},
  journaltitle={Russian Mathematical Surveys}, volume={67}, number={3},
  date={2012}, pages={582--584}, doi={10.1070/RM2012v067n03ABEH004800},
  eprint={1210.0398}, eprinttype={arxiv}
}

@misc{Pereyra,
  author={Pereyra, Kevin},
  title={The 2-quasi-regularizability conjecture and independence polynomials of {$W_p$} graphs},
  date={2026}, eprint={2605.14076}, eprinttype={arxiv}
}

@article{LevitMandrescu,
  author={Levit, Vadim E. and Mandrescu, Eugen},
  title={1-well-covered graphs revisited},
  journaltitle={European Journal of Combinatorics}, volume={80},
  date={2019}, pages={261--272}, doi={10.1016/j.ejc.2018.02.021},
  eprint={1610.03972}, eprinttype={arxiv}
}

@article{BayerDelannoy,
  author={Bayer, Margaret and Danner, Richard and Holleben, Thiago and Kramer, Marie and Yang, Yirong},
  title={Planar ternary graphs, flag spheres, and {Delannoy} polynomials},
  journaltitle={Electronic Journal of Combinatorics}, volume={33}, number={3},
  date={2026}, eid={P3.66}, doi={10.37236/14802},
  eprint={2509.21705}, eprinttype={arxiv}
}

@article{AdamaszekHladky,
  author={Adamaszek, Micha{\l} and Hladk{\'y}, Jan},
  title={Upper bound theorem for odd-dimensional flag triangulations of manifolds},
  journaltitle={Mathematika}, volume={62}, number={3}, date={2016},
  pages={909--928}, doi={10.1112/S0025579316000115},
  eprint={1503.05961}, eprinttype={arxiv}
}

@article{Zykov,
  author={Zykov, Aleksandr A.},
  title={On some properties of linear complexes},
  journaltitle={Matematicheskii Sbornik. Novaya Seriya},
  volume={24}, number={2}, date={1949}, pages={163--188},
  url={https://www.mathnet.ru/eng/sm5974}
}

@article{NevoPetersen,
  author={Nevo, Eran and Petersen, T. Kyle},
  title={On {$\gamma$}-vectors satisfying the {Kruskal}--{Katona} inequalities},
  journaltitle={Discrete \& Computational Geometry}, volume={45},
  number={3}, date={2011}, pages={503--521},
  doi={10.1007/s00454-010-9243-6}, eprint={0909.0694}, eprinttype={arxiv}
}

@article{Joswig,
  author={Joswig, Michael},
  title={Projectivities in simplicial complexes and colorings of simple polytopes},
  journaltitle={Mathematische Zeitschrift}, volume={240},
  date={2002}, pages={243--259}, doi={10.1007/s002090100381},
  eprint={math/0102186}, eprinttype={arxiv}
}

@article{KleeNovik,
  author={Klee, Steven and Novik, Isabella},
  title={Lower bound theorems and a generalized lower bound conjecture for balanced simplicial complexes},
  journaltitle={Mathematika}, volume={62}, number={2},
  date={2016}, pages={441--477}, doi={10.1112/S0025579315000297},
  eprint={1409.5094}, eprinttype={arxiv}
}

@article{BlindMani1987,
  author={Blind, Roswitha and Mani-Levitska, Peter},
  title={Puzzles and polytope isomorphisms},
  journaltitle={Aequationes Mathematicae}, volume={34},
  date={1987}, pages={287--297}, doi={10.1007/BF01830678}
}

@article{Kalai1988,
  author={Kalai, Gil},
  title={A simple way to tell a simple polytope from its graph},
  journaltitle={Journal of Combinatorial Theory, Series A},
  volume={49}, number={2}, date={1988}, pages={381--383},
  doi={10.1016/0097-3165(88)90064-7}
}

@article{Shephard1963,
  author={Shephard, G. C.},
  title={Decomposable convex polyhedra},
  journaltitle={Mathematika}, volume={10}, number={2},
  date={1963}, pages={89--95}, doi={10.1112/S0025579300003995}
}

@article{Smilansky1986,
  author={Smilansky, Zeev},
  title={An indecomposable polytope all of whose facets are decomposable},
  journaltitle={Mathematika}, volume={33}, number={2},
  date={1986}, pages={192--196}, doi={10.1112/S0025579300011189}
}

@book{Ziegler,
  author={Ziegler, G{\"u}nter M.}, title={Lectures on Polytopes},
  series={Graduate Texts in Mathematics}, volume={152},
  publisher={Springer}, location={New York}, date={1995},
  doi={10.1007/978-1-4613-8431-1}
}

@article{AB,
 author={Ayzenberg, Anton A. and Buchstaber, Victor M.},
 title={Nerve complexes and moment-angle spaces of convex polytopes},
 journaltitle={Proceedings of the Steklov Institute of Mathematics},
 volume={275}, date={2011}, pages={15--46},
 doi={10.1134/S0081543811080025}
}

@book{ArnoldExplosion,
 author={Arnol'd, Vladimir I.}, title={Ordinary Differential Equations},
 translator={Cooke, Roger}, edition={3}, publisher={Springer-Verlag},
 location={Berlin}, date={1992}
}

@article{DelsarteTaylor,
 author={Delsarte, Jean}, title={Sur une extension de la formule de {Taylor}},
 journaltitle={Journal de mathématiques pures et appliquées},
 series={9}, volume={17}, date={1938}, pages={213--231}
}

@article{BuchstaberNValued,
 author={Buchstaber, Victor M.}, title={$n$-valued groups: theory and applications},
 journaltitle={Moscow Mathematical Journal}, volume={6}, number={1},
 date={2006}, pages={57--84}, doi={10.17323/1609-4514-2006-6-1-57-84}
}

@article{BuchstaberVeselovChernDold,
 author={Buchstaber, Victor M. and Veselov, Alexander P.},
 title={{Chern--Dold} character in complex cobordisms and theta divisors},
 journaltitle={Advances in Mathematics}, volume={449}, date={2024},
 eid={109720}, doi={10.1016/j.aim.2024.109720}
}

@article{GelfandQuasilinear,
 author={Gel'fand, I. M.},
 title={Some problems in the theory of quasi-linear equations},
 journaltitle={Uspekhi Matematicheskikh Nauk}, volume={14}, number={2},
 date={1959}, pages={87--158}, note={In Russian},
 url={https://www.mathnet.ru/eng/rm7290}
}

@book{LaxHyperbolic,
 author={Lax, Peter D.},
 title={Hyperbolic Partial Differential Equations},
 series={Courant Lecture Notes in Mathematics}, number={14},
 publisher={Courant Institute of Mathematical Sciences and American Mathematical Society},
 date={2006}, doi={10.1090/cln/014}
}

@article{GelfandDikii,
 author={Gel'fand, I. M. and Dikiĭ, L. A.},
 title={Asymptotic behaviour of the resolvent of {Sturm--Liouville} equations
 and the algebra of the {Korteweg--de Vries} equations},
 journaltitle={Russian Mathematical Surveys}, volume={30}, number={5},
 date={1975}, pages={77--113}, doi={10.1070/RM1975v030n05ABEH001522}
}

@article{BuchstaberKoritskaya,
 author={Buchstaber, Victor M. and Koritskaya, E. V.},
 title={Quasilinear {Burgers--Hopf} equation and {Stasheff} polytopes},
 journaltitle={Functional Analysis and Its Applications}, volume={41}, number={3},
 date={2007}, pages={196--207}, doi={10.1007/s10688-007-0017-8}
}

@report{BuchstaberManchester,
 author={Buchstaber, Victor M.},
 title={Combinatorics of simple polytopes and differential equations},
 institution={Manchester Institute for Mathematical Sciences}, type={MIMS EPrint},
 number={2008.54}, date={2008}, note={Lecture of 21 February 2008},
 url={https://eprints.maths.manchester.ac.uk/1093/}
}

@article{BuchstaberTodd,
 author={Buchstaber, Victor M.},
 title={Face-polynomials of simple polytopes and the two-parameter {Todd} genus},
 journaltitle={Russian Mathematical Surveys}, volume={63}, number={3},
 date={2008}, pages={554--556}, doi={10.1070/RM2008v063n03ABEH004538}
}

@article{Buchstaber,
 author={Buchstaber, Victor M.},
 title={Ring of simple polytopes and differential equations},
 journaltitle={Proceedings of the Steklov Institute of Mathematics},
 volume={263}, date={2008}, pages={13--37},
 doi={10.1134/S0081543808040032}
}

@article{BE,
 author={Buchstaber, Victor M. and Erokhovets, Nikolai Yu.},
 title={Polytopes, {Fibonacci} numbers, {Hopf} algebras, and quasi-symmetric functions},
 journaltitle={Russian Mathematical Surveys}, volume={66}, number={2},
 date={2011}, pages={271--367}, doi={10.1070/RM2011v066n02ABEH004741}
}

@misc{DaoEtAl,
 author={Dao, Quang and Meng, Christina and Wellman, Julian and Xu, Zixuan
 and Yost-Wolff, Calvin and Yu, Teresa},
 title={Extended nestohedra and their face numbers},
 date={2019}, eprint={1912.00273}, eprinttype={arxiv}, eprintclass={math.CO}
}

@article{Muhle,
 author={M{\"u}hle, Henri},
 title={Hochschild lattices and shuffle lattices},
 journaltitle={European Journal of Combinatorics}, volume={103},
 date={2022}, eid={103521}, doi={10.1016/j.ejc.2022.103521},
 eprint={2008.13247}, eprinttype={arxiv}
}

@article{ChoiYoon,
  author={Choi, Suyoung and Yoon, Younghan},
  title={Real toric manifolds associated with chordal nestohedra},
  journaltitle={Journal of Combinatorial Theory, Series A},
  volume={217}, date={2026}, eid={106102},
  doi={10.1016/j.jcta.2025.106102},
  eprint={2407.11313}, eprinttype={arxiv}, eprintclass={math.AT}
}

@article{PostnikovReinerWilliams,
  author={Postnikov, Alexander and Reiner, Victor and Williams, Lauren},
  title={Faces of generalized permutohedra},
  journaltitle={Documenta Mathematica}, volume={13}, date={2008},
  pages={207--273}, doi={10.4171/DM/248},
  eprint={math/0609184}, eprinttype={arxiv}
}

@article{SaneblidzeFree,
  author={Saneblidze, Samson},
  title={The bitwisted {Cartesian} model for the free loop fibration},
  journaltitle={Topology and its Applications}, volume={156}, number={5},
  date={2009}, pages={897--910}, doi={10.1016/j.topol.2008.11.002}
}

@article{RiveraSaneblidze,
  author={Rivera, Manuel and Saneblidze, Samson},
  title={A combinatorial model for the free loop fibration},
  journaltitle={Bulletin of the London Mathematical Society}, volume={50},
  number={6}, date={2018}, pages={1085--1101}, doi={10.1112/blms.12202},
  eprint={1712.02644}, eprinttype={arxiv}
}

@misc{PoliakovaFree,
  author={Poliakova, Daria},
  title={Cellular chains on freehedra and operadic pairs},
  date={2020}, eprint={2011.11607}, eprinttype={arxiv}, eprintclass={math.AT}
}

@article{BuchstaberLimonchenko2019,
 author={Buchstaber, Victor M. and Limonchenko, Ivan Yu.},
 title={{Massey} products, toric topology and combinatorics of polytopes},
 journaltitle={Izvestiya: Mathematics}, volume={83}, number={6},
 date={2019}, pages={1081--1136}, doi={10.1070/IM8927}
}

@article{Baskakov2003,
 author={Baskakov, Ilya V.},
 title={Massey triple products in the cohomology of moment-angle complexes},
 journaltitle={Russian Mathematical Surveys}, volume={58}, number={5},
 date={2003}, pages={1039--1041}, doi={10.1070/RM2003v058n05ABEH000670}
}

@article{DenhamSuciu,
 author={Denham, Graham and Suciu, Alexander I.},
 title={Moment-angle complexes, monomial ideals and {Massey} products},
 journaltitle={Pure and Applied Mathematics Quarterly}, volume={3}, number={1},
 date={2007}, pages={25--60}, doi={10.4310/PAMQ.2007.v3.n1.a2}
}

@incollection{FranzDGA,
 author={Franz, Matthias},
 title={Dga models for moment-angle complexes},
 booktitle={Toric Topology and Polyhedral Products},
 series={Fields Institute Communications}, volume={89},
 publisher={Springer}, date={2024}, pages={121--135},
 doi={10.1007/978-3-031-57204-3_7}, eprint={2006.01571}, eprinttype={arxiv}
}

@article{GrbicLinton,
 author={Grbi\'c, Jelena and Linton, Abigail},
 title={Lowest-degree triple {Massey} products in moment-angle complexes},
 journaltitle={Russian Mathematical Surveys}, volume={75}, number={6},
 date={2020}, pages={1159--1161}, doi={10.1070/RM9979}
}

@book{BuchstaberPanov,
 author={Buchstaber, Victor M. and Panov, Taras E.},
 title={Toric Topology}, series={Mathematical Surveys and Monographs},
 volume={204}, date={2015}, publisher={American Mathematical Society},
 location={Providence, RI}, doi={10.1090/surv/204}
}

@article{DavisJanuszkiewicz,
 author={Davis, Michael W. and Januszkiewicz, Tadeusz},
 title={Convex polytopes, {Coxeter} orbifolds and torus actions},
 journaltitle={Duke Mathematical Journal}, volume={62}, number={2},
 date={1991}, pages={417--451}, doi={10.1215/S0012-7094-91-06217-4}
}

@article{BuchstaberRay,
 author={Buchstaber, Victor M. and Ray, Nigel},
 title={Tangential structures on toric manifolds, and connected sums of polytopes},
 journaltitle={International Mathematics Research Notices},
 date={2001}, volume={2001}, number={4}, pages={193--219},
 doi={10.1155/S1073792801000125}
}

@article{BVTheta,
 author={Buchstaber, Victor M. and Veselov, Alexander P.},
 title={Theta divisors and permutohedra},
 journaltitle={Journal of the London Mathematical Society},
 date={2026}, volume={113}, number={1}, eid={e70410},
 doi={10.1112/jlms.70410}
}

@article{CombeHochschild,
 author={Combe, Camille},
 title={A geometric and combinatorial exploration of {Hochschild} lattices},
 journaltitle={Electronic Journal of Combinatorics},
 date={2021}, volume={28}, number={2}, eid={P2.38},
 doi={10.37236/9929}
}
\par\medskip
\noindent\begin{minipage}[t]{.48\linewidth}
\small\raggedright
\textsc{Victor Buchstaber}\\
Steklov Mathematical Institute\\
of the Russian Academy of Sciences
\end{minipage}\hfill
\begin{minipage}[t]{.48\linewidth}
\small\raggedright
\textsc{Mikhail Kornev}\\
Steklov Mathematical Institute\\
of the Russian Academy of Sciences\\
HSE University
\end{minipage}

\end{document}